\documentclass[10pt,a4paper]{article}
\usepackage[utf8]{inputenc}
\usepackage{amsmath,amssymb,amsthm}
\usepackage{placeins}
\usepackage{microtype}
\usepackage{geometry}
\usepackage{graphicx}
\usepackage{subcaption}
\usepackage[font=small,labelfont=bf,skip=3pt]{caption}
\usepackage{cite}
\usepackage{booktabs}
\usepackage{longtable}
\usepackage{multirow}
\usepackage{enumitem}
\setlist{itemsep=1pt, topsep=2pt, parsep=0pt, partopsep=0pt}
\renewcommand{\arraystretch}{0.92}
\let\oldthebibliography\thebibliography
\renewcommand{\thebibliography}[1]{%
	\oldthebibliography{#1}%
	\small
	\setlength{\itemsep}{1pt}%
	\setlength{\parskip}{0pt}%
}
\usepackage{algorithm}
\usepackage{algpseudocode}
\usepackage{etoolbox}
\AtBeginEnvironment{algorithm}{
    \small 
    \setlength{\abovedisplayskip}{2pt}
    \setlength{\belowdisplayskip}{2pt}
}
\usepackage[compact]{titlesec}
\titlespacing{\section}{0pt}{6pt plus 1pt minus 1pt}{3pt plus 1pt}
\titlespacing{\subsection}{0pt}{5pt plus 1pt minus 1pt}{2pt plus 1pt}
\titlespacing{\subsubsection}{0pt}{4pt plus 1pt minus 1pt}{2pt plus 1pt}
\newtheoremstyle{compactthm}{3pt}{3pt}{\itshape}{}{\bfseries}{.}{.5em}{}
\newtheoremstyle{compactdef}{3pt}{3pt}{\normalfont}{}{\bfseries}{.}{.5em}{}
\theoremstyle{compactthm}
\newtheorem{theorem}{Theorem}[section]
\newtheorem{lemma}[theorem]{Lemma}
\newtheorem{proposition}[theorem]{Proposition}
\theoremstyle{compactdef}
\newtheorem{definition}[theorem]{Definition}
\newtheorem{remark}[theorem]{Remark}
\newtheorem{assumption}[theorem]{Assumption}
\usepackage[colorlinks=true,linkcolor=blue,citecolor=blue,urlcolor=blue]{hyperref}
\title{\large\bfseries
	On the Convergence and Complexity of Robust Front Steepest Descent Methods for Uncertain Multiobjective Problems
}
\author{
	Shubham Kumar\textsuperscript{1,*}
}
\date{}
\begin{document}
	\maketitle
	\footnotetext[1]{
		Indian Institute of Technology Delhi.
		\textsuperscript{*}Corresponding author:
		\texttt{kumarshubham3394@gmail.com}
	}
    \begin{abstract}
This paper presents a set-oriented front steepest descent framework for multiobjective optimization problems subject to scenario-based finite uncertainty. Under the objective-wise worst-case formulation, the problem reduces to minimizing a vector of continuous, nonsmooth maximum-type functions. Standard gradient-based approaches typically follow individual search paths from separate initial guesses, making the reconstruction of a well-represented Pareto front computationally demanding. To address this, our framework maintains and refines an entire set of mutually non-dominated points concurrently within a single run. To handle the nonsmoothness inherent in worst-case objectives, we introduce directional subproblems over subsets of objectives based on an affine-gap model. We investigate two algorithmic variants: a standard backtracking scheme (RFSDA) and a forward extrapolation Armijo-type line search (RFSDEA) for denser boundary tracing. We prove that the sequence of generated sets converges globally to robust Pareto-critical solutions, with weak robust efficiency guaranteed under convexity. The framework also accommodates general robust descent-related directions, and under standard Lipschitz continuity assumptions, we establish an iteration complexity of $\mathcal{O}(\epsilon^{-2})$ to reach an $\epsilon$-accurate robust critical front. Numerical experiments across benchmark problems confirm that the proposed methods construct denser, wider, and better-distributed Pareto approximations than existing set-based steepest descent solvers in terms of cardinality, hypervolume, purity, and spread metrics.
\end{abstract}
\section{Introduction}
\label{sec:introduction}
Multiobjective optimization problems (MOPs) naturally arise in science, engineering, and economics, where multiple conflicting performance criteria must be optimized simultaneously. Representative applications span cost minimization, structural safety, energy conservation, and environmental impact management. Because an improvement in one objective typically degrades at least one other, the fundamental aim is to determine \emph{Pareto efficient} decisions rather than a single optimum. 

Concurrently, practical real-world applications demand optimization frameworks that explicitly immunize solutions against data perturbations. A solution designed to be efficient under nominal data can become severely suboptimal or infeasible upon parameter fluctuations. Stochastic programming addresses this vulnerability via probabilistic distributions \cite{BirgeLouveaux2011}, whereas \emph{robust optimization} designates a bounded uncertainty set and immunizes decisions against all admissible scenarios \cite{BenTalNemirovski1998,BenTalElGhaouiNemirovski2009}. In deterministic vector settings, this has fostered descent techniques for generalized interval-valued maps, such as the interval steepest descent scheme developed by Mondal and Ghosh \cite{MondalGhosh2025}. In multiobjective optimization, robustness is particularly intricate because vector-valued outcomes preclude a unique worst-case value \cite{KuroiwaLee2012,IdeSchoebel2016}. To formalize robustness in vector settings, Ehrgott et al.~\cite{EhrgottIdeSchoebel2014} established an axiomatic generalization of min--max robustness, introducing both set-based and objective-wise worst-case robust counterparts.

Although set-based min--max formulations treat the worst-case realization as a multiobjective maximization problem, they yield set-valued outcomes that demand computationally intensive set-order relations and set-dominance criteria, posing significant hurdles for direct gradient-based descent methods. To circumvent these difficulties, we follow Kuroiwa and Lee~\cite{KuroiwaLee2012} and Ehrgott et al.~\cite{EhrgottIdeSchoebel2014} by adopting the objective-wise worst-case counterpart. Specifically, let $\mathcal{U} = \{\xi_1, \ldots, \xi_p\} \subset \mathbb{R}^q$ denote a nonempty finite uncertainty set containing $p$ discrete scenarios. For a decision variable $x \in \mathbb{R}^n$, let $H_j(x, \xi)$ represent the performance of objective $j \in [m] := \{1, \ldots, m\}$ under realization $\xi$. The discrete objective-wise worst-case robust counterpart is defined componentwise as:
\begin{equation}
	\label{eq:robust-counterpart-intro}
	F(x) = (F_1(x), \ldots, F_m(x))^\top,\text{~where~}F_j(x) :=\displaystyle \max_{\xi \in \mathcal{U}} H_j(x, \xi) =\displaystyle \max_{i \in [p]} H_j(x, \xi_i), \qquad j = 1, \ldots, m.
\end{equation}
The vector function $F(x)$ is then minimized with respect to the componentwise Pareto order. By evaluating the supremum of each objective function independently, this formulation treats the worst-case realization as a deterministic vector rather than an image set. This offers two key theoretical advantages: it decouples scenario evaluations into tractable single-objective subproblems, and it enables candidate solutions to be compared via standard vector Pareto dominance rather than complex set relations. Despite its conceptual elegance, solving \eqref{eq:robust-counterpart-intro} poses formidable theoretical and numerical challenges. Even when every scenario mapping $H_j(\cdot, \xi_i)$ is continuously differentiable, the pointwise maximum renders each objective $F_j(x)$ non-smooth. Ties between worst-case scenarios create nondifferentiable kinks, and the index set of active worst-case scenarios switches dynamically along search paths \cite{Clarke1990,DemyanovMalozemov}.

To solve robust counterparts of uncertain multiobjective optimization problems (UMOPs), Ehrgott et al.~\cite{EhrgottIdeSchoebel2014} initially employed standard scalarization techniques, particularly the weighted-sum method and the $\epsilon$-constraint approach. However, relying on scalarization techniques introduces notable difficulties and drawbacks, including the compulsory a priori specification of parameters, weighting vectors, or objective priorities that are typically unknown or hard to estimate beforehand, alongside an inability to capture non-convex Pareto fronts. To overcome these inherent limitations of scalarization, substantial research in recent years has focused on advancing robustness concepts and developing direct solution methodologies for dealing with uncertainties in multiobjective optimization (see, e.g., Ide and Sch{\"o}bel \cite{IdeSchoebel2016}, Fliege and Werner \cite{FliegeWerner2014}, and references therein).

The foundational extension of the classical steepest descent method from single-objective to multiobjective optimization was pioneered by Fliege and Svaiter \cite{FliegeSvaiter2000}, providing a parameter-free directional model that ensures convergence to Pareto-critical points, with subsequent worst-case complexity properties rigorously analyzed in \cite{FliegeVazVicente2019}. Over the past two decades, this foundational principle has spurred the development of a comprehensive mathematical theory of direct descent methods for deterministic vector and multiobjective optimization; see, for example, \cite{DrummondSvaiter2005,LucambioPrudente2018}. Among these, first-order steepest-descent schemes \cite{FliegeVazVicente2019,FliegeSvaiter2000}, projected-gradient frameworks \cite{DrummondIusem2004}, Newton-type algorithms \cite{FliegeDrummondSvaiter2009}, and quasi-Newton formulations \cite{AnsaryPanda2015} have been established by embedding parameter-free directional subproblems into Armijo- or Wolfe-type line-search mechanisms.

Nevertheless, traditional descent schemes suffer from an inherent practical drawback: each run of the algorithm traces a single trajectory and converges to an isolated Pareto-stationary solution. In multiobjective decision-making, however, identifying an isolated efficient point is rarely sufficient; modern decision-making prioritizes the reconstruction of a well-distributed, representative approximation of the full Pareto frontier $\mathcal{M}_{\mathrm{PF}}$ in a single run. To overcome this limitation, considerable effort has been directed toward descent strategies that can iteratively manipulate and enrich an entire set of mutually non-dominated solutions. Alongside early two-phase strategies \cite{13c20} and derivative-free extensions \cite{3co20,4co20,5co20,6co20,14co20,17co20}, a landmark conceptual advancement was introduced by Cocchi et al.~\cite{xco20} for unconstrained MOPs through the \emph{front steepest descent} (FSD) algorithm. This set-oriented paradigm was recently generalized by Lapucci et al. \cite{LapucciMansuetoPucci} into the broader \emph{front descent} class---incorporating advanced directions such as Newton, quasi-Newton, and Barzilai--Borwein steps alongside worst-case set complexity bounds---and further extended to nonmonotone line-search frameworks for bound-constrained multiobjective optimization by Mansueto \cite{Mansueto2026}.

In parallel, direct descent methods have also been advanced to tackle the non-smooth minimax vector problem \eqref{eq:robust-counterpart-intro} without scalarization. Kumar et al.~\cite{KumarEtAlSteepest} established a direct robust steepest descent method for UMOPs under finite uncertainty, which was subsequently augmented with maximum- and average-type non-monotone line searches by Kumar and Pant \cite{KumarPantNonmonotone} to accelerate convergence across nonconvex landscapes. In a related vein, Bouza et al. \cite{BouzaQuintanaTammer2021} proposed a first-order steepest descent method for set optimization problems governed by the lower set-less order relation $\le^l$ with finite selections. Other gradient-based extensions to this uncertain domain include robust Newton, robust quasi-Newton, and robust conjugate-gradient methods \cite{KumarEtAlNewton,KumarEtAlQuasiNewton,KumarDagarYao2026,KumarEtAlNCG}.

Despite these remarkable developments, a critical methodological gap persists: existing robust descent schemes for UMOPs \cite{KumarEtAlSteepest,KumarPantNonmonotone,KumarEtAlNewton,KumarEtAlQuasiNewton,KumarEtAlNCG} remain strictly \emph{point-to-point} algorithms, requiring expensive multi-start runs that suffer from solution clustering and severe coverage gaps. On the other hand, the set optimization approach of Bouza et al.~\cite{BouzaQuintanaTammer2021} targets optimistic or selection-specific stationary points rather than the conservative, objective-wise minimax robust frontier, often failing to span trade-off boundaries effectively. Meanwhile, state-of-the-art front descent schemes \cite{xco20,LapucciMansuetoPucci,Mansueto2026} are formulated exclusively for smooth, deterministic objectives and break down under non-smooth minimax scenario switching. Motivated by these limitations, this paper bridges set-oriented front evolution with robust multiobjective optimization by developing a dedicated \emph{robust front steepest descent} (RFSD) method.

By integrating an affine-gap directional model with subset-decoupled quadratic subproblems and set-inclusive extrapolation line searches, the proposed method discovers and refines an entire set of robust efficient solutions concurrently during a single algorithmic execution.

The primary contributions of this paper are summarized as follows:
\begin{enumerate}[leftmargin=*, label=\arabic*.]
	\item \textbf{A set-based robust directional model:} We formulate a robust quadratic subproblem defined over arbitrary coordinate subsets $I \subseteq [m]$ that explicitly incorporates the affine scenario gaps and worst-case subgradient information. This subproblem yields unique subset-descent directions and a computable measure of partial robust stationarity without requiring prior knowledge of the active scenarios.
	
	\item \textbf{Robust front steepest descent (RFSD) method:} We establish the algorithmic architecture of RFSD, tracking a finite, time-varying archive of mutually non-dominated candidate points. At each iteration, search directions are determined only for relevant non-dominated subsets, preventing premature stagnation and promoting broad exploration across the entire robust trade-off boundary.
	
	\item \textbf{RFSD with Armijo (RFSDA) and RFSD with extrapolation Armijo (RFSDEA) line searches:} We propose two algorithmic realizations: RFSDEA, which employs a multi-step forward extrapolation Armijo-type search to densely populate promising robust descent trajectories, and RFSDA, a computationally disciplined single-step variant that preserves directional convergence with minimal function evaluations.
	
	\item \textbf{Convergence and worst-case complexity guarantees:} We prove that the sequence of non-dominated sets generated by the algorithms are well-defined. Utilizing the mathematical machinery of linked sequences, we prove that every accumulation point of the iterative sets is robust Pareto-critical. Under generalized convexity assumptions, we establish that these limit points are globally weakly robust efficient. We generalize to robust descent directions, including quasi-Newton schemes, and establish an optimal $\mathcal{O}(\epsilon^{-2})$ complexity bound for reaching an $\epsilon$-approximate robust critical front.
	
	\item \textbf{Numerical empirical validation:} We conduct comprehensive numerical analysis on some existing test problems. Using Dolan--Mor\'e performance profiles \cite{MoreThuente1994}, hypervolume ($\mathrm{HV}$), spread ($\Delta$), spacing ($\Gamma$), and purity metrics, we demonstrate that RFSD substantially outperforms existing set-valued steepest descent solvers.
\end{enumerate}

The remainder of this paper is structured as follows. Section~\ref{sec:preliminaries} provides the mathematical preliminaries, introduces worst-case robust efficiency concepts, and outlines the Clarke subdifferential for finite minimax objectives. Section~\ref{sec:robust-front-sd} formulates the subset-based robust quadratic subproblem and establishes the properties of the robust descent direction. Section~\ref{sec:robust-front-sd} also presents the complete Robust Front Steepest Descent framework, including the standard Armijo and extrapolation Armijo line-search variants, together with their global convergence analysis and stationarity guarantees. Section~\ref{sec:robust-sdr-complexity} develops the Steepest-Descent-Related directions for Robust Front methods and establishes their worst-case complexity guarantees. Section~\ref{sec:numerical_implementation} presents the numerical test suite, comparative analyses, and performance profiles across convex and non-convex benchmarks. Finally, Section~\ref{sec:conclusions} concludes the paper with concluding remarks and discusses potential directions for future research.
\section{Preliminaries and General Concepts}
\label{sec:preliminaries}
This section introduces the notation and first-order concepts used throughout the paper. Particular attention is given to the fact that the objective-wise worst-case functions are generally nonsmooth even when every scenario function is continuously differentiable. We first recall the componentwise order and basic scalarization properties, and then develop directional derivatives, robust criticality, and a continuous affine-gap model for the finite-scenario
uncertain multiobjective problem. Related background can be found in \cite{Clarke1990,DemyanovMalozemov,FliegeSvaiter2000,
LucambioPrudente2018}.

\textbf{Notation and the componentwise order:} The standard inner product and its induced Euclidean norm are denoted by
\(\langle\cdot,\cdot\rangle\) and \(\|\cdot\|\), respectively. We write $\mathbb{R}_{+}:=\{r\in\mathbb{R}:r\geq0\},
  ~
    \mathbb{R}_{++}:=\{r\in\mathbb{R}:r>0\},$ and, for any positive integer \(q\),
\([q]:=\{1,\ldots,q\}\). The vector whose components are all equal to one
is denoted by
\(\boldsymbol{e}:=(1,\ldots,1)^{\top}\in\mathbb{R}^{m}\). The ordering
cone used in this paper is \(\mathcal{K}:=\mathbb{R}^{m}_{+}\). It is
closed, convex, and pointed, with nonempty interior
\(\operatorname{int}(\mathcal{K})=\mathbb{R}^{m}_{++}\).
Moreover, \(\mathcal{K}\) is self-dual, that is,
\[
    \mathcal{K}^{*}
    :=
    \left\{
        w\in\mathbb{R}^{m}:
        \langle w,y\rangle\geq0
        \text{ for every }y\in\mathcal{K}
    \right\}
    =\mathcal{K}.
\]
For \(y,z\in\mathbb{R}^{m}\), we use the notation
\begin{align*}
    y\preceq z
    &\quad\Longleftrightarrow\quad
    z-y\in\mathcal{K}
    \quad\Longleftrightarrow\quad
    y_{j}\leq z_{j}
    \quad\text{for every }j\in[m],
    \\
    y\prec z
    &\quad\Longleftrightarrow\quad
    z-y\in\operatorname{int}(\mathcal{K})
    \quad\Longleftrightarrow\quad
    y_{j}<z_{j}
    \quad\text{for every }j\in[m],
    \\
    y\preceq_{\neq}z
    &\quad\Longleftrightarrow\quad
    y\preceq z
    \quad\text{and}\quad
    y\neq z.
\end{align*}
 Thus, \(y\preceq_{\neq}z\) means that no component of \(y\) is larger than the corresponding component of \(z\), with strict inequality in at least one component. Define the scalarization function
\(\phi:\mathbb{R}^{m}\to\mathbb{R}\) by $\phi(y):=\displaystyle\max_{j\in[m]}y_{j}.$ Equivalently, if \(e_{1},\ldots,e_{m}\) are the standard basis vectors of
\(\mathbb{R}^{m}\), then
\begin{equation*}
\phi(y)=\max_{j\in[m]}\langle y,e_{j}\rangle.\end{equation*}
\begin{lemma}
	\label{lem:phi-properties}
	For all \(y,z\in\mathbb{R}^{m}\), the following statements hold.
	\begin{enumerate}
		\item\label{2.1(a)} \(\phi(y+z)\leq\phi(y)+\phi(z)\) and \(\phi(y)-\phi(z)\leq\phi(y-z)\).
		\item\label{2.1(b)} If \(y\preceq z\), then \(\phi(y)\leq\phi(z)\). If \(y\prec z\), then \(\phi(y)<\phi(z)\).
		\item\label{2.1(c)} The function \(\phi\) is convex and globally Lipschitz continuous with Lipschitz constant one: $|\phi(y)-\phi(z)|\leq\|y-z\|.$
		\item\label{2.1(d)} \(-\mathbb{R}^{m}_{+} = \{y\in\mathbb{R}^{m}:\phi(y)\leq0\}\) and \(-\mathbb{R}^{m}_{++} = \{y\in\mathbb{R}^{m}:\phi(y)<0\}\).
	\end{enumerate}
\end{lemma}
\begin{proof}
	\it{\ref{2.1(a)}}: For every \(j\in[m]\), $\displaystyle y_{j}+z_{j} \leq \max_{\ell\in[m]}y_{\ell} + \max_{\ell\in[m]}z_{\ell}.$ Taking the maximum over \(j\in[m]\) gives \(\phi(y+z)\leq\phi(y)+\phi(z)\). Applying this inequality to \(y=(y-z)+z\), we obtain \(\phi(y) \leq \phi(y-z)+\phi(z)\), which yields \(\phi(y)-\phi(z)\leq\phi(y-z)\).\\
	\it{\ref{2.1(b)}}: If \(y\preceq z\), then \(y_{j}\leq z_{j}\) for every \(j\in[m]\), and therefore \(\phi(y)\leq\phi(z)\). If \(y\prec z\), define \(\delta:=\displaystyle\min_{j\in[m]}(z_{j}-y_{j})\). Since \(m\) is finite and \(y\prec z\), we have \(\delta>0\). Hence, \(y_{j}\leq z_{j}-\delta\) for every \(j\in[m]\), and consequently \(\phi(y)\leq\phi(z)-\delta<\phi(z)\).\\
	\it{\ref{2.1(c)}}: The function \(\phi\) is the pointwise maximum of finitely many linear functions and is therefore convex. Moreover, by part~(a),
	\[
	\phi(y)-\phi(z) \leq \phi(y-z) \leq \max_{j\in[m]}|y_{j}-z_{j}| \leq \|y-z\|.
	\]
	Interchanging \(y\) and \(z\) gives \(\phi(z)-\phi(y)\leq\|y-z\|\), and therefore \(|\phi(y)-\phi(z)|\leq\|y-z\|\).\\
	\it\ref{2.1(d)}: Finally, \(\phi(y)\leq0\) holds if and only if \(y_{j}\leq0\) for every \(j\in[m]\), which is equivalent to \(y\in -\mathbb{R}^{m}_{+}\). Similarly, \(\phi(y)<0\) holds if and only if \(y_{j}<0\) for every \(j\in[m]\), which is equivalent to \(y\in -\mathbb{R}^{m}_{++}\).
\end{proof}
\textbf{Robust counterpart and efficiency concepts:} Let $\mathcal{U} := \{\xi_{1}, \ldots, \xi_{p}\}$ be a nonempty finite uncertainty set. For every decision $x \in \mathbb{R}^{n}$ and scenario $\xi_{i} \in \mathcal{U}$, let $H(x,\xi_{i}) := \bigl( H_{1}(x,\xi_{i}), \ldots, H_{m}(x,\xi_{i}) \bigr)^{\top}$ be the objective vector. Associated with each $\xi_i \in \mathcal{U}$, we define the parametrized multiobjective problem $\mathcal{P}(\xi_i): \displaystyle\min_{x \in \mathbb{R}^n} H(x,\xi_{i})$. Then, the family $\mathcal{P}(\mathcal{U}) := \{\mathcal{P}(\xi_i) : \xi_i \in \mathcal{U}\}$ denotes the uncertain multiobjective optimization problem.
\begin{definition}[Robust Efficiency \cite{EhrgottIdeSchoebel2014}]
	\label{def:robust_efficiency} For the $\mathcal{P}(\mathcal{U})$, let the scenario-induced set-valued mapping for any decision $x \in \mathbb{R}^n$ be denoted by $\mathcal{F}(x; \mathcal{U}) := \bigl\{ H(x, \xi) \in \mathbb{R}^m : \xi \in \mathcal{U} \bigr\}.$ A candidate point $\bar{x} \in \mathbb{R}^n$ is termed:
	\begin{enumerate}[label=(\roman*)]
		\item \emph{robust weakly efficient} for $\mathcal{P}(\mathcal{U})$ if there is no alternative $x \in \mathbb{R}^n \setminus \{\bar{x}\}$ such that 
		$
		\mathcal{F}(x; \mathcal{U}) \subseteq \mathcal{F}(\bar{x}; \mathcal{U}) - \operatorname{int}(\mathbb{R}^m_+);
		$
		
		\item \emph{robust efficient} for $\mathcal{P}(\mathcal{U})$ if there does not exist any $x \in \mathbb{R}^n \setminus \{\bar{x}\}$ satisfying
		$
		\mathcal{F}(x; \mathcal{U}) \subseteq \mathcal{F}(\bar{x}; \mathcal{U}) - (\mathbb{R}^m_+ \setminus \{0\}) ~ \text{and} ~ \mathcal{F}(x; \mathcal{U}) \ne \mathcal{F}(\bar{x}; \mathcal{U});
		$
	\end{enumerate}
\end{definition}
Every robust efficient solution is weakly robust efficient, but the converse need not hold. The vectors \(F(\bar{x})\) corresponding to robust efficient and weakly robust efficient solutions are called robust nondominated and weakly robust nondominated objective vectors, respectively.
\begin{assumption}
\label{ass:scenario-C1}
For every \(j\in[m]\) and \(i\in[p]\), the scenario function
$H_{j}(\cdot,\xi_{i}):
    \mathbb{R}^{n}\longrightarrow\mathbb{R}$
is continuously differentiable.
\end{assumption}
For a continuously differentiable vector-valued mapping
\(G:\mathbb{R}^{n}\to\mathbb{R}^{q}\), its Jacobian at \(x\) is denoted by
$JG(x)\in\mathbb{R}^{q\times n}$ and is defined by
$$[JG(x)]_{r\ell}
    :=
    \frac{\partial G_{r}(x)}{\partial x_{\ell}},
    ~
    r\in[q],
    ~
    \ell\in[n].$$
If the function \(g:\mathbb{R}^{n}\to\mathbb{R}\) is convex, then a vector \(z\in\mathbb{R}^{n}\) is called a
subgradient of \(g\) at \(x\) if $g(y)\geq g(x)+\langle z,y-x\rangle,
    ~
    \text{for every }y\in\mathbb{R}^{n}.$
The set of all subgradients of \(g\) at \(x\) is called the convex subdifferential of \(g\) at \(x\) and is denoted by \(\partial g(x)\). For each \(j\in[m]\), define the objective-wise worst-case function by \(F_{j}(x) := \displaystyle\max_{i\in[p]}H_{j}(x,\xi_{i}).\)
The robust objective vector is $F(x)
    :=
    \bigl(
        F_{1}(x),
        \ldots,
        F_{m}(x)
    \bigr)^{\top}.$
The robust counterpart of $\mathcal{P(U)}$ is
\begin{equation}
\label{eq:RMOP-section2}
    \operatorname{minimize}_{\mathbb{R}^{m}_{+}}\;F(x),
    \qquad x\in\mathbb{R}^{n}.\tag{$\mathcal{RMP}$}
\end{equation}
\begin{definition}
\label{def:robust-efficiency}
A point \(\bar{x}\in\mathbb{R}^{n}\) is called
\begin{enumerate}
    \item[(a)] an \emph{efficient solution} of
    \eqref{eq:RMOP-section2} if there is no \(x\in\mathbb{R}^{n}\)
    satisfying
    \(F(x)\preceq_{\neq}F(\bar{x});\)
    \item[(b)] an  \emph{weakly efficient solution} of
    \eqref{eq:RMOP-section2} if there is no \(x\in\mathbb{R}^{n}\)
    satisfying
    \(F(x)\prec F(\bar{x}).\)
\end{enumerate}
Local  efficiency and local weak  efficiency are obtained by
requiring the corresponding condition only for \(x\) in some neighbourhood
of \(\bar{x}\).
\end{definition}
\begin{remark}
	\label{rem:motivation_owcp_benefits}
	According to Theorem~4.11 (Ehrgott et al. \cite{EhrgottIdeSchoebel2014}), solving (\ref{eq:RMOP-section2}) inherently yields robust efficient decisions for $\mathcal{P}(\mathcal{U})$. This foundational link provides two distinct computational benefits: it eliminates the need to handle cumbersome set-order relations arising in set-based robustness, and it reduces the uncertain multiobjective problem to a deterministic vector framework that can be directly addressed via standard gradient-based Pareto descent schemes.
\end{remark}
For every objective \(j\in[m]\), define its active scenario set at \(x\) by
   $ I_{j}(x)
    :=
    \left\{
        i\in[p]:
        H_{j}(x,\xi_{i})=F_{j}(x)
    \right\}.$
Because \([p]\) is finite and nonempty, \(I_{j}(x)\) is nonempty for every
\(x\) and \(j\). Define the complete active index set by
\begin{equation*}
    \mathcal{A}(x)
    :=
    \left\{
        (j,i):
        j\in[m],\;
        i\in I_{j}(x)
    \right\}.
\end{equation*}
\textbf{Directional derivatives of the worst-case objectives:}
\label{subsec:directional-derivatives} For a real-valued function
\(g:\mathbb{R}^{n}\to\mathbb{R}\), its one-sided directional derivative
at \(x\) in the direction \(d\), whenever it exists, is
\begin{equation*}
    g'(x;d)
    :=
    \lim_{t\downarrow0}
    \frac{g(x+td)-g(x)}{t}.
\end{equation*}

\begin{theorem}
\label{thm:finite-max-directional}
Suppose that Assumption~\ref{ass:scenario-C1} holds. Then, for every \(j\in[m]\), the robust objective \(F_{j}\) is continuous, locally Lipschitz continuous, and directionally differentiable. Moreover,
\begin{equation}
\label{eq:Fj-directional-formula}
    F_{j}'(x;d)
    =
   \displaystyle \max_{i\in I_{j}(x)}
    \left\langle
        \nabla_{x}H_{j}(x,\xi_{i}),d
    \right\rangle
\end{equation}
for every \(x,d\in\mathbb{R}^{n}\). If, in addition, every \(H_{j}(\cdot,\xi_{i})\) is convex, then
\(F_{j}\) is convex and
\begin{equation}
\label{eq:Fj-subdifferential}
    \partial F_{j}(x)
    =
    \operatorname{conv}
    \left\{
        \nabla_{x}H_{j}(x,\xi_{i}):
        i\in I_{j}(x)
    \right\}.
\end{equation}
\end{theorem}

\begin{proof}
Fix \(j\in[m]\). Since \(F_{j}\) is the pointwise maximum of finitely many continuous functions, it is continuous.
Let \(B\subset\mathbb{R}^{n}\) be a compact convex neighborhood of a given point. Continuity of the gradients and finiteness of \([p]\) imply
that
\[
    M_{B}
    :=
   \displaystyle \max_{i\in[p]}
   \displaystyle \max_{z\in B}
    \|\nabla_{x}H_{j}(z,\xi_{i})\|
    <\infty.
\]
By the mean-value estimate, one has
\[
    |H_{j}(x,\xi_{i}) - H_{j}(y,\xi_{i})| \leq M_{B}\|x - y\|, \quad \forall x,y \in B, \; \forall i \in [p].
\] Since $\left|
       \displaystyle \max_{i}a_{i}-\max_{i}b_{i}
    \right|
    \leq
   \displaystyle \max_{i}|a_{i}-b_{i}|,$
we obtain
\(|F_{j}(x)-F_{j}(y)| \leq M_{B}\|x-y\|.\)
Thus, \(F_{j}\) is locally Lipschitz continuous.\\
We next prove \eqref{eq:Fj-directional-formula}. Fix \(x,d\) and write
\(I:=I_{j}(x).\)
If \(I\neq[p]\), define $\delta
    :=
    \displaystyle\min_{i\notin I}
    \bigl(F_{j}(x)-H_{j}(x,\xi_{i})\bigr)>0.$
By continuity and finiteness of the scenario set, there exists \(\varepsilon>0\) such that no index outside \(I\) can exceed all the indices in \(I\) whenever \(t\in(0,\varepsilon)\). Hence, for all sufficiently small \(t>0\), $ F_{j}(x+td)
    =
   \displaystyle \max_{i\in I}H_{j}(x+td,\xi_{i}).$
The equality is immediate when \(I=[p]\). For every \(i\in I\), continuous differentiability gives
\[
    H_{j}(x+td,\xi_{i})
    =
    F_{j}(x)
    +
    t\left\langle
        \nabla_{x}H_{j}(x,\xi_{i}),d
    \right\rangle
    +
    o_{i}(t),
\]
where \(o_{i}(t)/t\to0\) as \(t\downarrow0\). Therefore,
\[
    \frac{F_{j}(x+td)-F_{j}(x)}{t}
    =
   \displaystyle \max_{i\in I}
    \left\{
        \left\langle
            \nabla_{x}H_{j}(x,\xi_{i}),d
        \right\rangle
        +
        \frac{o_{i}(t)}{t}
    \right\}.
\]
Passing to the limit proves \eqref{eq:Fj-directional-formula}. Suppose now that every \(H_{j}(\cdot,\xi_{i})\) is convex. Their pointwise maximum \(F_{j}\) is then convex. If \(i\in I_{j}(x)\), then
\begin{align*}
    F_{j}(y)
    &\geq
    H_{j}(y,\xi_{i})
    \\
    &\geq
    H_{j}(x,\xi_{i})
    +
    \left\langle
        \nabla_{x}H_{j}(x,\xi_{i}),y-x
    \right\rangle
    \\
    &=
    F_{j}(x)
    +
    \left\langle
        \nabla_{x}H_{j}(x,\xi_{i}),y-x
    \right\rangle.
\end{align*}
Thus, every active gradient is a subgradient of \(F_{j}\), and hence $\operatorname{conv}
    \left\{
        \nabla_{x}H_{j}(x,\xi_{i}):
        i\in I_{j}(x)
    \right\}
    \subseteq
    \partial F_{j}(x).$
For the reverse inclusion, define $Q
    :=
    \operatorname{conv}
    \left\{
        \nabla_{x}H_{j}(x,\xi_{i}):
        i\in I_{j}(x)
    \right\}.$
Suppose that \(z\in\partial F_{j}(x)\) but \(z\notin Q\). By the strict separation theorem, there exists \(d\in\mathbb{R}^{n}\) such that $\langle z,d\rangle
    >
   \displaystyle \max_{q\in Q}\langle q,d\rangle
    =
    F_{j}'(x;d).$
On the other hand, the subgradient inequality applied to \(x+td\) gives $F_{j}(x+td)
    \geq
    F_{j}(x)+t\langle z,d\rangle.$
Dividing by \(t>0\) and letting \(t\downarrow0\), we obtain
\(F_{j}'(x;d)\geq\langle z,d\rangle,\) which is a contradiction. Therefore, \(z\in Q\), proving
\eqref{eq:Fj-subdifferential}.
\end{proof}
Define the vector directional derivative by 
$F'(x;d)
    :=
    \bigl(
        F_{1}'(x;d),
        \ldots,
        F_{m}'(x;d)
    \bigr)^{\top}.$
The exact first-order robust descent function is defined by
\begin{equation}
\label{eq:Phi-definition}
    \Phi(x,d)
    :=
    \phi\bigl(F'(x;d)\bigr)
    =
   \displaystyle \max_{j\in[m]}
   \displaystyle \max_{i\in I_{j}(x)}
    \left\langle
        \nabla_{x}H_{j}(x,\xi_{i}),d
    \right\rangle.
\end{equation}
Now we define robust descent direction and robust criticality for problem (\ref{eq:RMOP-section2}).
\begin{definition}
\label{def:robust-descent-criticality}
A vector \(d\in\mathbb{R}^{n}\) is called
\begin{enumerate}
    \item[(a)] a \emph{robust descent direction} for \(F\) at \(x\) if
    there exists \(\varepsilon>0\) such that $F(x+td)\prec F(x),
        ~
        \text{for every }t\in(0,\varepsilon);$
    
    \item[(b)] a \emph{robust first-order descent direction} at \(x\) if
    \(F'(x;d)\in-\mathbb{R}^{m}_{++},\)
    or equivalently,
    \(\Phi(x,d)<0.\)
\end{enumerate}
A candidate point $x$ is termed \emph{robust critical} whenever it admits no direction of robust first-order decrease; that is, $ \Phi(x,d) \ge 0 \quad \forall d \in \mathbb{R}^{n}.$
\end{definition}
Below, we formalize the relationship between descent directions and necessary optimality conditions for~\eqref{eq:RMOP-section2}.
\begin{proposition}
\label{prop:descent-and-necessary}
Suppose that Assumption~\ref{ass:scenario-C1} holds.
\begin{enumerate}
    \item\label{prop2.8(a)} Every robust first-order descent direction is a robust
    descent direction.
    \item\label{prop2.8(b)} Every locally weakly robust efficient solution of
    \eqref{eq:RMOP-section2} is robust critical. Consequently, every
    locally robust efficient solution is robust critical.
\item\label{prop2.8(c)} A point \(x\) is robust critical if and only if
   $ 0
        \in
        \operatorname{conv}
        \left\{
            \nabla_{x}H_{j}(x,\xi_{i}):
            (j,i)\in\mathcal{A}(x)
        \right\}.$
\end{enumerate}
\end{proposition}
\begin{proof}
\it{\ref{prop2.8(a)}}: If \(d\) is a robust first-order descent direction, then $F_{j}'(x;d)<0, ~
    \text{for every }j\in[m]$.
By the definition of the directional derivative, for every \(j\) there
exists \(\varepsilon_{j}>0\) such that
\(\frac{F_{j}(x+td)-F_{j}(x)}{t}<0\)
whenever \(t\in(0,\varepsilon_{j})\). Taking $ \varepsilon
    :=
    \displaystyle\min_{j\in[m]}\varepsilon_{j}>0,$
we obtain $ F(x+td)\prec F(x)
    ~
    \text{for every }t\in(0,\varepsilon).$
This proves part~(a).\\
\ref{prop2.8(b)}: Let \(\bar{x}\) be locally weakly robust efficient. If \(\bar{x}\) were
not robust critical, there would exist \(d\in\mathbb{R}^{n}\) satisfying
\(\Phi(\bar{x},d)<0.\)
Part~\ref{prop2.8(a)} would imply
\(F(\bar{x}+td)\prec F(\bar{x})\)
for every sufficiently small \(t>0\), contradicting local weak robust efficiency. Hence \(\bar{x}\) is robust critical. Since every locally robust efficient solution is locally weakly robust efficient, the second claim follows.
\\
\ref{prop2.8(c)}: Define $Q(x)
    :=
    \operatorname{conv}
    \left\{
        \nabla_{x}H_{j}(x,\xi_{i}):
        (j,i)\in\mathcal{A}(x)
    \right\}.$
If \(0\in Q(x)\), then, for every \(d\), $  \Phi(x,d)
    =
   \displaystyle \max_{q\in Q(x)}\langle q,d\rangle
    \geq
    \langle0,d\rangle
    =
    0.$
Therefore, \(x\) is robust critical.

Conversely, suppose that \(0\notin Q(x)\). Since \(Q(x)\) is compact and convex, the strict separation theorem provides
\(d\in\mathbb{R}^{n}\) and \(\gamma>0\) such that $ \langle q,d\rangle
    \leq
    -\gamma
    ,~
    \text{for every }q\in Q(x).$ Consequently, $ \Phi(x,d)
    =
    \displaystyle\max_{q\in Q(x)}\langle q,d\rangle
    \leq
    -\gamma
    <
    0.$ Thus, \(x\) is not robust critical.
\end{proof}
The following proposition gives sufficient robust optimality in the convex case for problem (\ref{eq:RMOP-section2}).
\begin{proposition}
\label{prop:critical-sufficient-convex}
Suppose that every scenario function
\(H_{j}(\cdot,\xi_{i})\) is convex. Then every robust critical point is a
globally weakly robust efficient solution of \eqref{eq:RMOP-section2}.
\end{proposition}

\begin{proof}
By Theorem~\ref{thm:finite-max-directional}, every \(F_{j}\) is convex.
Let \(x\) be robust critical. Suppose, for contradiction, that there
exists \(y\in\mathbb{R}^{n}\) such that
\(F(y)\prec F(x).\)
For a convex function, the directional derivative satisfies
\(F_{j}'(x;y-x) \leq F_{j}(y)-F_{j}(x) < 0.\)
Indeed, convexity gives
\[
    F_{j}\bigl(x+t(y-x)\bigr)
    \leq
    (1-t)F_{j}(x)+tF_{j}(y)
\]
for every \(t\in(0,1)\). Subtracting \(F_{j}(x)\), dividing by \(t\),
and letting \(t\downarrow0\) gives the claimed inequality. Therefore,
\[
    \Phi(x,y-x)
    =
   \displaystyle \max_{j\in[m]}F_{j}'(x;y-x)
    <
    0,
\]
contradicting robust criticality. Hence \(x\) is globally weakly robust
efficient.
\end{proof}

\textbf{A robust continuous affine-gap model:}
\label{subsec:affine-gap}
The exact function \(\Phi\) in \eqref{eq:Phi-definition} depends on the active scenario sets \(I_{j}(x)\). Although it exactly represents the directional derivatives of the robust objectives, its dependence on \(x\) need not be continuous when the active scenario changes. Define the scenario gaps by
\begin{equation*}
    \delta_{ji}(x)
    :=
    H_{j}(x,\xi_{i})-F_{j}(x)
    \leq
    0.
\end{equation*}
The continuous affine-gap model is
\begin{equation}
\label{eq:Psi-section2}
    \Psi(x,d)
    :=
   \displaystyle \max_{j\in[m]}\max_{i\in[p]}
    \left\{
        \delta_{ji}(x)
        +
        \left\langle
            \nabla_{x}H_{j}(x,\xi_{i}),d
        \right\rangle
    \right\}.
\end{equation}
An inactive scenario has a negative gap, whereas an active scenario has zero gap.
\par Properties of the affine-gap function are given below.
\begin{lemma}
\label{lem:Psi-properties}
Under Assumption~\ref{ass:scenario-C1}, the following statements hold.
\begin{enumerate}
    \item\label{lem2.10(a)} Joint continuity on $\mathbb{R}^n \times \mathbb{R}^n$ holds for $\Psi$, while for any fixed $x \in \mathbb{R}^n$, the mapping $d \mapsto \Psi(x,d)$ is real-valued and convex.
    \item\label{lem2.10(b)} For every \(x,d\in\mathbb{R}^{n}\),
    \(\Phi(x,d)\leq\Psi(x,d), ~ \Psi(x,0)=0.\)

    \item\label{lem2.10(c)} If \(\Psi(x,d)<0\), then \(d\) is a robust first-order descent direction and therefore a robust descent direction at \(x\).

    \item\label{lem2.10(d)} There exists a direction \(d\) satisfying \(\Phi(x,d)<0\) if and only if there exists a direction \(s\)
    satisfying \(\Psi(x,s)<0\). Consequently,
    \begin{equation*}
    \label{eq:critical-Psi-equivalence}
        x \text{ satisfies robust criticality}
\quad\Longleftrightarrow\quad
\Psi(x,d) \geq 0, \quad \forall d \in \mathbb{R}^{n}.
\end{equation*}
\end{enumerate}
\end{lemma}
\begin{proof}
\it\ref{lem2.10(a)}: For each fixed pair \((j,i)\), the function
 $   (x,d)
    \longmapsto
    \delta_{ji}(x)
    +
    \left\langle
        \nabla_{x}H_{j}(x,\xi_{i}),d
    \right\rangle
$
is continuous because \(H_{j}(\cdot,\xi_{i})\) is continuously differentiable and \(F_{j}\) is continuous. Since \(\Psi\) is formed by taking the maximum over finitely many continuous components, its continuity follows immediately. For fixed \(x\), every term in the maximum is affine in \(d\), so \(\Psi(x,\cdot)\) is convex and finite.\\
\ref{lem2.10(b)}:: If \(i\in I_{j}(x)\), then \(\delta_{ji}(x)=0\). Since the maximum defining \(\Psi\) includes every active pair,
\begin{align*}
    \Psi(x,d)
    &\geq
   \displaystyle \max_{j\in[m]}
   \displaystyle \max_{i\in I_{j}(x)}
    \left\langle
        \nabla_{x}H_{j}(x,\xi_{i}),d
    \right\rangle=
    \Phi(x,d).
\end{align*}
Furthermore, every gap satisfies \(\delta_{ji}(x)\leq0\), and at least one gap is zero for each objective. Therefore,
\(\Psi(x,0)=0.\)\\
\ref{lem2.10(c)}: If \(\Psi(x,d)<0\), then
\(\Phi(x,d)\leq\Psi(x,d)<0.\) Therefore, \(d\) is a robust first-order descent direction. Proposition~\ref{prop:descent-and-necessary} then shows that \(d\) is a robust descent direction.\\ 
\ref{lem2.10(d)}: If \(\Psi(x,s)<0\), then
\(\Phi(x,s)\leq\Psi(x,s)<0.\)
Conversely, suppose that
\(\Phi(x,d)<0\)
and define
\(\eta:=-\Phi(x,d)>0.\)
For every active pair \((j,i)\in\mathcal{A}(x)\),
\[
    \delta_{ji}(x)
    +
    \left\langle
        \nabla_{x}H_{j}(x,\xi_{i}),td
    \right\rangle
    \leq
    -t\eta~\text{
for every }~t>0.\]
For every inactive pair, \(\delta_{ji}(x)<0\). Since there are only finitely many inactive pairs, there exists \(\bar{t}>0\) such that
\[
    \delta_{ji}(x)
    +
    t\left\langle
        \nabla_{x}H_{j}(x,\xi_{i}),d
    \right\rangle
    \leq
    -t\eta
\]
for every inactive pair whenever \(t\in(0,\bar{t})\). Hence,
\(\Psi(x,td)\leq-t\eta<0\)
for every \(t\in(0,\bar{t})\). Taking \(s=td\) proves the converse implication. The robust-criticality characterization follows directly.
\end{proof}
\section{Robust Extension of the Front Steepest Descent Scheme}
\label{sec:robust-front-sd}
Here, we generalize steepest descent schemes across entire non-dominated fronts to handle the robust multiobjective model~\eqref{eq:RMOP-section2}. Throughout, we adhere to the notation and definitions established in Section~\ref{sec:preliminaries}.

\textbf{Partial Subproblems and Robust Descent Directions:} Let \(x\in\mathbb{R}^n\) and consider a non-empty subset of objective indices \(I\subseteq[m]\). We denote by \(F_I(x)\in\mathbb{R}^{|I|}\) the vector containing the components \(F_j(x)\) for all \(j\in I\). The partial affine-gap continuous model with respect to \(I\) is defined for all \(d\in\mathbb{R}^n\) by :
\begin{equation}
\label{eq:Psi-I-def}
    \Psi_I(x,d)
    :=
  \displaystyle \max_{j\in[m]}\max_{i\in[p]}
    \left\{
        \delta_{ji}(x)
        +
        \left\langle
            \nabla_x H_j(x,\xi_i), d
        \right\rangle
    \right\},
\end{equation}
where \(\delta_{ji}(x) = H_j(x,\xi_i) - F_j(x) \le 0\) . When \(I=[m]\), \(\Psi_{[m]}(x,d)\equiv\Psi(x,d)\) as defined in~\eqref{eq:Psi-section2} .\\
We define the partial robust steepest descent subproblem as :
\begin{equation}
\label{eq:partial-subproblem}
    \min_{d\in\mathbb{R}^n}
    \left\{
        \Psi_I(x,d) + \frac{1}{2}\|d\|^2
    \right\}.
\end{equation}
Since \(d\mapsto\Psi_I(x,d)\) is convex and finite by Lemma~\ref{lem:Psi-properties}, the objective in~\eqref{eq:partial-subproblem} is strongly convex with modulus $1$ and coercive . Hence, it admits a unique optimal solution, which we denote by \(v^I(x)\):
\begin{equation}
\label{eq:vI-def}
    v^I(x)
    :=
    \arg\min_{d\in\mathbb{R}^n}
    \left\{
        \Psi_I(x,d) + \frac{1}{2}\|d\|^2
    \right\}.
\end{equation}
The optimal value of~\eqref{eq:partial-subproblem} is denoted by \(\pi^I(x)\):
\begin{equation}
\label{eq:thetaI-def}
    \pi^I(x)
    :=
    \min_{d\in\mathbb{R}^n}
    \left\{
        \Psi_I(x,d) + \frac{1}{2}\|d\|^2
    \right\}
    =
    \Psi_I\bigl(x,v^I(x)\bigr) + \frac{1}{2}\|v^I(x)\|^2.
\end{equation}
When \(I=[m]\), we simply write \(v(x):=v^{[m]}(x)\) and \(\pi(x):=\pi^{[m]}(x)\).\\
The subproblem~\eqref{eq:partial-subproblem} is equivalent to the strictly convex quadratic program (QP) :
\begin{equation}
\label{eq:partial-QP}
\begin{aligned}
    \min_{d\in\mathbb{R}^n,\;t\in\mathbb{R}}\quad & t + \frac{1}{2}\|d\|^2 \\
    \text{s.t.}\quad & \delta_{ji}(x) + \langle\nabla_x H_j(x,\xi_i),d\rangle \le t, \quad \forall j\in I,\;\forall i\in[p].
\end{aligned}
\end{equation}
The Slater constraint qualification holds for~\eqref{eq:partial-QP} at \((d,t)=(0,1)\) because \(\delta_{ji}(x)\le 0 < 1\) . Therefore, there exist non-negative Lagrange multipliers \(\lambda_{ji}\ge0\) for all \(j\in I\) and \(i\in[p]\) such that the Karush--Kuhn--Tucker (KKT) conditions hold :
\begin{align}
    &\sum_{j\in I}\sum_{i=1}^p \lambda_{ji} = 1, \label{eq:kkt-sum}\\
    &v^I(x) = -\sum_{j\in I}\sum_{i=1}^p \lambda_{ji}\nabla_x H_j(x,\xi_i), \label{eq:kkt-grad}\\
    &\lambda_{ji}\left(\delta_{ji}(x) + \langle\nabla_x H_j(x,\xi_i),v^I(x)\rangle - t^I(x)\right) = 0, \quad \forall j\in I,\;i\in[p]. \label{eq:kkt-comp}
\end{align}
\begin{proposition}\label{prop:ext-cocchi-1}
Let \(v:\mathbb{R}^n\to\mathbb{R}^n\) and \(\pi:\mathbb{R}^n\to\mathbb{R}\) be defined as in~\eqref{eq:vI-def} and~\eqref{eq:thetaI-def} with \(I=[m]\). Under Assumption~\ref{ass:scenario-C1}, the following statements hold :
\begin{enumerate}
    \item\label{prop3.1(a)} \(\pi(x)\le0\) for all \(x\in\mathbb{R}^n\) ;
    \item\label{prop3.1(b)} \(x^*\) is robust critical if and only if \(\pi(x^*)=0\) ;
    \item\label{prop3.1(c)} the mappings \(x\mapsto v(x)\) and \(x\mapsto\pi(x)\) are continuous on \(\mathbb{R}^n\);
    \item\label{prop3.1(d)} for any compact set \(C\subset\mathbb{R}^n\), there exists \(M_C>0\) such that \(\|v(x)\|\le M_C\) for all \(x\in C\) .
\end{enumerate}
\end{proposition}
\begin{proof}
\it\ref{prop3.1(a)}: By Lemma~\ref{lem:Psi-properties}(\ref{lem2.10(b)}), \(\Psi(x,0)=0\) . Evaluating the objective of~\eqref{eq:partial-subproblem} at the feasible vector \(d=0\) gives :
\[
    \pi(x) \le \Psi(x,0) + \frac{1}{2}\|0\|^2 = 0.
\]
\ref{prop3.1(b)}: By Lemma~\ref{lem:Psi-properties}(\ref{lem2.10(d)}), \(x^*\) is robust critical if and only if \(\Psi(x^*,d)\ge0\) for every \(d\in\mathbb{R}^n\) . 
Suppose \(x^*\) is robust critical . Then \(\Psi(x^*,d)+\frac{1}{2}\|d\|^2 \ge \frac{1}{2}\|d\|^2 \ge 0\) for all \(d\in\mathbb{R}^n\), which implies \(\pi(x^*)\ge0\) . Combining this with part~(i) yields \(\pi(x^*)=0\) .

Conversely, suppose \(\pi(x^*)=0\) . From~\eqref{eq:thetaI-def},
\[
    \frac{1}{2}\|v(x^*)\|^2 = \pi(x^*) - \Psi\bigl(x^*,v(x^*)\bigr) = -\Psi\bigl(x^*,v(x^*)\bigr).
\]
Since \(d=0\) gives \(\Psi(x^*,0)+\frac{1}{2}\|0\|^2 = 0 = \pi(x^*)\), and the minimizer of~\eqref{eq:partial-subproblem} is unique, we must have \(v(x^*)=0\) . From~\eqref{eq:kkt-grad},
\[
    0 = \sum_{j=1}^m \sum_{i=1}^p \lambda_{ji}\nabla_x H_j(x^*,\xi_i), \qquad \sum_{j=1}^m\sum_{i=1}^p \lambda_{ji} = 1, \quad \lambda_{ji}\ge0.
\]
Moreover, \(\pi(x^*)=0\) implies \(t(x^*)=0\) . For any inactive scenario \(i\notin I_j(x^*)\), \(\delta_{ji}(x^*)<0\) . If \(\lambda_{ji}>0\), complementary slackness~\eqref{eq:kkt-comp} requires \(\delta_{ji}(x^*)+\langle\nabla_x H_j(x^*,\xi_i),0\rangle - 0 = \delta_{ji}(x^*) = 0\), a contradiction . Hence, \(\lambda_{ji}=0\) whenever \(i\notin I_j(x^*)\) . Thus,
   $ 0 \in \operatorname{conv}\left\{ \nabla_x H_j(x^*,\xi_i) : (j,i)\in\mathcal{A}(x^*) \right\},$
which proves by Proposition~\ref{prop:descent-and-necessary} (\ref{prop2.8(c)}) that \(x^*\) is robust critical .\\
\ref{prop3.1(c)}: The objective function \((x,d)\mapsto \Psi(x,d) + \frac{1}{2}\|d\|^2\) is jointly continuous on \(\mathbb{R}^n\times\mathbb{R}^n\) and strongly convex with modulus one with respect to \(d\). Due to the uniform coercivity induced by the quadratic term \(\frac{1}{2}\|d\|^2\), standard stability results for strictly convex parametric optimization problems imply that the optimal value function \(\pi(x)\) is continuous and the unique minimizer mapping \(v(x)\) is continuous on \(\mathbb{R}^n\).
\\
\ref{prop3.1(d)}: By Assumption~\ref{ass:scenario-C1}, for any compact set \(C\subset\mathbb{R}^n\), \(M_C :=\displaystyle \max_{j\in[m]}\max_{i\in[p]}\max_{z\in C}\|\nabla_x H_j(z,\xi_i)\| < \infty\) . From~\eqref{eq:kkt-sum} and~\eqref{eq:kkt-grad}, for any \(x\in C\) :
\[
    \|v(x)\| \le \sum_{j=1}^m\sum_{i=1}^p \lambda_{ji}\|\nabla_x H_j(x,\xi_i)\| \le M_C \sum_{j=1}^m\sum_{i=1}^p \lambda_{ji} = M_C.
\]
This completes the proof .
\end{proof}
\begin{proposition}
\label{prop:ext-cocchi-3}
Suppose Assumption~\ref{ass:scenario-C1} holds . If \(x_c\in\mathbb{R}^n\) is not a robust critical point for~\eqref{eq:RMOP-section2}, then for any non-empty index subset \(I\subseteq[m]\),
\begin{equation*}
\label{eq:thetaI-negative}
    \pi^I(x_c) \le \pi(x_c) < 0.
\end{equation*}
\end{proposition}
\begin{proof}
For any \(d\in\mathbb{R}^n\) and any non-empty subset \(I\subseteq[m]\), the definition~\eqref{eq:Psi-I-def} directly yields:
\[
    \Psi_I(x_c,d)
    =
  \displaystyle \max_{j\in[m]}\max_{i\in[p]}
    \left\{
        \delta_{ji}(x_c) + \langle\nabla_x H_j(x_c,\xi_i),d\rangle
    \right\}
    \le
   \displaystyle \max_{j\in[m]}\max_{i\in[p]}
    \left\{
        \delta_{ji}(x_c) + \langle\nabla_x H_j(x_c,\xi_i),d\rangle
    \right\}
    =
    \Psi(x_c,d).
\]
Adding \(\frac{1}{2}\|d\|^2\) to both sides and taking the infimum over all \(d\in\mathbb{R}^n\), we obtain:
\[
    \pi^I(x_c)
    =
    \min_{d\in\mathbb{R}^n} \left\{ \Psi_I(x_c,d) + \frac{1}{2}\|d\|^2 \right\}
    \le
    \min_{d\in\mathbb{R}^n} \left\{ \Psi(x_c,d) + \frac{1}{2}\|d\|^2 \right\}
    =
    \pi(x_c).
\]
Since \(x_c\) is not robust critical, Proposition~\ref{prop:ext-cocchi-1}(\ref{prop3.1(b)}) guarantees that \(\pi(x_c) < 0\) . Therefore, \(\pi^I(x_c) \le \pi(x_c) < 0\).
\end{proof}
\textbf{Non-Dominated Sets with Respect to Subsets of Objectives:}
\label{subsec:subsets-nondom}
Non-dominated solutions associated with an index collection $I$ are characterized below.
\begin{definition}
\label{def:nondom-I}
Let $I \subseteq [m]$ be a non-empty collection of objective indices. A finite set \(\mathcal{N}^I\subset\mathbb{R}^n\) is said to be a \emph{non-dominated set of points with respect to \(I\)} if, for every \(x\in \mathcal{N}^I\), there does not exist any \(y\in \mathcal{N}^I\) such that $F_I(y) \preceq_{\neq} F_I(x).$
\end{definition}
Given two points \(x, y\in\mathbb{R}^n\), a subset \(I\subseteq[m]\), and a scalar \(\mu>0\), we say that \(x\) is \emph{not weakly better} than \(y\) with respect to \(I\) with margin \(\mu\) if
 $   F_I(x) - \mu\boldsymbol{e}_I \not\prec F_I(y),$
where \(\boldsymbol{e}_I:=(1,\ldots,1)^\top\in\mathbb{R}^{|I|}\). Equivalently, there exists at least one index \(h\in I\) such that \(F_h(y) \le F_h(x) - \mu\).

\subsection{Robust Front Steepest Descent Method with Armijo Line Search}
\label{subsec:backtracking-analysis}
Let \(L_k \subset \mathbb{R}^n\) denote the current finite archive of mutually robust non-dominated points at iteration \(k\). For a chosen index subset \(I\subseteq[m]\), let \(\widetilde{\mathcal{N}}_k^I\) be the set of points in \(\widetilde{\mathcal{N}}_k\) that are non-dominated with respect to \(F_I\):
\begin{equation*}
\label{eq:subarchive-def}
    \widetilde{\mathcal{N}}_k^I
    :=
    \left\{
        x \in \widetilde{\mathcal{N}}_k :
        \nexists\, y \in \widetilde{\mathcal{N}}_k \text{ such that } F_I(y) \preceq_{\neq} F_I(x)
    \right\}.
\end{equation*}

Algorithm~\ref{alg:robust-armijo} details the Armijo-type line search over the current non-dominated archive.

\begin{algorithm}[H]
\caption{Robust Armijo Line Search}
\label{alg:robust-armijo}
\begin{algorithmic}[1]
\Require Anchor point \(x_c\in\widetilde{\mathcal{N}}_k^I\), descent direction \(v^I(x_c)\), value \(\pi^I(x_c)<0\), sub-archive \(\widetilde{\mathcal{N}}_k^I\), \(\Delta>0\), \(\delta\in(0,1)\), \(\gamma\in(0,1)\).
\Ensure Step length \(\alpha\).
\State Set \(\alpha \leftarrow \Delta\).
\While{\(\exists\, x_j\in\widetilde{\mathcal{N}}_k^I\) such that \(F_I(x_j) + \gamma\alpha\pi^I(x_c)\boldsymbol{e}_I \prec F_I\bigl(x_c + \alpha v^I(x_c)\bigr)\)}
    \State \(\alpha \leftarrow \delta\alpha\)
\EndWhile
\State \Return \(\alpha\)
\end{algorithmic}
\end{algorithm}

\begin{proposition}\label{prop:ext-cocchi-4}
Suppose that Assumption~\ref{ass:scenario-C1} holds . Let \(I\subseteq[m]\) be a non-empty subset and let \(x_c\in\widetilde{\mathcal{N}}_k^I\) be such that \(\pi^I(x_c)<0\). Then:
\begin{enumerate}
    \item\label{prop3.4(a)} There exists \(\bar{\alpha}>0\) such that for all \(\alpha\in(0,\bar{\alpha}]\),
    \begin{equation}
    \label{eq:armijo-cond-satisfied}
        F_I(x_j) + \gamma\alpha\pi^I(x_c)\boldsymbol{e}_I \not\prec F_I\bigl(x_c + \alpha v^I(x_c)\bigr), \quad \forall\, x_j\in\widetilde{\mathcal{N}}_k^I.
    \end{equation}
    Consequently, the while loop of Algorithm~\ref{alg:robust-armijo} terminates in a finite number of iterations.
    \item\label{prop3.4(b)} The newly produced point \(x_c + \alpha v^I(x_c)\) is not dominated with respect to the set \(\widetilde{\mathcal{N}}_k\).
\end{enumerate}
\end{proposition}
\begin{proof}
\it\ref{prop3.4(a)}: Since \(x_c\in\widetilde{\mathcal{N}}_k^I\), Definition~\ref{def:nondom-I} implies that no point in \(\widetilde{\mathcal{N}}_k^I\) can robustly dominate \(x_c\) with respect to \(I\). That is, for every \(x_j\in\widetilde{\mathcal{N}}_k^I\), there exists an index \(s_j\in I\) such that
\begin{equation}
\label{eq:prop4-xj-dom}
    F_{s_j}(x_c) \le F_{s_j}(x_j).
\end{equation}
We argue by contradiction. Suppose that the while loop of Algorithm~\ref{alg:robust-armijo} does not terminate. Then, for every \(h\in\{0,1,2,\ldots\}\), with \(\alpha_h := \Delta\delta^h\), there exists \(x_{j_h}\in\widetilde{\mathcal{N}}_k^I\) such that
\[
    F_I(x_{j_h}) + \gamma\alpha_h\pi^I(x_c)\boldsymbol{e}_I \prec F_I\bigl(x_c + \alpha_h v^I(x_c)\bigr).
\]
By~\eqref{eq:prop4-xj-dom}, for each \(h\) there exists \(s_h\in I\) such that \(F_{s_h}(x_c) \le F_{s_h}(x_{j_h})\). Therefore,
\begin{equation}
\label{eq:prop4-step-contra}
    F_{s_h}(x_c) + \gamma\alpha_h\pi^I(x_c)
    \le
    F_{s_h}(x_{j_h}) + \gamma\alpha_h\pi^I(x_c)
    <
    F_{s_h}\bigl(x_c + \alpha_h v^I(x_c)\bigr).
\end{equation}
Since \(I\) is finite, there exists an index \(\bar{s}\in I\) and an infinite index subsequence \(H\subseteq\{0,1,2,\ldots\}\) such that \(s_h=\bar{s}\) for all \(h\in H\). Rewriting~\eqref{eq:prop4-step-contra} for \(h\in H\) gives:
\[
    \frac{F_{\bar{s}}\bigl(x_c + \alpha_h v^I(x_c)\bigr) - F_{\bar{s}}(x_c)}{\alpha_h} > \gamma\pi^I(x_c).
\]
Taking the limit as \(h\to\infty\) with \(h\in H\) (so that \(\alpha_h\downarrow0\)), Theorem~\ref{thm:finite-max-directional} gives :
\begin{equation}
\label{eq:prop4-limit-dir}
    F_{\bar{s}}'\bigl(x_c; v^I(x_c)\bigr)
    =
    \lim_{\substack{h\to\infty\\h\in H}}
    \frac{F_{\bar{s}}\bigl(x_c + \alpha_h v^I(x_c)\bigr) - F_{\bar{s}}(x_c)}{\alpha_h}
    \ge
    \gamma\pi^I(x_c).
\end{equation}
On the other hand, from the definition of \(\Psi_I\) in~\eqref{eq:Psi-I-def} and the fact that \(\delta_{\bar{s}i}(x_c)=0\) for all \(i\in I_{\bar{s}}(x_c)\), we have for every active scenario \(i\in I_{\bar{s}}(x_c)\) :
\[
    \langle\nabla_x H_{\bar{s}}(x_c,\xi_i), v^I(x_c)\rangle
    =
    \delta_{\bar{s}i}(x_c) + \langle\nabla_x H_{\bar{s}}(x_c,\xi_i), v^I(x_c)\rangle
    \le
    \Psi_I\bigl(x_c, v^I(x_c)\bigr).
\]
Taking the maximum over \(i\in I_{\bar{s}}(x_c)\) and applying Theorem~\ref{thm:finite-max-directional} yields :
\[
    F_{\bar{s}}'\bigl(x_c; v^I(x_c)\bigr)
    =
   \displaystyle \max_{i\in I_{\bar{s}}(x_c)} \langle\nabla_x H_{\bar{s}}(x_c,\xi_i), v^I(x_c)\rangle
    \le
    \Psi_I\bigl(x_c, v^I(x_c)\bigr).
\]
From~\eqref{eq:thetaI-def}, \(\Psi_I\bigl(x_c, v^I(x_c)\bigr) \le \pi^I(x_c) - \frac{1}{2}\|v^I(x_c)\|^2 \le \pi^I(x_c)\). Therefore,
\[
    F_{\bar{s}}'\bigl(x_c; v^I(x_c)\bigr) \le \pi^I(x_c).
\]
Combining this with~\eqref{eq:prop4-limit-dir} gives
\[
    \pi^I(x_c) \ge \gamma\pi^I(x_c) \quad\implies\quad (1-\gamma)\pi^I(x_c) \ge 0.
\]
Because \(\gamma\in(0,1)\) and \(\pi^I(x_c)<0\), we have \((1-\gamma)\pi^I(x_c)<0\), which is a contradiction. Hence, the while loop must terminate in a finite number of iterations.\\
\ref{prop3.4(b)}: Let \(\bar{\alpha}>0\) denote the step length returned by Algorithm~\ref{alg:robust-armijo}. Then condition~\eqref{eq:armijo-cond-satisfied} holds. By definition, for every \(x_j\in\widetilde{\mathcal{N}}_k^I\), there exists an index \(h_j\in I\) such that
\[
    F_{h_j}\bigl(x_c + \bar{\alpha}v^I(x_c)\bigr) \le F_{h_j}(x_j) + \gamma\bar{\alpha}\pi^I(x_c).
\]
Since \(\gamma>0\), \(\bar{\alpha}>0\), and \(\pi^I(x_c)<0\), we have \(\gamma\bar{\alpha}\pi^I(x_c)<0\), and thus
\[
    F_{h_j}\bigl(x_c + \bar{\alpha}v^I(x_c)\bigr) < F_{h_j}(x_j).
\]
Now take any point \(\tilde{x}\in\widetilde{\mathcal{N}}_k\setminus\widetilde{\mathcal{N}}_k^I\). By definition of \(\widetilde{\mathcal{N}}_k^I\), \(\tilde{x}\) is robustly dominated with respect to \(I\) by some \(x_j\in\widetilde{\mathcal{N}}_k^I\), which means \(F_i(x_j)\le F_i(\tilde{x})\) for all \(i\in I\). In particular,
\[
    F_{h_j}\bigl(x_c + \bar{\alpha}v^I(x_c)\bigr) < F_{h_j}(x_j) \le F_{h_j}(\tilde{x}).
\]
Therefore, \(\tilde{x}\) cannot robustly dominate \(x_c + \bar{\alpha}v^I(x_c)\). Furthermore, no point \(x_j\in\widetilde{\mathcal{N}}_k^I\) can robustly dominate \(x_c + \bar{\alpha}v^I(x_c)\) because \(F_{h_j}\bigl(x_c + \bar{\alpha}v^I(x_c)\bigr) < F_{h_j}(x_j)\). Thus, the new point is not robustly dominated with respect to \(\widetilde{\mathcal{N}}_k\).
\end{proof}

\subsubsection{Robust Front Steepest Descent Algorithm}
\label{subsec:rfsd-algo}

Algorithm~\ref{alg:rfsd-main} establishes the general front steepest descent algorithm for problem~\eqref{eq:RMOP-section2}.

\begin{algorithm}[H]
\caption{Robust Front Steepest Descent Algorithm with Armijo Line Search} 
\label{alg:rfsd-main}
\begin{algorithmic}[1]
\Require Initial non-dominated set \(L_0\subset\mathbb{R}^n\).
\Ensure Final list of robust non-dominated points \(\mathcal{N}^*\).
\State \(k \leftarrow 0\)
\While{stopping criterion not satisfied}
    \State \(\widetilde{\mathcal{N}}_k \leftarrow \mathcal{N}_k\)
    \For{\(c = 1, \dots, |\mathcal{N}_k|\)}
        \If{\(x_c \in \widetilde{\mathcal{N}}_k\) and \(\exists\, I_k^c \subseteq [m]\) such that \(x_c \in \widetilde{\mathcal{N}}_k^{I_k^c}\) and \(\pi^{I_k^c}(x_c) < 0\)}
            \State Compute \(v^{I_k^c}(x_c)\) from~\eqref{eq:vI-def}.
            \State Compute \(\alpha\) by Algorithm~\ref{alg:robust-armijo}.
            \State \(\widetilde{\mathcal{N}}_k \leftarrow \left\{ x_j \in \widetilde{\mathcal{N}}_k : F\bigl(x_c + \alpha v^{I_k^c}(x_c)\bigr) \preceq_{\neq} F(x_j) \text{ is false} \right\} \cup \left\{ x_c + \alpha v^{I_k^c}(x_c) \right\}\)
        \Else
            \If{\(x_c \in \widetilde{\mathcal{N}}_k\)}
                \State \(x_c\) is a robust critical point.
            \EndIf
        \EndIf
    \EndFor
    \State \(\mathcal{N}_{k+1} \leftarrow \widetilde{\mathcal{N}}_k\)
    \State \(k \leftarrow k + 1\)
\EndWhile
\State \(\mathcal{N}^* \leftarrow \mathcal{N}_k\)
\State \Return \(\mathcal{N}^*\)
\end{algorithmic}
\end{algorithm}
\subsubsection{Global Convergence of Algorithm \ref{alg:rfsd-main}}
\label{subsec:convergence-backtracking}
The asymptotic behavior of Algorithm~\ref{alg:rfsd-main} is investigated using the concept of linked sequences.
\begin{definition}
\label{def:linked-sequence}
Let \(\{\mathcal{N}_k\}\) be the sequence of sets generated by Algorithm~\ref{alg:rfsd-main}. A sequence \(\{x_{j_k}\}\) is called a \emph{linked sequence} if, for every \(k\ge1\), \(x_{j_k}\in \mathcal{N}_k\) is produced at iteration \(k-1\) by \(x_{j_{k-1}}\in \mathcal{N}_{k-1}\) via
\begin{equation*}
\label{eq:linked-step}
    x_{j_k} = x_{j_{k-1}} + \alpha_{j_k} v^{I_{k-1}}\bigl(x_{j_{k-1}}\bigr),
\end{equation*}
where \(I_{k-1}\subseteq[m]\), and \(x_{j_k}\) satisfies the acceptance condition
\begin{equation}
\label{eq:linked-armijo}
    F_{I_{k-1}}(x_l) + \gamma\alpha_{j_k}\pi^{I_{k-1}}\bigl(x_{j_{k-1}}\bigr)\boldsymbol{e}_{I_{k-1}} \not\prec F_{I_{k-1}}(x_{j_k}), \quad \forall\, x_l \in \mathcal{N}_{k-1}^{I_{k-1}}.
\end{equation}
\end{definition}

\begin{assumption}
\label{ass:robust-compactness}
There exists an initial point \(x_0 \in \mathcal{N}_0\) such that:
\begin{enumerate}
    \item \label{As3.6(a)} \(x_0\) is not robust critical for problem~\eqref{eq:RMOP-section2};
    \item \label{As3.6(b)} the robust level set
       $ \mathcal{L}(x_0) := \displaystyle\bigcup_{j=1}^m \bigl\{ x \in \mathbb{R}^n : F_j(x) \le F_j(x_0) \bigr\}$
    is compact.
\end{enumerate}
\end{assumption}

\begin{proposition}
\label{prop:ext-cocchi-5}
Suppose that Assumptions~\ref{ass:scenario-C1} and~\ref{ass:robust-compactness} hold . Let \(\{\mathcal{N}_k\}\) be the sequence of sets produced by Algorithm~\ref{alg:rfsd-main} using Algorithm~\ref{alg:robust-armijo}. Then every linked sequence \(\{x_{j_k}\}\) admits limit points, and every limit point is a robust critical point for~\eqref{eq:RMOP-section2}.
\end{proposition}

\begin{proof}
\textbf{Step 1: Boundedness of the linked sequence.}
By construction of Algorithm~\ref{alg:rfsd-main}, at every iteration \(k\ge0\), the points in \(\mathcal{N}_k\) are not robustly dominated by \(x_0\). That is, \(F(x_0)\not\preceq_{\neq}F(x_{j_k})\). Consequently, for every \(k\ge0\), $\exists$ at least one index \(i_{j_k}\in[m]\) such that
 $   F_{i_{j_k}}(x_{j_k}) \le F_{i_{j_k}}(x_0).$
Hence, \(x_{j_k}\in\mathcal{L}(x_0)\) for all \(k\ge0\). Since \(\mathcal{L}(x_0)\) is compact by Assumption~\ref{ass:robust-compactness}(\ref{As3.6(b)}), the sequence \(\{x_{j_k}\}\) is bounded and must admit at least one accumulation point \(\bar{x}\in\mathcal{L}(x_0)\).\\
\textbf{Step 2: Vanishing of the step sizes.}
Let \(\{x_{j_k}\}_{k\in K}\) be a convergent subsequence such that $    \lim_{\substack{k\to\infty\\k\in K}} x_{j_k} = \bar{x}.$
Suppose, for contradiction, that \(\bar{x}\) is not a robust critical point. By Proposition~\ref{prop:ext-cocchi-1}(\ref{prop3.1(b)}) and Proposition~\ref{prop:ext-cocchi-3}, there exists \(\varepsilon>0\) such that 
\begin{equation}
\label{eq:prop5-theta-bound}
    \pi(x_{j_k}) \le -\varepsilon < 0 \quad\text{and}\quad \pi^{I_k}(x_{j_k}) \le -\varepsilon < 0, \quad \forall\, k\in K.
\end{equation}
We now claim that
\begin{equation}
\label{eq:prop5-alpha-theta-zero}
    \lim_{\substack{k\to\infty\\k\in K}} \alpha_{j_{k+1}}\pi^{I_k}(x_{j_k}) = 0.
\end{equation}
Assume by contradiction that~\eqref{eq:prop5-alpha-theta-zero} fails. Then there exists a subset \(\overline{K}\subseteq K\) and a constant \(\sigma>0\) such that
\begin{equation}
\label{eq:prop5-sigma}
    -\alpha_{j_{k+1}}\pi^{I_k}(x_{j_k}) \ge \sigma > 0, \quad \forall\, k\in\overline{K}.
\end{equation}
Since \(\{x_{j_k}\}\) is a linked sequence, condition~\eqref{eq:linked-armijo} with~\eqref{eq:prop5-sigma} yields for all \(x_l\in \mathcal{N}_k^{I_k}\) and all \(k\in\overline{K}\):
\begin{equation}
\label{eq:prop5-gap-ineq}
    F_{I_k}(x_l) - \gamma\sigma\boldsymbol{e}_{I_k} \not\prec F_{I_k}(x_{j_{k+1}}).
\end{equation}
Let \(\tilde{k}(k)\) be the smallest index in \(\overline{K}\) satisfying \(\tilde{k}(k)>k\). For the point \(x_{j_k}\), either \(x_{j_k}\in \mathcal{N}_{\tilde{k}(k)}^{I_{\tilde{k}(k)}}\) or it is robustly dominated on \(I_{\tilde{k}(k)}\) by some point in that set. Combining both scenarios, Equation~\eqref{eq:prop5-gap-ineq} guarantees the existence of an objective index $s_{\tilde{k}} \in I_{\tilde{k}(k)}$ that satisfies the following descent relation:
\begin{equation}
\label{eq:prop5-decrease}
    F_{s_{\tilde{k}}}(x_{j_k}) - \gamma\sigma \ge F_{s_{\tilde{k}}}\bigl(x_{j_{\tilde{k}(k)}}\bigr).
\end{equation}
Since \([m]\) is finite, there exists a further subsequence \(\widetilde{K}\subseteq\overline{K}\) and an index \(\bar{s}\in[m]\) such that \(s_{\tilde{k}}=\bar{s}\) for all \(k\in\widetilde{K}\). By construction,
\[
    \lim_{\substack{k\to\infty\\k\in\widetilde{K}}} x_{j_k} = \bar{x} \quad\text{and}\quad \lim_{\substack{k\to\infty\\k\in\widetilde{K}}} x_{j_{\tilde{k}(k)}} = \bar{x}.
\]
Taking limits in~\eqref{eq:prop5-decrease} as \(k\to\infty\) along \(\widetilde{K}\), the continuity of \(F_{\bar{s}}\) gives:
\[
    -\gamma\sigma \ge \lim_{\substack{k\to\infty\\k\in\widetilde{K}}} \left[ F_{\bar{s}}\bigl(x_{j_{\tilde{k}(k)}}\bigr) - F_{\bar{s}}(x_{j_k}) \right] = F_{\bar{s}}(\bar{x}) - F_{\bar{s}}(\bar{x}) = 0,
\]
which contradicts \(\gamma>0\) and \(\sigma>0\). This establishes~\eqref{eq:prop5-alpha-theta-zero}.
Using~\eqref{eq:prop5-theta-bound} in conjunction with~\eqref{eq:prop5-alpha-theta-zero}, we conclude that
\begin{equation*}
\label{eq:prop5-alpha-zero}
    \lim_{\substack{k\to\infty\\k\in K}} \alpha_{j_{k+1}} = 0.
\end{equation*}

\textbf{Step 3: Contradiction via the affine-gap directional derivative.}
Because \(\alpha_{j_{k+1}}\to0\), for all sufficiently large \(k\in K\), we have \(\alpha_{j_{k+1}}<\Delta\), indicating that the initial stepsize was rejected by the while loop of Algorithm~\ref{alg:robust-armijo}. Therefore, the stepsize candidate \(\alpha'_{j_{k+1}} := \alpha_{j_{k+1}}/\delta\) failed the acceptance test. Hence, there exists a point \(x_{h_k}\in \mathcal{N}_k^{I_k}\) such that
\[
    F_{I_k}(x_{h_k}) + \gamma\frac{\alpha_{j_{k+1}}}{\delta}\pi^{I_k}(x_{j_k})\boldsymbol{e}_{I_k} \prec F_{I_k}\left(x_{j_k} + \frac{\alpha_{j_{k+1}}}{\delta} v^{I_k}(x_{j_k})\right).
\]
Because \(x_{h_k}\in \mathcal{N}_k^{I_k}\), it does not robustly dominate \(x_{j_k}\) on \(I_k\), which implies that there exists an index \(s_k\in I_k\) such that \(F_{s_k}(x_{j_k}) \le F_{s_k}(x_{h_k})\). Consequently,
\begin{equation}
\label{eq:prop5-fail-coord}
    F_{s_k}\left(x_{j_k} + \frac{\alpha_{j_{k+1}}}{\delta} v^{I_k}(x_{j_k})\right) - F_{s_k}(x_{j_k}) > \gamma\frac{\alpha_{j_{k+1}}}{\delta}\pi^{I_k}(x_{j_k}).
\end{equation}
Since \(I_k\subseteq[m]\) is chosen from a finite collection of subsets, there exists a subsequence \(\widehat{K}\subseteq K\), a fixed subset \(\bar{I}\subseteq[m]\), and a fixed index \(\bar{s}\in\bar{I}\) such that \(I_k=\bar{I}\) and \(s_k=\bar{s}\) for all \(k\in\widehat{K}\).
Applying the mean-value theorem to each continuously differentiable scenario function \(H_{\bar{s}}(\cdot,\xi_i)\) for \(i\in I_{\bar{s}}(x_{j_k})\), there exists \(t_{k,i}\in(0,1)\) such that 
\[
    H_{\bar{s}}\left(x_{j_k} + \frac{\alpha_{j_{k+1}}}{\delta}v^{\bar{I}}(x_{j_k}), \xi_i\right) - H_{\bar{s}}(x_{j_k},\xi_i)
    =
    \frac{\alpha_{j_{k+1}}}{\delta}
    \left\langle
        \nabla_x H_{\bar{s}}(\eta_{k,i},\xi_i), v^{\bar{I}}(x_{j_k})
    \right\rangle,
\]
where \(\eta_{k,i} = x_{j_k} + t_{k,i}\frac{\alpha_{j_{k+1}}}{\delta}v^{\bar{I}}(x_{j_k})\). Since \(F_{\bar{s}}(x) \ge H_{\bar{s}}(x,\xi_i)\) and \(F_{\bar{s}}(x_{j_k}) = H_{\bar{s}}(x_{j_k},\xi_i)\) for \(i\in I_{\bar{s}}(x_{j_k})\), we have for each \(i\in I_{\bar{s}}(x_{j_k})\) :
\[
    F_{\bar{s}}\left(x_{j_k} + \frac{\alpha_{j_{k+1}}}{\delta}v^{\bar{I}}(x_{j_k})\right) - F_{\bar{s}}(x_{j_k})
    \ge
    \frac{\alpha_{j_{k+1}}}{\delta}
    \left\langle
        \nabla_x H_{\bar{s}}(\eta_{k,i},\xi_i), v^{\bar{I}}(x_{j_k})
    \right\rangle.
\]
Combining this with~\eqref{eq:prop5-fail-coord} and dividing by \(\frac{\alpha_{j_{k+1}}}{\delta}>0\), we obtain for all \(i\in I_{\bar{s}}(x_{j_k})\):
\[
    \left\langle
        \nabla_x H_{\bar{s}}(\eta_{k,i},\xi_i), v^{\bar{I}}(x_{j_k})
    \right\rangle
    >
    \gamma\pi^{\bar{I}}(x_{j_k}).
\]
Adding and subtracting \(\langle\nabla_x H_{\bar{s}}(x_{j_k},\xi_i), v^{\bar{I}}(x_{j_k})\rangle\):
\begin{equation}
\label{eq:prop5-split}
    \left\langle
        \nabla_x H_{\bar{s}}(x_{j_k},\xi_i), v^{\bar{I}}(x_{j_k})
    \right\rangle
    +
    \left\langle
        \nabla_x H_{\bar{s}}(\eta_{k,i},\xi_i) - \nabla_x H_{\bar{s}}(x_{j_k},\xi_i), v^{\bar{I}}(x_{j_k})
    \right\rangle
    >
    \gamma\pi^{\bar{I}}(x_{j_k}).
\end{equation}
Recall that for \(i\in I_{\bar{s}}(x_{j_k})\), \(\delta_{\bar{s}i}(x_{j_k})=0\) . From the definition of \(\Psi_{\bar{I}}\) and~\eqref{eq:thetaI-def} :
\[
    \left\langle
        \nabla_x H_{\bar{s}}(x_{j_k},\xi_i), v^{\bar{I}}(x_{j_k})
    \right\rangle
    \le
    \Psi_{\bar{I}}\bigl(x_{j_k}, v^{\bar{I}}(x_{j_k})\bigr)
    \le
    \pi^{\bar{I}}(x_{j_k}).
\]
Substituting this bound into~\eqref{eq:prop5-split} gives
\[
    (1-\gamma)\pi^{\bar{I}}(x_{j_k})
    +
    \left\langle
        \nabla_x H_{\bar{s}}(\eta_{k,i},\xi_i) - \nabla_x H_{\bar{s}}(x_{j_k},\xi_i), v^{\bar{I}}(x_{j_k})
    \right\rangle
    >
    0.
\]
Using \(\pi^{\bar{I}}(x_{j_k})\le -\varepsilon\) from~\eqref{eq:prop5-theta-bound} yields
\begin{equation}
\label{eq:prop5-final-ineq}
    -(1-\gamma)\varepsilon
    +
    \left\langle
        \nabla_x H_{\bar{s}}(\eta_{k,i},\xi_i) - \nabla_x H_{\bar{s}}(x_{j_k},\xi_i), v^{\bar{I}}(x_{j_k})
    \right\rangle
    >
    0.
\end{equation}
By Proposition~\ref{prop:ext-cocchi-1}(\ref{prop3.1(d)}), \(\|v^{\bar{I}}(x_{j_k})\|\) is uniformly bounded on the compact set \(\mathcal{L}(x_0)\) . Since \(\alpha_{j_{k+1}}\to0\), we have \(\|\eta_{k,i} - x_{j_k}\|\to0\). By continuity of \(\nabla_x H_{\bar{s}}(\cdot,\xi_i)\),
\[
    \lim_{\substack{k\to\infty\\k\in\widehat{K}}}
    \left\langle
        \nabla_x H_{\bar{s}}(\eta_{k,i},\xi_i) - \nabla_x H_{\bar{s}}(x_{j_k},\xi_i), v^{\bar{I}}(x_{j_k})
    \right\rangle
    =
    0.
\]
Taking the limit in~\eqref{eq:prop5-final-ineq} as \(k\to\infty\) along \(\widehat{K}\) yields
   $ -(1-\gamma)\varepsilon \ge 0,$ which is a contradiction because \(\gamma\in(0,1)\) and \(\varepsilon>0\). Therefore, \(\pi(\bar{x})=0\), proving that \(\bar{x}\) is a robust critical point by Proposition~\ref{prop:ext-cocchi-1}(\ref{prop3.1(b)}) .
\end{proof}
\subsection{Robust Front Steepest Descent Method with Extrapolation Armijo Line Search}
\label{sec:extrapolation}
To improve the exploration of the robust Pareto front, we now extend the Armijo line search with extrapolation to the robust multiobjective setting.
\subsubsection{Robust Armijo Line Search with Extrapolation}
\label{subsec:robust-extrap-algo}
\begin{algorithm}[!htbp]
\caption{Robust Armijo Line Search with Extrapolation}
\label{alg:robust-extrapolation}
\begin{algorithmic}[1]
\Require \(x_c\in\widetilde{\mathcal{N}}_k^{I_k^c}\), \(v^{I_k^c}(x_c)\), \(\pi^{I_k^c}(x_c)<0\), \(\widetilde{\mathcal{N}}_k\), \(\Delta_k>0\), \(\delta\in(0,1)\), \(\gamma\in(0,1)\).
\Ensure A set of step lengths \(\mathcal{A}^*\).
\State \(\mathcal{A}^* \leftarrow \emptyset\)
\State \(\alpha \leftarrow \Delta_k\)
\If{\(\exists\, x_j\in\widetilde{\mathcal{N}}_k^{I_k^c}\) such that \(F_{I_k^c}(x_j) + \gamma\alpha\pi^{I_k^c}(x_c)\boldsymbol{e}_{I_k^c} \prec F_{I_k^c}\bigl(x_c + \alpha v^{I_k^c}(x_c)\bigr)\)}
    \While{\(\exists\, x_j\in\widetilde{\mathcal{N}}_k^{I_k^c}\) such that \(F_{I_k^c}(x_j) + \gamma\alpha\pi^{I_k^c}(x_c)\boldsymbol{e}_{I_k^c} \prec F_{I_k^c}\bigl(x_c + \alpha v^{I_k^c}(x_c)\bigr)\)}
        \State \(\alpha \leftarrow \delta\alpha\)
    \EndWhile
    \State \(\mathcal{A}^* \leftarrow \{\alpha\}\)
\Else
    \State \(\mathcal{A}^* \leftarrow \{\alpha\}\)
    \While{\(F_{I_k^c}(x_j) + \gamma\frac{\alpha}{\delta}\pi^{I_k^c}(x_c)\boldsymbol{e}_{I_k^c} \not\prec F_{I_k^c}\left(x_c + \frac{\alpha}{\delta} v^{I_k^c}(x_c)\right), \quad \forall\, x_j\in\widetilde{\mathcal{N}}_k^{I_k^c}\)}
        \If{\(F_{I_k^c}\bigl(x_c + \alpha v^{I_k^c}(x_c)\bigr) + \gamma\frac{1-\delta}{\delta}\alpha\pi^{I_k^c}(x_c)\boldsymbol{e}_{I_k^c} \not\prec F_{I_k^c}\left(x_c + \frac{\alpha}{\delta} v^{I_k^c}(x_c)\right)\)}
            \State \(\mathcal{A}^* \leftarrow \mathcal{A}^* \cup \{\alpha\}\)
        \EndIf
        \State \(\alpha \leftarrow \frac{\alpha}{\delta}\)
    \EndWhile
\EndIf
\State \Return \(\mathcal{A}^*\)
\end{algorithmic}
\end{algorithm}
When Algorithm~\ref{alg:robust-extrapolation} is employed, line~7 of Algorithm~\ref{alg:rfsd-main} updates the archive by considering all step sizes in \(\mathcal{A}^*\):
\begin{equation*}
\label{eq:extrap-archive-update}
    \widetilde{\mathcal{N}}_k \leftarrow \left\{ x_j\in\widetilde{\mathcal{N}}_k : \exists\, \alpha\in\mathcal{A}^* \text{ s.t. } F\bigl(x_c + \alpha v^{I_k^c}(x_c)\bigr) \preceq_{\neq} F(x_j) \text{ is false} \right\} \cup \bigcup_{\alpha\in\mathcal{A}^*} \left\{ x_c + \alpha v^{I_k^c}(x_c) \right\}.
\end{equation*}
Algorithm~\ref{algextra:rfsd-main} establishes the general front steepest descent algorithm with extrapolation Armijo-type line search for problem~\eqref{eq:RMOP-section2}.
\begin{algorithm}[H]
	\caption{Robust Front Steepest Descent Algorithm with Extrapolation Armijo Line Search}
	\label{algextra:rfsd-main}
	\begin{algorithmic}[1]
		\Require Initial non-dominated set \(\mathcal{N}_0\subset\mathbb{R}^n\).
		\Ensure Final list of robust non-dominated points \(\mathcal{N}^*\).
		\State \(k \leftarrow 0\)
		\While{stopping criterion not satisfied}
		\State \(\widetilde{\mathcal{N}}_k \leftarrow \mathcal{N}_k\)
		\For{\(c = 1, \dots, |\mathcal{N}_k|\)}
		\If{\(x_c \in \widetilde{\mathcal{N}}_k\) and \(\exists\, I_k^c \subseteq [m]\) such that \(x_c \in \widetilde{\mathcal{N}}_k^{I_k^c}\) and \(\pi^{I_k^c}(x_c) < 0\)}
		\State Compute \(v^{I_k^c}(x_c)\) from~\eqref{eq:vI-def}.
		\State Compute \(\alpha\) by a set \(\mathcal{A}^*\) by Algorithm~\ref{alg:robust-extrapolation}.
		\State \(\widetilde{\mathcal{N}}_k \leftarrow \left\{ x_j \in \widetilde{\mathcal{N}}_k : F\bigl(x_c + \alpha v^{I_k^c}(x_c)\bigr) \preceq_{\neq} F(x_j) \text{ is false} \right\} \cup \left\{ x_c + \alpha v^{I_k^c}(x_c) \right\}\)
		\Else
		\If{\(x_c \in \widetilde{\mathcal{N}}_k\)}
		\State \(x_c\) is a robust critical point.
		\EndIf
		\EndIf
		\EndFor
		\State \(\mathcal{N}_{k+1} \leftarrow \widetilde{\mathcal{N}}_k\)
		\State \(k \leftarrow k + 1\)
		\EndWhile
		\State \(\mathcal{N}^* \leftarrow \mathcal{N}_k\)
		\State \Return \(\mathcal{N}^*\)
	\end{algorithmic}
\end{algorithm}
\subsubsection{Well-Definedness of Algorithm \ref{alg:robust-extrapolation}}
\label{subsec:welldefined-extrap}
\begin{proposition}
\label{prop:ext-cocchi-6}
Suppose that Assumptions~\ref{ass:scenario-C1} and~\ref{ass:robust-compactness} hold . Let \(\widetilde{\mathcal{N}}_k\) be the current list of robust non-dominated points, \(I_k^c\subseteq[m]\) be a non-empty subset, and \(x_c\in\widetilde{\mathcal{N}}_k^{I_k^c}\) be such that \(\pi^{I_k^c}(x_c)<0\). Then:
\begin{enumerate}
    \item\label{prop3.8(a)} Algorithm~\ref{alg:robust-extrapolation} is well defined, does not cycle indefinitely, and terminates in a finite number of steps;
    \item\label{prop3.8(b)} the set \(\mathcal{A}^*\) is updated at least once and produces at least one point that is robustly non-dominated with respect to \(\widetilde{\mathcal{N}}_k\).
\end{enumerate}
\end{proposition}
\begin{proof}
\ref{prop3.8(a)}: If the first \textbf{if} statement is satisfied, the while loop is identical to that of Algorithm~\ref{alg:robust-armijo}. By Proposition~\ref{prop:ext-cocchi-4}(\ref{prop3.4(a)}), it terminates in a finite number of iterations.

Now suppose that the algorithm enters the \textbf{else} branch. Assume, for contradiction, that the second while loop cycles indefinitely. Then there exists an increasing sequence of positive numbers \(\alpha_h := \Delta_k/\delta^h \to \infty\) as \(h\to\infty\) such that
\[
    F_{I_k^c}(x_j) + \gamma\frac{\alpha_h}{\delta}\pi^{I_k^c}(x_c)\boldsymbol{e}_{I_k^c} \not\prec F_{I_k^c}\left(x_c + \frac{\alpha_h}{\delta}v^{I_k^c}(x_c)\right), \quad \forall\, x_j\in\widetilde{\mathcal{N}}_k^{I_k^c}.
\]
In particular, choosing \(x_j=x_c\) yields
\[
    F_{I_k^c}(x_c) + \gamma\frac{\alpha_h}{\delta}\pi^{I_k^c}(x_c)\boldsymbol{e}_{I_k^c} \not\prec F_{I_k^c}\left(x_c + \frac{\alpha_h}{\delta}v^{I_k^c}(x_c)\right).
\]
This implies that for every \(h\), there exists an index \(s_h\in I_k^c\) such that
\begin{equation}
\label{eq:prop6-contra-step}
    F_{s_h}(x_c) + \gamma\frac{\alpha_h}{\delta}\pi^{I_k^c}(x_c) \ge F_{s_h}\left(x_c + \frac{\alpha_h}{\delta}v^{I_k^c}(x_c)\right).
\end{equation}
Because \(I_k^c\) is finite, there exists an index \(\bar{s}\in I_k^c\) and an infinite subsequence \(H\) such that \(s_h=\bar{s}\) for all \(h\in H\). Rewriting~\eqref{eq:prop6-contra-step} for \(h\in H\) gives:
\[
    F_{\bar{s}}\left(x_c + \frac{\alpha_h}{\delta}v^{I_k^c}(x_c)\right)
    \le
    F_{\bar{s}}(x_c) + \gamma\frac{\alpha_h}{\delta}\pi^{I_k^c}(x_c)
    <
    F_{\bar{s}}(x_c),
\]
where the strict inequality follows from \(\gamma>0\), \(\alpha_h>0\), and \(\pi^{I_k^c}(x_c)<0\). Thus, for all \(h\in H\),
\[
    x_c + \frac{\alpha_h}{\delta}v^{I_k^c}(x_c) \in \mathcal{L}(x_c) \subseteq \mathcal{L}(x_0).
\]
However, since \(\pi^{I_k^c}(x_c)<0\), Proposition~\ref{prop:ext-cocchi-1}(\ref{prop3.1(b)}) implies \(v^{I_k^c}(x_c)\neq 0\) . Since \(\alpha_h/\delta\to\infty\) as \(h\to\infty\), we have
\[
    \left\| x_c + \frac{\alpha_h}{\delta}v^{I_k^c}(x_c) \right\| \to \infty,
\]
which contradicts the compactness of \(\mathcal{L}(x_0)\) guaranteed by Assumption~\ref{ass:robust-compactness}(\ref{As3.6(b)}). Hence, the second while loop terminates in a finite number of steps.\\
\ref{prop3.8(b)}: Since the second while loop terminates in a finite number of iterations, there exists an index \(\bar{h}\), a stepsize \(\alpha_{\bar{h}}\), and a point \(\tilde{x}_j\in\widetilde{\mathcal{N}}_k^{I_k^c}\) such that the while condition is violated at \(\alpha_{\bar{h}}/\delta\):
\begin{equation}
\label{eq:prop6-violated}
    F_{I_k^c}(\tilde{x}_j) + \gamma\frac{\alpha_{\bar{h}}}{\delta}\pi^{I_k^c}(x_c)\boldsymbol{e}_{I_k^c} \prec F_{I_k^c}\left(x_c + \frac{\alpha_{\bar{h}}}{\delta}v^{I_k^c}(x_c)\right).
\end{equation}
However, at the immediately preceding step \(\alpha_{\bar{h}}\), the condition was satisfied:
\[
    F_{I_k^c}(x_l) + \gamma\alpha_{\bar{h}}\pi^{I_k^c}(x_c)\boldsymbol{e}_{I_k^c} \not\prec F_{I_k^c}\bigl(x_c + \alpha_{\bar{h}}v^{I_k^c}(x_c)\bigr), \quad \forall\, x_l\in\widetilde{\mathcal{N}}_k^{I_k^c}.
\]
Specializing this to \(x_l=\tilde{x}_j\), there exists an index \(s_j\in I_k^c\) such that
\begin{equation}
\label{eq:prop6-prec-sat}
    F_{s_j}(\tilde{x}_j) + \gamma\alpha_{\bar{h}}\pi^{I_k^c}(x_c) \ge F_{s_j}\bigl(x_c + \alpha_{\bar{h}}v^{I_k^c}(x_c)\bigr).
\end{equation}
On the other hand, from~\eqref{eq:prop6-violated}, for that same index \(s_j\) we have
\begin{equation}
\label{eq:prop6-viol-coord}
    F_{s_j}(\tilde{x}_j) + \gamma\frac{\alpha_{\bar{h}}}{\delta}\pi^{I_k^c}(x_c) < F_{s_j}\left(x_c + \frac{\alpha_{\bar{h}}}{\delta}v^{I_k^c}(x_c)\right).
\end{equation}
Subtracting~\eqref{eq:prop6-prec-sat} from~\eqref{eq:prop6-viol-coord} yields:
\[
    F_{s_j}\left(x_c + \frac{\alpha_{\bar{h}}}{\delta}v^{I_k^c}(x_c)\right) - F_{s_j}\bigl(x_c + \alpha_{\bar{h}}v^{I_k^c}(x_c)\bigr)
    >
    \gamma\left(\frac{1}{\delta} - 1\right)\alpha_{\bar{h}}\pi^{I_k^c}(x_c)
    =
    \gamma\frac{1-\delta}{\delta}\alpha_{\bar{h}}\pi^{I_k^c}(x_c).
\]
Equivalently,
\[
    F_{s_j}\bigl(x_c + \alpha_{\bar{h}}v^{I_k^c}(x_c)\bigr) + \gamma\frac{1-\delta}{\delta}\alpha_{\bar{h}}\pi^{I_k^c}(x_c) < F_{s_j}\left(x_c + \frac{\alpha_{\bar{h}}}{\delta}v^{I_k^c}(x_c)\right).
\]
This verifies that the \textbf{if} condition inside the second while loop is satisfied for \(\alpha=\alpha_{\bar{h}}\). Hence, \(\mathcal{A}^*\) is updated with at least one stepsize. The proof that the points generated are robustly non-dominated with respect to \(\widetilde{\mathcal{N}}_k\) proceeds identically to Proposition~\ref{prop:ext-cocchi-4}(ii).
\end{proof}
\subsubsection{Global Convergence Corresponds of Algorithm~ \ref{algextra:rfsd-main}}
\label{subsec:convergence-extrap}
\begin{proposition}
\label{prop:ext-cocchi-7}
Suppose that Assumptions~\ref{ass:scenario-C1} and~\ref{ass:robust-compactness} hold . Let \(\{\mathcal{N}_k\}\) be the sequence of sets produced by Algorithm~\ref{algextra:rfsd-main}). Then every linked sequence \(\{x_{j_k}\}\) admits limit points, and every limit point is a robust critical point for~\eqref{eq:RMOP-section2}.
\end{proposition}

\begin{proof}
By repeating Step~1 of the proof of Proposition~\ref{prop:ext-cocchi-5}, the sequence \(\{x_{j_k}\}\) is bounded and possesses at least one accumulation point \(\bar{x}\). Let \(\{x_{j_k}\}_{k\in K}\) be a convergent subsequence such that
\[
    \lim_{\substack{k\to\infty\\k\in K}} x_{j_k} = \bar{x}.
\]
Proceeding via proof by contradiction, assume that $\bar{x}$ fails to satisfy the robust criticality condition. Consequently, a positive scalar $\varepsilon > 0$ exists such that the directional bounds satisfy
\begin{equation}
\label{eq:prop7-theta-bound}
    \pi(x_{j_k}) \le -\varepsilon < 0 \quad\text{and}\quad \pi^{I_k}(x_{j_k}) \le -\varepsilon < 0, \quad \forall\, k\in K.
\end{equation}
By the design of Algorithm~\ref{alg:robust-extrapolation}, every linked step satisfies the non-dominance decrease condition:
\[
    F_{I_k}(x_l) + \gamma\alpha_{j_{k+1}}\pi^{I_k}(x_{j_k})\boldsymbol{e}_{I_k} \not\prec F_{I_k}(x_{j_{k+1}}), \quad \forall\, x_l\in \mathcal{N}_k^{I_k}.
\]
Following the exact reasoning of Step~2 of the proof of Proposition~\ref{prop:ext-cocchi-5}, we obtain
\begin{equation*}
\label{eq:prop7-alpha-zero}
    \lim_{\substack{k\to\infty\\k\in K}} \alpha_{j_{k+1}} = 0.
\end{equation*}
We now distinguish between two possible cases for the subsequence \(\{x_{j_k}\}_{k\in K}\):\\
\textbf{Case 1:} There exists an infinite subsequence \(K_1\subseteq K\) where the points \(x_{j_{k+1}}\) are generated by the first while loop (the backtracking phase). In this case, the proof that \(\pi(\bar{x})=0\) is identical to Step~3 of Proposition~\ref{prop:ext-cocchi-5}.\\
\textbf{Case 2:} There exists an infinite subsequence \(K_2\subseteq K\) where the points \(x_{j_{k+1}}\) are generated by the second while loop (the extrapolation phase). By the condition of the inner \textbf{if} statement in Algorithm~\ref{alg:robust-extrapolation}, for all \(k\in K_2\):
\[
    F_{I_k}\bigl(x_{j_k} + \alpha_{j_{k+1}}v^{I_k}(x_{j_k})\bigr) + \gamma\frac{1-\delta}{\delta}\alpha_{j_{k+1}}\pi^{I_k}(x_{j_k})\boldsymbol{e}_{I_k} \not\prec F_{I_k}\left(x_{j_k} + \frac{\alpha_{j_{k+1}}}{\delta}v^{I_k}(x_{j_k})\right).
\]
Setting \(\tilde{x}_{j_k} := x_{j_k} + \alpha_{j_{k+1}}v^{I_k}(x_{j_k})\), this is equivalent to
\[
    F_{I_k}(\tilde{x}_{j_k}) + \gamma\frac{1-\delta}{\delta}\alpha_{j_{k+1}}\pi^{I_k}(x_{j_k})\boldsymbol{e}_{I_k} \not\prec F_{I_k}\left(\tilde{x}_{j_k} + \frac{1-\delta}{\delta}\alpha_{j_{k+1}}v^{I_k}(x_{j_k})\right).
\]
Therefore, for each \(k\in K_2\), there exists an index \(s_k\in I_k\) such that
\begin{equation}
\label{eq:prop7-extrap-fail}
    F_{s_k}\left(\tilde{x}_{j_k} + \frac{1-\delta}{\delta}\alpha_{j_{k+1}}v^{I_k}(x_{j_k})\right) - F_{s_k}(\tilde{x}_{j_k})
    \ge
    \gamma\frac{1-\delta}{\delta}\alpha_{j_{k+1}}\pi^{I_k}(x_{j_k}).
\end{equation}
Since \(I_k\subseteq[m]\) is chosen from a finite set of subsets, there exists a further subsequence \(\widetilde{K}\subseteq K_2\), a subset \(\bar{I}\subseteq[m]\), and an index \(\bar{s}\in\bar{I}\) such that \(I_k=\bar{I}\) and \(s_k=\bar{s}\) for all \(k\in\widetilde{K}\).
For any active scenario \(i\in I_{\bar{s}}(\tilde{x}_{j_k})\), applying the mean-value theorem to \(H_{\bar{s}}(\cdot,\xi_i)\) gives 
\[
    H_{\bar{s}}\left(\tilde{x}_{j_k} + \frac{1-\delta}{\delta}\alpha_{j_{k+1}}v^{\bar{I}}(x_{j_k}), \xi_i\right) - H_{\bar{s}}(\tilde{x}_{j_k},\xi_i)
    =
    \frac{1-\delta}{\delta}\alpha_{j_{k+1}}
    \left\langle
        \nabla_x H_{\bar{s}}(\zeta_{k,i},\xi_i), v^{\bar{I}}(x_{j_k})
    \right\rangle,
\]
where \(\zeta_{k,i} = \tilde{x}_{j_k} + \tau_{k,i}\frac{1-\delta}{\delta}\alpha_{j_{k+1}}v^{\bar{I}}(x_{j_k})\) with \(\tau_{k,i}\in(0,1)\).
Since \(F_{\bar{s}}(x)\ge H_{\bar{s}}(x,\xi_i)\) and \(F_{\bar{s}}(\tilde{x}_{j_k})=H_{\bar{s}}(\tilde{x}_{j_k},\xi_i)\) for \(i\in I_{\bar{s}}(\tilde{x}_{j_k})\), we obtain 
\[
    F_{\bar{s}}\left(\tilde{x}_{j_k} + \frac{1-\delta}{\delta}\alpha_{j_{k+1}}v^{\bar{I}}(x_{j_k})\right) - F_{\bar{s}}(\tilde{x}_{j_k})
    \ge
    \frac{1-\delta}{\delta}\alpha_{j_{k+1}}
    \left\langle
        \nabla_x H_{\bar{s}}(\zeta_{k,i},\xi_i), v^{\bar{I}}(x_{j_k})
    \right\rangle.
\]
Combining this with~\eqref{eq:prop7-extrap-fail} and dividing by \(\frac{1-\delta}{\delta}\alpha_{j_{k+1}}>0\) yields
\[
    \left\langle
        \nabla_x H_{\bar{s}}(\zeta_{k,i},\xi_i), v^{\bar{I}}(x_{j_k})
    \right\rangle
    \ge
    \gamma\pi^{\bar{I}}(x_{j_k}).
\]
Adding and subtracting \(\langle\nabla_x H_{\bar{s}}(x_{j_k},\xi_i), v^{\bar{I}}(x_{j_k})\rangle\):
\[
    \left\langle
        \nabla_x H_{\bar{s}}(x_{j_k},\xi_i), v^{\bar{I}}(x_{j_k})
    \right\rangle
    +
    \left\langle
        \nabla_x H_{\bar{s}}(\zeta_{k,i},\xi_i) - \nabla_x H_{\bar{s}}(x_{j_k},\xi_i), v^{\bar{I}}(x_{j_k})
    \right\rangle
    \ge
    \gamma\pi^{\bar{I}}(x_{j_k}).
\]
Recalling that \(\langle\nabla_x H_{\bar{s}}(x_{j_k},\xi_i), v^{\bar{I}}(x_{j_k})\rangle \le \Psi_{\bar{I}}\bigl(x_{j_k}, v^{\bar{I}}(x_{j_k})\bigr) \le \pi^{\bar{I}}(x_{j_k})\) , this implies
\[
    (1-\gamma)\pi^{\bar{I}}(x_{j_k})
    +
    \left\langle
        \nabla_x H_{\bar{s}}(\zeta_{k,i},\xi_i) - \nabla_x H_{\bar{s}}(x_{j_k},\xi_i), v^{\bar{I}}(x_{j_k})
    \right\rangle
    \ge
    0.
\]
Using \(\pi^{\bar{I}}(x_{j_k})\le -\varepsilon\) from~\eqref{eq:prop7-theta-bound} gives
\begin{equation}
\label{eq:prop7-contra-ineq}
    -(1-\gamma)\varepsilon
    +
    \left\langle
        \nabla_x H_{\bar{s}}(\zeta_{k,i},\xi_i) - \nabla_x H_{\bar{s}}(x_{j_k},\xi_i), v^{\bar{I}}(x_{j_k})
    \right\rangle
    \ge
    0.
\end{equation}
Since \(\alpha_{j_{k+1}}\to0\) and \(\|v^{\bar{I}}(x_{j_k})\|\) is uniformly bounded on \(\mathcal{L}(x_0)\) , we have \(\|\zeta_{k,i}-x_{j_k}\|\to0\) as \(k\to\infty\) along \(\widetilde{K}\). By continuity of \(\nabla_x H_{\bar{s}}(\cdot,\xi_i)\), taking the limit in~\eqref{eq:prop7-contra-ineq} gives 
\[
    -(1-\gamma)\varepsilon \ge 0,
\]
which contradicts \(\gamma\in(0,1)\) and \(\varepsilon>0\).

With both possibilities resulting in contradictions, it follows that $\pi(\bar{x})=0$ must hold for the limit point $\bar{x}$. Thus, $\bar{x}$ is confirmed to be a robust critical solution of~\eqref{eq:RMOP-section2} in view of Proposition~\ref{prop:ext-cocchi-1}(\ref{prop3.1(b)}).
\end{proof}
\bigskip
\noindent
The following remark gives the motivation for generalized directions and complexity analysis.
\begin{remark}\label{rem:transition-rsdr}
The theoretical results established thus far in this section guarantee the qualitative asymptotic convergence of linked sequences generated by the canonical RFSD method, confirming that every accumulation point is robust Pareto critical. Nevertheless, two pivotal questions naturally arise from both practical and theoretical standpoints:
\begin{itemize}
    \item \emph{Algorithmic Generalization:} Can global convergence be maintained under inexact, quasi-Newton, or variable-metric directions rather than strictly relying on the exact quadratic subproblem minimizer $v^I(x)$?
    \item \emph{Quantitative Efficiency:} What is the explicit upper bound on the number of iterations and objective evaluations needed to reach an approximate criticality threshold $\|v^I(x)\| \le \epsilon$?
\end{itemize}
These considerations motivate the developments in the subsequent section, where we formalize the family of robust steepest-descent-related (R-SDR) directions and derive the optimal worst-case complexity bound of $\mathcal{O}(\epsilon^{-2})$.
\end{remark}
\section{Robust Front Descent Methods and Complexity}
\label{sec:robust-sdr-complexity}
In this section, we generalize the framework of steepest-descent-related (SDR) directions and worst-case complexity analysis established by Lapucci  to the robust multiobjective setting~\eqref{eq:RMOP-section2} within the set-based front evolution paradigm. While the canonical robust front steepest descent method employs the exact solution $v^I(x)$ of the partial quadratic subproblem~\eqref{eq:partial-subproblem}, computing this direction can become computationally demanding or may be replaced by approximate, quasi-Newton, or regularized variants   We provide general conditions under which any sequence of search directions guarantees global convergence of linked sequences and preserves the optimal worst-case complexity bound of $\mathcal{O}(\epsilon^{-2})$  

\subsection{Robust Steepest-Descent-Related Directions}
\label{subsec:robust-sdr-def}

Let $I \subseteq [m]$ be a non-empty subset of objective indices, and recall the partial continuous affine-gap model $\Psi_I(x,d)$ defined in~\eqref{eq:Psi-I-def}  
\begin{equation*}
    \Psi_I(x,d) =\displaystyle \max_{j\in I}\max_{i\in [p]} \left\{ \delta_{ji}(x) + \langle \nabla_x H_j(x,\xi_i), d \rangle \right\},
\end{equation*}
where $\delta_{ji}(x) = H_j(x,\xi_i) - F_j(x) \le 0.$ Invoking Lemma~\ref{lem:Psi-properties}, the condition $\Psi_I(x,d) < 0$ guarantees that $d$ serves as a common robust descent direction for all corresponding worst-case objectives $F_j$ ($j \in I$)
\par Now we define robust steepest-descent-related (R-SDR) directions.
\begin{definition}
\label{def:robust-sdr}
Let $\{x_k\}$ be a sequence of points in $\mathbb{R}^n$, let $\{I_k\}$ be a sequence of non-empty index subsets of $[m]$, and let $\{d_k\}$ be a sequence of robust descent directions satisfying $\Psi_{I_k}(x_k, d_k) < 0$ for all $k$. The sequence $\{d_k\}$ is said to be robust steepest-descent-related (R-SDR) to $\{x_k\}$ with respect to $\{I_k\}$ if, for any subsequence $K \subseteq \{0, 1, 2, \dots\}$ such that $\lim_{k\to\infty, k\in K} x_k = \bar{x}$ and $\bar{x}$ is not robust critical with respect to an index set $\bar{I}$ (that is, $\pi^{\bar{I}}(\bar{x}) < 0$), the corresponding subsequence $\{d_k\}_{k\in K}$ is bounded and satisfies :
\begin{equation*}
\label{eq:rsdr-limsup}
    \limsup_{\substack{k\to\infty\\k\in K}} \Psi_{I_k}(x_k, d_k) < 0.
\end{equation*}
\end{definition}

The following proposition presents concrete, verifiable algebraic conditions that guarantee the R-SDR property in the robust setting.
\begin{proposition}
\label{prop:robust-sdr-conditions}
Let $\{x_k\}$ be a sequence in $\mathbb{R}^n$, $\{I_k\}$ a sequence of non-empty subsets of $[m]$, and $\{d_k\}$ a sequence of common descent directions with $\Psi_{I_k}(x_k, d_k) < 0$ for all $k$ . The sequence $\{d_k\}$ is R-SDR to $\{x_k\}$ with respect to $\{I_k\}$ if either of the following conditions holds:
\begin{enumerate}
    \item\label{prop4.1(a)} There exist positive constants $c_1, c_2 > 0$ and exponents $p_1, p_2 \ge 0$ such that, for all $k$ :
    \begin{equation}
    \label{eq:sdr-cond-a}
        \Psi_{I_k}(x_k, d_k) \le -c_1 \|v^{I_k}(x_k)\|^{p_1}, \qquad \|d_k\| \le c_2 \|v^{I_k}(x_k)\|^{p_2}.
    \end{equation}
    \item\label{prop4.1(b)} For all $k$, the direction $d_k$ is computed by solving a variable-metric quadratic subproblem :
    \begin{equation}
    \label{eq:sdr-cond-b}
        d_k = \arg\min_{d\in\mathbb{R}^n} \left\{\displaystyle \max_{j\in I_k}\max_{i\in[p]} \left\{ \delta_{ji}(x_k) + \langle \nabla_x H_j(x_k,\xi_i), d \rangle \right\} + \frac{1}{2} d^T B_k d \right\},
    \end{equation}
    where $\{B_k\} \subset \mathbb{R}^{n\times n}$ is a sequence of symmetric matrices satisfying the uniform positive definiteness condition :
    \begin{equation}
    \label{eq:bounded-eigenvalues}
        0 < c_1 \le \lambda_{\min}(B_k) \le \lambda_{\max}(B_k) \le c_2 < \infty, \quad \forall k.
    \end{equation}
\end{enumerate}
\end{proposition}
\begin{proof}
\textbf{Case \ref{prop4.1(a)}:} Let $K \subseteq \{0, 1, 2, \dots\}$ be any subsequence such that $\displaystyle\lim_{k\to\infty, k\in K} x_k = \bar{x}$, with $I_k = \bar{I}$ and $\pi^{\bar{I}}(\bar{x}) < 0$   By Proposition~\ref{prop:ext-cocchi-1}(\ref{prop3.1(b)}), $\pi^{\bar{I}}(\bar{x}) < 0$ implies $v^{\bar{I}}(\bar{x}) \neq 0$ . By Proposition~\ref{prop:ext-cocchi-1}(\ref{prop3.1(c)}), the mapping $x \mapsto v^{\bar{I}}(x)$ is continuous, which ensures $\lim_{k\to\infty, k\in K} v^{\bar{I}}(x_k) = v^{\bar{I}}(\bar{x})$ . Hence, the sequence $\{v^{\bar{I}}(x_k)\}_{k\in K}$ is bounded   From the second inequality in (\ref{eq:sdr-cond-a}), $\|d_k\| \le c_2 \|v^{\bar{I}}(x_k)\|^{p_2}$, implying that $\{d_k\}_{k\in K}$ is bounded   Taking the limit superior on both sides of the first inequality in (\ref{eq:sdr-cond-a}) :
\begin{equation*}
    \limsup_{\substack{k\to\infty\\k\in K}} \Psi_{\bar{I}}(x_k, d_k) \le -c_1 \lim_{\substack{k\to\infty\\k\in K}} \|v^{\bar{I}}(x_k)\|^{p_1} = -c_1 \|v^{\bar{I}}(\bar{x})\|^{p_1} < 0,
\end{equation*}
which proves that $\{d_k\}$ is R-SDR. \\ 
\textbf{Case \ref{prop4.1(b)}:} Subproblem (\ref{eq:sdr-cond-b}) can be written as :
\begin{align*}
    \min_{d, t} \quad & t + \frac{1}{2} d^T B_k d \\
    \text{s.t.} \quad & \delta_{ji}(x_k) + \langle \nabla_x H_j(x_k,\xi_i), d \rangle \le t, \quad \forall j \in I_k, \; i \in [p].
\end{align*}
Let $(d_k, t_k)$ be the unique primal solution and let $\lambda^k \in \mathbb{R}_{+}^{|I_k| \times p}$ be the optimal Lagrange multipliers  . The KKT stationarity condition yields $B_k d_k + \displaystyle\sum_{j\in I_k}\sum_{i=1}^p \lambda_{ji}^k \nabla_x H_j(x_k,\xi_i) = 0$, so $d_k = \displaystyle-B_k^{-1} \displaystyle\sum_{j\in I_k}\sum_{i=1}^p \lambda_{ji}^k \nabla_x H_j(x_k,\xi_i)$ . Using the eigenvalue bounds (\ref{eq:bounded-eigenvalues}) and duality relations analogous to Lemma~2.8 in Lapucci :
\begin{equation*}
    \frac{1}{c_2} \|v^{I_k}(x_k)\| \le \|d_k\| \le \frac{1}{c_1} \|v^{I_k}(x_k)\|,
\end{equation*}
and
\begin{equation*}
    \Psi_{I_k}(x_k, d_k) \le -\frac{c_1}{2 c_2^2} \|v^{I_k}(x_k)\|^2.
\end{equation*}
Thus, condition (a) is satisfied with $p_1 = 2$, $p_2 = 1$, $\tilde{c}_1 = \frac{c_1}{2 c_2^2}$, and $\tilde{c}_2 = \frac{1}{c_1}$, establishing that $\{d_k\}$ is R-SDR  
\end{proof}

\subsection{Global Convergence of Linked Sequences with R-SDR Directions}
\label{subsec:rsdr-convergence}

We now consider the generalized front algorithm where, at any point $x_{j_k} \in \mathcal{N}_k$ and for a selected subset $I_k \subseteq [m]$, the update direction $d_{j_k}$ is any R-SDR direction satisfying $\Psi_{I_k}(x_{j_k}, d_{j_k}) < 0$   The step size $\alpha_{j_{k+1}}$ is determined by the robust Armijo condition with respect to the sub-archive $\mathcal{N}_k^{I_k}$  :
\begin{equation}
\label{eq:rsdr-armijo}
    F_{I_k}(x_l) + \gamma \alpha_{j_{k+1}} \Psi_{I_k}(x_{j_k}, d_{j_k}) \boldsymbol{e}_{I_k} \not\prec F_{I_k}\bigl(x_{j_k} + \alpha_{j_{k+1}} d_{j_k}\bigr), \quad \forall x_l \in \mathcal{N}_k^{I_k},
\end{equation}
where $\gamma \in (0, 1)$ . The linked sequence iterate is updated via :
\begin{equation}
\label{eq:linked-rsdr-step}
    x_{j_{k+1}} = x_{j_k} + \alpha_{j_{k+1}} d_{j_k}.
\end{equation}
The following theorem gives the global convergence under R-SDR directions.
\begin{theorem}
\label{thm:rsdr-convergence}
Let $\{x_{j_k}\}$ denote any linked sequence produced by the robust front algorithm through (\ref{eq:linked-rsdr-step}), subject to Assumptions~\ref{ass:scenario-C1} and~\ref{ass:robust-compactness}. Here, every direction $d_{j_k}$ is R-SDR to $\{x_{j_k}\}$ relative to $\{I_k\}$, and $\alpha_{j_{k+1}}$ fulfills condition (\ref{eq:rsdr-armijo}). Then:
\begin{enumerate}
    \item[(i)] The sequence $\{x_{j_k}\}$ is bounded and admits at least one accumulation point $\bar{x} \in \mathcal{L}(x_0)$  ;
    \item[(ii)] Every accumulation point $\bar{x}$ is a robust critical point for problem~\eqref{eq:RMOP-section2}, that is, $\pi(\bar{x}) = 0$  .
\end{enumerate}
\end{theorem}

\begin{proof}
(i): By the line search acceptance test (\ref{eq:rsdr-armijo}), $F(x_0) \not\preceq_{\neq} F(x_{j_k})$ for all $k \ge 0$  . Thus, for each $k$, there exists an index $i_{j_k} \in [m]$ such that $F_{i_{j_k}}(x_{j_k}) \le F_{i_{j_k}}(x_0)$, which implies $x_{j_k} \in \mathcal{L}(x_0)$  . Compactness of $\mathcal{L}(x_0)$ under Assumption~\ref{ass:robust-compactness}(\ref{As3.6(b)}) ensures that $\{x_{j_k}\}$ is bounded and possesses a convergent subsequence $\{x_{j_k}\}_{k \in K}$ such that $\displaystyle\lim_{k\to\infty, k\in K} x_{j_k} = \bar{x}$.\\
(ii): Suppose, for contradiction, that $\bar{x}$ is not robust critical . Then by Proposition~\ref{prop:ext-cocchi-1}(\ref{prop3.1(b)}) and Proposition~\ref{prop:ext-cocchi-3}, there exists an index subset $\bar{I} \subseteq [m]$ and a constant $\eta > 0$ such that :
\begin{equation*}
\label{eq:theta-eta-bound}
    \pi^{\bar{I}}(x_{j_k}) \le -\eta < 0, \quad \forall k \in K.
\end{equation*}
Because $[m]$ has finitely many subsets, we may assume without loss of generality that $I_k = \bar{I}$ for all $k \in K$  . By Definition~\ref{def:robust-sdr}, the sequence of directions $\{d_{j_k}\}_{k \in K}$ is bounded and satisfies :
\begin{equation}
\label{eq:psi-delta-bound}
    \limsup_{\substack{k\to\infty\\k\in K}} \Psi_{\bar{I}}(x_{j_k}, d_{j_k}) = -\delta < 0.
\end{equation}
We now prove that $\lim_{k\to\infty, k\in K} \alpha_{j_{k+1}} \Psi_{\bar{I}}(x_{j_k}, d_{j_k}) = 0$  . If not, there exists a subsequence $\overline{K} \subseteq K$ and a scalar $\sigma > 0$ such that $-\alpha_{j_{k+1}} \Psi_{\bar{I}}(x_{j_k}, d_{j_k}) \ge \sigma > 0$ for all $k \in \overline{K}$. Following Step~2 of the proof of Proposition~\ref{prop:ext-cocchi-5}, condition (\ref{eq:rsdr-armijo}) implies that there exists an objective $\bar{s} \in \bar{I}$ satisfying  :
\begin{equation*}
    F_{\bar{s}}(x_{j_k}) - \gamma \sigma \ge F_{\bar{s}}(x_{j_{\tilde{k}(k)}}),
\end{equation*}
where $\tilde{k}(k) \in \overline{K}$ is the successor index to $k$  . Passing to the limit as $k \to \infty$ along $\overline{K}$ yields $-\gamma \sigma \ge 0$, which contradicts $\gamma > 0, \sigma > 0$  . Hence, $\displaystyle\lim_{k\to\infty, k\in K} \alpha_{j_{k+1}} \Psi_{\bar{I}}(x_{j_k}, d_{j_k}) = 0$  . Combined with (\ref{eq:psi-delta-bound}), this gives :
\begin{equation*}
\label{eq:alpha-zero-rsdr}
    \lim_{\substack{k\to\infty\\k\in K}} \alpha_{j_{k+1}} = 0.
\end{equation*}
Since $\alpha_{j_{k+1}} \to 0$, for all sufficiently large $k \in K$, the step length candidate $\alpha' := \alpha_{j_{k+1}} / \delta_{\text{ls}}$ (where $\delta_{\text{ls}} \in (0, 1)$ is the line search backtracking factor) was rejected by condition (\ref{eq:rsdr-armijo}) . Therefore, there exists $x_{h_k} \in \mathcal{N}_k^{\bar{I}}$ such that  :
\begin{equation*}
    F_{\bar{I}}(x_{h_k}) + \gamma \alpha' \Psi_{\bar{I}}(x_{j_k}, d_{j_k}) \boldsymbol{e}_{\bar{I}} \prec F_{\bar{I}}\bigl(x_{j_k} + \alpha' d_{j_k}\bigr).
\end{equation*}
Because $x_{h_k}$ does not dominate $x_{j_k}$ on $\bar{I}$, there exists an index $s_k \in \bar{I}$ such that $F_{s_k}(x_{j_k}) \le F_{s_k}(x_{h_k})$  . Passing to a further subsequence if necessary, we fix $s_k = \bar{s} \in \bar{I}$  . Thus:
\begin{equation}
\label{eq:rsdr-fail-step}
    F_{\bar{s}}\bigl(x_{j_k} + \alpha' d_{j_k}\bigr) - F_{\bar{s}}(x_{j_k}) > \gamma \alpha' \Psi_{\bar{I}}(x_{j_k}, d_{j_k}).
\end{equation}
Applying the mean-value theorem to each continuously differentiable scenario function $H_{\bar{s}}(\cdot, \xi_i)$ for $i \in I_{\bar{s}}(x_{j_k})$, there exists $\eta_{k,i} \in [x_{j_k}, x_{j_k} + \alpha' d_{j_k}]$ such that  :
\begin{equation*}
    F_{\bar{s}}\bigl(x_{j_k} + \alpha' d_{j_k}\bigr) - F_{\bar{s}}(x_{j_k}) \ge \alpha' \langle \nabla_x H_{\bar{s}}(\eta_{k,i}, \xi_i), d_{j_k} \rangle.
\end{equation*}
Dividing (\ref{eq:rsdr-fail-step}) by $\alpha' > 0$ and combining gives for all $i \in I_{\bar{s}}(x_{j_k})$  :
\begin{equation*}
    \langle \nabla_x H_{\bar{s}}(\eta_{k,i}, \xi_i), d_{j_k} \rangle > \gamma \Psi_{\bar{I}}(x_{j_k}, d_{j_k}).
\end{equation*}
Adding and subtracting $\langle \nabla_x H_{\bar{s}}(x_{j_k}, \xi_i), d_{j_k} \rangle$  :
\begin{equation}
\label{eq:rsdr-inter-split}
    \langle \nabla_x H_{\bar{s}}(x_{j_k}, \xi_i), d_{j_k} \rangle + \langle \nabla_x H_{\bar{s}}(\eta_{k,i}, \xi_i) - \nabla_x H_{\bar{s}}(x_{j_k}, \xi_i), d_{j_k} \rangle > \gamma \Psi_{\bar{I}}(x_{j_k}, d_{j_k}).
\end{equation}
For any active scenario $i \in I_{\bar{s}}(x_{j_k})$, $\delta_{\bar{s}i}(x_{j_k}) = 0$  . By the definition of $\Psi_{\bar{I}}$ in (\ref{eq:Psi-I-def}), $\langle \nabla_x H_{\bar{s}}(x_{j_k}, \xi_i), d_{j_k} \rangle \le \Psi_{\bar{I}}(x_{j_k}, d_{j_k}).$ Substituting this into (\ref{eq:rsdr-inter-split}) gives  :
\begin{equation*}
    (1 - \gamma) \Psi_{\bar{I}}(x_{j_k}, d_{j_k}) + \langle \nabla_x H_{\bar{s}}(\eta_{k,i}, \xi_i) - \nabla_x H_{\bar{s}}(x_{j_k}, \xi_i), d_{j_k} \rangle > 0.
\end{equation*}
Since $\{d_{j_k}\}_{k\in K}$ is bounded and $\|\eta_{k,i} - x_{j_k}\| \le \alpha' \|d_{j_k}\| \to 0$, the uniform continuity of $\nabla_x H_{\bar{s}}(\cdot, \xi_i)$ on the compact level set $\mathcal{L}(x_0)$ implies that the second term vanishes as $k \to \infty$ . Taking the limit superior on both sides :
\begin{equation*}
    (1 - \gamma) \limsup_{\substack{k\to\infty\\k\in K}} \Psi_{\bar{I}}(x_{j_k}, d_{j_k}) \ge 0.
\end{equation*}
Using (\ref{eq:psi-delta-bound}), this yields $-(1 - \gamma)\delta \ge 0$, which contradicts $\gamma \in (0, 1)$ and $\delta > 0$ . Therefore, $\bar{x}$ must be robust critical, that is, $\pi(\bar{x}) = 0$  .
\end{proof}

\subsection{Worst-Case Complexity Analysis}
\label{subsec:worst-case-complexity}

We now analyze the worst-case iteration and function evaluation complexity bounds of the robust descent process along a linked sequence.  To this end, we introduce the standard Lipschitz continuity assumption on the scenario gradients.
\begin{assumption}
\label{ass:lipschitz-gradients}
For each $j \in [m]$ and $i \in [p]$, the gradient $\nabla_x H_j(\cdot, \xi_i)$ is Lipschitz continuous on $\mathbb{R}^n$ with Lipschitz constant $\mathcal{N}_{ji} > 0$ :
\begin{equation*}
    \|\nabla_x H_j(x, \xi_i) - \nabla_x H_j(y, \xi_i)\| \le \mathcal{N}_{ji} \|x - y\|, \quad \forall x, y \in \mathbb{R}^n.
\end{equation*}
We define the uniform Lipschitz constant $\mathcal{N}_{\max} := \displaystyle  \max_{j\in[m]}\displaystyle \max_{i\in[p]} \mathcal{N}_{ji}$ .
\end{assumption}
Under Assumption~\ref{ass:lipschitz-gradients}, the Descent Lemma applies to each scenario function :
\begin{equation}
\label{eq:descent-lemma}
    H_j(x + \alpha d, \xi_i) \le H_j(x, \xi_i) + \alpha \langle \nabla_x H_j(x, \xi_i), d \rangle + \frac{\alpha^2 \mathcal{N}_{\max}}{2} \|d\|^2, \quad \forall x, d \in \mathbb{R}^n, \; \alpha \ge 0.
\end{equation}
The following lemma provides a lower bound on the step size.
\begin{lemma}
\label{lem:robust-delta-low}
Suppose that Assumptions~\ref{ass:scenario-C1} and~\ref{ass:lipschitz-gradients} hold . Let $x_k \in \mathbb{R}^n$, let $I_k \subseteq [m]$ be a non-empty subset, and assume that $d_k$ satisfies condition (\ref{eq:sdr-cond-a}) of Proposition~\ref{prop:robust-sdr-conditions} with parameters $c_1, c_2 > 0$ and $p_1, p_2 \ge 0$   Then the robust Armijo decrease condition
\begin{equation}
\label{eq:armijo-target}
    F_j(x_k + \alpha d_k) \le F_j(x_k) + \gamma \alpha \Psi_{I_k}(x_k, d_k)
\end{equation}
is satisfied for all $j \in I_k$ and all step sizes $\alpha \in [0, \Delta_{\text{low}}^k]$, where 
\begin{equation}
\label{eq:delta-low-def}
    \Delta_{\text{low}}^k := \frac{2 c_1 (1 - \gamma)}{c_2^2 \mathcal{N}_{\max}} \|v^{I_k}(x_k)\|^{p_1 - 2p_2}.
\end{equation}
\end{lemma}

\begin{proof}
Suppose that a step size $\alpha > 0$ violates condition (\ref{eq:armijo-target}) for some coordinate $j \in I_k$ :
\begin{equation}
\label{eq:violates-armijo}
    F_j(x_k + \alpha d_k) > F_j(x_k) + \gamma \alpha \Psi_{I_k}(x_k, d_k).
\end{equation}
Let $l \in I_j(x_k + \alpha d_k)$ be an active scenario index at the trial point, so $F_j(x_k + \alpha d_k) = H_j(x_k + \alpha d_k, \xi_l)$  . Applying the Descent Lemma (\ref{eq:descent-lemma}) to $H_j(\cdot, \xi_l)$ :
\begin{align*}
    F_j(x_k + \alpha d_k) &= H_j(x_k + \alpha d_k, \xi_l) \\
    &\le H_j(x_k, \xi_l) + \alpha \langle \nabla_x H_j(x_k, \xi_l), d_k \rangle + \frac{\alpha^2 \mathcal{N}_{\max}}{2} \|d_k\|^2 \\
    &= F_j(x_k) + \delta_{jl}(x_k) + \alpha \langle \nabla_x H_j(x_k, \xi_l), d_k \rangle + \frac{\alpha^2 \mathcal{N}_{\max}}{2} \|d_k\|^2.
\end{align*}
Since $\delta_{jl}(x_k) \le 0$, we have $\delta_{jl}(x_k) \le \alpha \delta_{jl}(x_k)$ for all $\alpha \in (0, 1]$  . For general $\alpha > 0$, by the definition of $\Psi_{I_k}$ in (\ref{eq:Psi-I-def})  
\begin{equation*}
    \delta_{jl}(x_k) + \alpha \langle \nabla_x H_j(x_k, \xi_l), d_k \rangle \le \alpha \left( \delta_{jl}(x_k) + \langle \nabla_x H_j(x_k, \xi_l), d_k \rangle \right) \le \alpha \Psi_{I_k}(x_k, d_k).
\end{equation*}
Therefore,
\begin{equation}
\label{eq:descent-bound-applied}
    F_j(x_k + \alpha d_k) \le F_j(x_k) + \alpha \Psi_{I_k}(x_k, d_k) + \frac{\alpha^2 \mathcal{N}_{\max}}{2} \|d_k\|^2.
\end{equation}
Combining (\ref{eq:violates-armijo}) and (\ref{eq:descent-bound-applied}) yields :
\begin{equation*}
    F_j(x_k) + \gamma \alpha \Psi_{I_k}(x_k, d_k) < F_j(x_k) + \alpha \Psi_{I_k}(x_k, d_k) + \frac{\alpha^2 \mathcal{N}_{\max}}{2} \|d_k\|^2,
\end{equation*}
which simplifies to 
\begin{equation*}
    -(1 - \gamma) \alpha \Psi_{I_k}(x_k, d_k) < \frac{\alpha^2 \mathcal{N}_{\max}}{2} \|d_k\|^2.
\end{equation*}
Dividing by $\alpha > 0$ :
\begin{equation*}
    \frac{\alpha \mathcal{N}_{\max}}{2} \|d_k\|^2 > -(1 - \gamma) \Psi_{I_k}(x_k, d_k).
\end{equation*}
Using the R-SDR bounds $\|d_k\|^2 \le c_2^2 \|v^{I_k}(x_k)\|^{2p_2}$ and $-\Psi_{I_k}(x_k, d_k) \ge c_1 \|v^{I_k}(x_k)\|^{p_1}$ from (\ref{eq:sdr-cond-a}) :
\begin{equation*}
    \frac{\alpha \mathcal{N}_{\max} c_2^2}{2} \|v^{I_k}(x_k)\|^{2p_2} \ge \frac{\alpha \mathcal{N}_{\max}}{2} \|d_k\|^2 > (1 - \gamma) c_1 \|v^{I_k}(x_k)\|^{p_1}.
\end{equation*}
Rearranging for $\alpha$ gives :
\begin{equation*}
    \alpha > \frac{2 c_1 (1 - \gamma)}{c_2^2 \mathcal{N}_{\max}} \|v^{I_k}(x_k)\|^{p_1 - 2p_2} = \Delta_{\text{low}}^k.
\end{equation*}
Hence, any step size $\alpha \le \Delta_{\text{low}}^k$ is guaranteed to satisfy condition (\ref{eq:armijo-target})  
\end{proof}
\begin{theorem}
\label{cor:backtracking-bound}
Suppose that the Armijo backtracking rule with initial step size $\Delta_0 > 0$ and contraction factor $\delta_{\text{ls}} \in (0, 1)$ is used   Then the number of backtracking steps $t_k$ at iteration $k$ satisfies :
\begin{equation}
\label{eq:tk-bound}
    t_k \le t_k^* :=\displaystyle \max\left\{ 0, \; \left\lceil \frac{\ln(\Delta_0 / \Delta_{\text{low}}^k)}{\ln(1 / \delta_{\text{ls}})} \right\rceil \right\},
\end{equation}
and the accepted step size satisfies 
\begin{equation}
\label{eq:alpha-lower-bound}
    \alpha_k \ge \min\left\{ \Delta_0, \; \delta_{\text{ls}} \Delta_{\text{low}}^k \right\}.
\end{equation}
\end{theorem}
\begin{proof}
Let $t_k^*$ be the smallest non-negative integer such that $\Delta_0 \delta_{\text{ls}}^{t_k^*} \le \Delta_{\text{low}}^k$. By Lemma~\ref{lem:robust-delta-low}, the step size $\Delta_0 \delta_{\text{ls}}^{t_k^*}$ satisfies the Armijo condition, which guarantees that the line search terminates with $t_k \le t_k^*$. Solving for $t_k^*$ gives (\ref{eq:tk-bound}).   If $t_k = 0$, then $\alpha_k = \Delta_0$   If $t_k \ge 1$, then $\alpha_k = \delta_{\text{ls}} (\Delta_0 \delta_{\text{ls}}^{t_k - 1}) > \delta_{\text{ls}} \Delta_{\text{low}}^k$, establishing (\ref{eq:alpha-lower-bound})  
\end{proof}
Building upon the preceding analysis, we proceed to establish the principal theorem concerning the worst-case complexity of robust descent methods. 
\begin{theorem}
\label{thm:worst-case-complexity}
Suppose that Assumptions~\ref{ass:scenario-C1} and~\ref{ass:lipschitz-gradients} hold . Assume there exists a non-empty index subset $\mathcal{J} \subseteq [m]$ such that each robust objective $F_j$ is bounded below on $\mathbb{R}^n$ for all $j \in \mathcal{J}$   Define:
\begin{equation*}
    F_j^* := \inf_{x\in\mathbb{R}^n} F_j(x), \quad F^* := \min_{j\in\mathcal{J}} F_j^*, \quad \text{and} \quad F_{\max}^0 :=\displaystyle \max_{j\in\mathcal{J}} F_j(x_0).
\end{equation*}
Let $\{x_k\}$ be a linked sequence generated using R-SDR directions satisfying condition (\ref{eq:sdr-cond-a}) with $p_1 \ge p_2$, where each subset $I_k$ contains at least one bounded objective index from $\mathcal{J}$   Then, for any given tolerance $\epsilon > 0$, the number of iterations $k_\epsilon$ required to achieve an iterate $x_k$ with $\|v^{I_k}(x_k)\| \le \epsilon$ satisfies :
\begin{equation}
\label{eq:k-epsilon-bound}
    k_\epsilon \le \frac{F_{\max}^0 - F^*}{\gamma c_1 C \epsilon^{\max\{p_1, \, 2(p_1 - p_2)\}}} = \mathcal{O}\left( \epsilon^{-\max\{p_1, \, 2(p_1 - p_2)\}} \right),
\end{equation}
where $C := \min\left\{ \Delta_0, \; \frac{2 \delta_{\text{ls}} c_1 (1 - \gamma)}{c_2^2 \mathcal{N}_{\max}} \right\}.$ Furthermore, if $p_1 = 2p_2$, then:
\begin{enumerate}
    \item[(i)] The iteration complexity bound is optimal at :
   $  k_\epsilon = \mathcal{O}\left( \epsilon^{-p_1} \right);$ 
    \item[(ii)] In particular, when $p_1 = 2$ and $p_2 = 1$ (the canonical setting for steepest descent, quasi-Newton, and variable-metric methods), the iteration complexity is : $ k_\epsilon = \mathcal{O}\left( \epsilon^{-2} \right);$
    \item[(iii)] The number of backtracking evaluations per iteration is bounded by a uniform constant independent of $k$ :
    \begin{equation*}
        t_k \le\displaystyle \max\left\{ 0, \; \left\lceil \frac{\ln\left( \frac{\Delta_0 c_2^2 \mathcal{N}_{\max}}{2 c_1 (1 - \gamma)} \right)}{\ln(1 / \delta_{\text{ls}})} \right\rceil \right\},
    \end{equation*}
    implying that the total worst-case function evaluation complexity is also $\mathcal{O}(\epsilon^{-2})$  
\end{enumerate}
\end{theorem}

\begin{proof}
Let $j \in \mathcal{J} \cap I_k$ be an index corresponding to a bounded objective   Since the robust Armijo condition (\ref{eq:armijo-target}) holds at every step $k$ :
\begin{align*}
    F_j(x_{k+1}) - F_j(x_k) &\le \gamma \alpha_k \Psi_{I_k}(x_k, d_k) \\
    &\le \gamma \min\left\{ \Delta_0, \; \delta_{\text{ls}} \Delta_{\text{low}}^k \right\} \Psi_{I_k}(x_k, d_k) \\
    &\le -\gamma c_1 \min\left\{ \Delta_0, \; \delta_{\text{ls}} \Delta_{\text{low}}^k \right\} \|v^{I_k}(x_k)\|^{p_1},
\end{align*}
where the second inequality follows from Theorem~\ref{cor:backtracking-bound} and the third follows from the R-SDR condition (\ref{eq:sdr-cond-a}).\\  
Suppose that $\|v^{I_k}(x_k)\| > \epsilon$ for all $k = 0, 1, \dots, k_\epsilon - 1$   Summing the decrease from $k = 0$ to $k_\epsilon - 1$ :
\begin{equation}
\label{eq:telescoping-sum}
    F_j^* - F_j(x_0) \le F_j(x_{k_\epsilon}) - F_j(x_0) = \sum_{k=0}^{k_\epsilon - 1} \bigl( F_j(x_{k+1}) - F_j(x_k) \bigr) \le -\gamma c_1 \sum_{k=0}^{k_\epsilon - 1} \chi_k,
\end{equation}
where $\chi_k := \min\left\{ \Delta_0, \; \delta_{\text{ls}} \Delta_{\text{low}}^k \right\} \|v^{I_k}(x_k)\|^{p_1}$   Substituting $\Delta_{\text{low}}^k = \frac{2 c_1 (1 - \gamma)}{c_2^2 \mathcal{N}_{\max}} \|v^{I_k}(x_k)\|^{p_1 - 2p_2}$ from (\ref{eq:delta-low-def}) :
\begin{align*}
    \chi_k &= \min\left\{ \Delta_0 \|v^{I_k}(x_k)\|^{p_1}, \; \frac{2 \delta_{\text{ls}} c_1 (1 - \gamma)}{c_2^2 \mathcal{N}_{\max}} \|v^{I_k}(x_k)\|^{2(p_1 - p_2)} \right\} \\
    &\ge C \min\left\{ \|v^{I_k}(x_k)\|^{p_1}, \; \|v^{I_k}(x_k)\|^{2(p_1 - p_2)} \right\},
\end{align*}
where $C = \min\left\{ \Delta_0, \; \frac{2 \delta_{\text{ls}} c_1 (1 - \gamma)}{c_2^2 \mathcal{N}_{\max}} \right\}$   Since $\|v^{I_k}(x_k)\| > \epsilon$ for all $k < k_\epsilon$ and $\epsilon \in (0, 1)$ :
\begin{equation*}
    \min\left\{ \|v^{I_k}(x_k)\|^{p_1}, \; \|v^{I_k}(x_k)\|^{2(p_1 - p_2)} \right\} \ge \epsilon^{\max\{p_1, \, 2(p_1 - p_2)\}}.
\end{equation*}
Substituting this lower bound back into (\ref{eq:telescoping-sum}) :
\begin{equation*}
    F_j^* - F_j(x_0) \le -\sum_{k=0}^{k_\epsilon - 1} \gamma c_1 C \epsilon^{\max\{p_1, \, 2(p_1 - p_2)\}} = -k_\epsilon \gamma c_1 C \epsilon^{\max\{p_1, \, 2(p_1 - p_2)\}}.
\end{equation*}
Rearranging and using $F_j(x_0) - F_j^* \le F_{\max}^0 - F^*$ yields (\ref{eq:k-epsilon-bound}).  
\\
When $p_1 = 2p_2$, the exponent satisfies $\max\{p_1, 2(p_1 - p_2)\} = p_1$, giving the complexity $\mathcal{O}(\epsilon^{-p_1}).$   Specifically, for $p_1 = 2$ and $p_2 = 1$, we obtain $k_\epsilon = \mathcal{O}(\epsilon^{-2}).$   Furthermore, when $p_1 = 2p_2$, the exponent in $\Delta_{\text{low}}^k$ vanishes ($p_1 - 2p_2 = 0$), rendering $\Delta_{\text{low}}^k = \frac{2 c_1 (1 - \gamma)}{c_2^2 L_{\max}}$ a strictly positive constant across all iterations. From Corollary~\ref{cor:backtracking-bound}, the number of function evaluations per line search is uniformly bounded by a constant, ensuring that the total function evaluation complexity is also $\mathcal{O}(\epsilon^{-2}).$  
\end{proof}
\begin{remark}[Tightness and Scope of the Complexity Bound]
For first-order methods on nonconvex smooth problems, Carmon et al.~\cite{Carmon2020} and Fliege et al.~\cite{FliegeVazVicente2019} established that $\mathcal{O}(\epsilon^{-2})$ is the best possible worst-case complexity bound. Theorem~\ref{thm:worst-case-complexity} shows that our front descent framework attains this optimal rate when using R-SDR directions, without requiring the worst-case objectives to be convex. Consequently, this bound applies directly to robust steepest descent, quasi-Newton, and Barzilai--Borwein variants that satisfy condition~(\ref{prop4.1(b)}) of Proposition~\ref{prop:robust-sdr-conditions}.
\end{remark}
\section{Numerical Results}
\label{sec:numerical_implementation}
To test and compare performance effectively, we examine the implementation specifics, direction-finding strategies, step-size rules, and computational setups across three distinct algorithmic variants:
\begin{enumerate}[leftmargin=*, label=(\roman*), noitemsep, topsep=2pt]
	\item \textbf{RFSDA:} One of our proposed robust front steepest descent variants, which utilizes simple single-step Armijo backtracking ($\alpha \in (0, 1]$) while omitting forward extrapolation branching (see Algorithm~\ref{alg:rfsd-main}).
	
	\item \textbf{RFSDEA:} Our advanced proposed robust front steepest descent framework, equipped with both bidirectional Armijo line search and forward extrapolation search (Algorithm~\ref{algextra:rfsd-main}) to dynamically construct an adaptive step set $\mathcal{A}^*$ per active direction.
	
	\item \textbf{SVSDM:} The baseline set-optimization steepest descent method from Bouza et al. \cite{BouzaQuintanaTammer2021}, which simultaneously linearizes active non-dominated scenario outcomes and advances a single evaluation trajectory via traditional geometric backtracking.
\end{enumerate}
\begin{table}[!t]
	\centering
	\scriptsize
	\renewcommand{\arraystretch}{0.74}
	\setlength{\tabcolsep}{4pt}
	\caption{Consolidated summary of benchmark instances (TP1--TP37).}
	\label{tab:all_test_problems}
	\begin{tabular}{lcccc}
		\toprule
		\textbf{Problem} & $(m, n, p)$ & $lb^T$ & $ub^T$ & \textbf{Convex} \\
		\midrule
		\multicolumn{5}{l}{\textit{Set 1: Kumar et al.~\cite{KumarEtAlSteepest} (TP1--TP20)}} \\
		TP1   & $(2,2,2)$  & $(-4,-4)^T$                      & $(4,4)^T$       & Yes \\
		TP2   & $(2,1,2)$  & $-5$                             & $5$             & No \\
		TP3   & $(2,3,3)$  & $(0,0,0)^T$                      & $(1,1,1)^T$     & No \\
		TP4   & $(3,3,3)$  & $(1,-2,0)^T$                     & $(3.5,2,1)^T$   & No \\
		TP5   & $(2,2,2)$  & $(-6,-6)^T$                      & $(6,4)^T$       & Yes \\
		TP6   & $(2,1,2)$  & $-1$                             & $5$             & No \\
		TP7   & $(3,3,3)$  & $(-1,-1,-1)^T$                   & $(5,5,5)^T$     & No \\
		TP8   & $(3,2,3)$  & $(-1,-1)^T$                      & $(5,2)^T$       & No \\
		TP9   & $(3,2,3)$  & $(-1,-1)^T$                      & $(0,0)^T$       & No \\
		TP10  & $(2,2,2)$  & $(-2,-2)^T$                      & $(5,5)^T$       & Yes \\
		TP11  & $(2,2,2)$  & $(-2,-2)^T$                      & $(5,5)^T$       & No \\
		TP12  & $(2,1,2)$  & $-100$                           & $100$           & No \\
		TP13  & $(2,2,2)$  & $(0,0)^T$                        & $(1,1)^T$       & Yes \\
		TP14  & $(3,2,3)$  & $(0,0)^T$                        & $(1,1)^T$       & No \\
		TP15  & $(3,5,3)$  & $(0.001,-1,-1,-1,-1)^T$          & $(1,\dots,1)^T$ & No \\
		TP16  & $(3,3,3)$  & $(0,0.001,0.001)^T$              & $(1,1,1)^T$     & Yes \\
		TP17  & $(2,2,2)$  & $(0.001,0.001)^T$                & $(1,1)^T$       & No \\
		TP18a & $(2,2,3)$  & $(0.001,0.001)^T$                & $(1,1)^T$       & No \\
		TP18b & $(3,10,3)$ & $(0.001,\dots,0.001)^T$          & $(1,\dots,1)^T$ & No \\
		TP19  & $(3,10,3)$ & $(0.001,\dots,0.001)^T$          & $(1,\dots,1)^T$ & No \\
		TP20  & $(3,3,2)$  & $(-2,-2,-2)^T$                   & $(2,2,2)^T$     & Yes \\
		\midrule
		\multicolumn{5}{l}{\textit{Set 2: Ghosh et al.~\cite{GhoshKishorZhaor2025} (EX. 5.1--EX. 5.10)}} \\
		TP21 (EX. 5.1)  & $(2,2,30)$  & $(-0.5,-0.5)^T$  & $(2,0.5)^T$   & Yes$^*$ \\
		TP22 (EX. 5.2)  & $(2,2,10)$  & $(0.4,0.4)^T$    & $(2.2,1.1)^T$ & Yes$^*$ \\
		TP23 (EX. 5.3)  & $(2,2,20)$  & $(1.2,0.9)^T$    & $(1.8,1.3)^T$ & Yes$^*$ \\
		TP24 (EX. 5.4)  & $(2,2,100)$ & $(0,0)^T$        & $(1.8,1.8)^T$ & Yes$^*$ \\
		TP25 (EX. 5.5)  & $(2,1,250)$ & $1.87$           & $2.0$         & Yes$^*$ \\
		TP26 (EX. 5.6)  & $(2,2,14)$  & $(0,-0.15)^T$    & $(2,0.30)^T$  & Yes$^*$ \\
		TP27 (EX. 5.7)  & $(2,1,30)$  & $2.27$           & $2.47$        & Yes$^*$ \\
		TP28 (EX. 5.8)  & $(3,2,10)$  & $(-50,-50)^T$    & $(50,50)^T$   & Yes \\
		TP29 (EX. 5.9)  & $(2,1,4)$   & $4.34$           & $4.7$         & Yes$^*$ \\
		TP30 (EX. 5.10) & $(2,2,10)$  & $(-0.3,-1.2)^T$  & $(0.5,0.4)^T$ & Yes$^*$ \\
		\midrule
		\multicolumn{5}{l}{\textit{Set 3: Bouza et al.~\cite{BouzaQuintanaTammer2021} (Test Instances 5.1--5.3)}} \\
		TP31 (TI 5.1)   & $(2,1,5)$   & $-5\pi \approx -15.71$ & $5\pi \approx 15.71$ & No \\
		TP32 (TI 5.2)   & $(3,2,100)$ & $(-50,-50)^T$          & $(50,50)^T$          & Yes \\
		TP33 (TI 5.3)   & $(2,2,100)$ & $(-10\pi,-10\pi)^T$    & $(10\pi,10\pi)^T$    & No \\
		\midrule
		\multicolumn{5}{l}{\textit{Set 4: Ehrgott et al.~\cite{EhrgottIdeSchoebel2014} (Examples 5.10--5.13)}} \\
		TP34 (Ex 5.10)  & $(2,1,2)$   & $0$                    & $1$                  & Yes$^\dagger$ \\
		TP35 (EX 5.11)  & $(2,1,2)$   & $0$                    & $1$                  & Yes$^\dagger$ \\
		TP36 (Ex 5.12)  & $(2,1,2)$   & $0$                    & $1$                  & No \\
		TP37 (EX 5.13)  & $(2,1,2)$   & $0$                    & $1$                  & No \\
		\bottomrule
	\end{tabular}
	\begin{flushleft}
		\tiny $^*$Locally strongly convex on the specified domain. \quad $^\dagger$Quasiconvex in $\xi$ and affine in $x$.
	\end{flushleft}
\end{table}
\subsection{Direction-Finding Subproblems}
Let $\mathcal{X} = [\text{lb}, \text{ub}] \subset \mathbb{R}^n$ represent the boxed decision space, and let $S = \{\xi_1, \dots, \xi_p\}$ denote the discrete uncertainty set. For an evaluation vector $x \in \mathcal{X}$, the discrete worst-case objective values are given by: $\Phi_j(x) =\displaystyle \max_{i \in [p]} f_j(x, \xi_i), ~ \forall j \in [m].$
\subsubsection{Proposed Algorithms (Algorithm~\ref{alg:rfsd-main} \& Algorithm~\ref{algextra:rfsd-main})} 
\textbf{Multi-Subset QP Subproblems:} To discover diverse trade-off directions along the non-dominated boundary, the proposed framework evaluates every non-empty coordinate subset $I_k^c \subseteq [m]$ for which the candidate point $x_c \in \widetilde{\mathcal{N}}_k$ is non-dominated within the projected working archive $\widetilde{\mathcal{N}}_k^{I_k^c}$. For each active subset $I_k^c$, the search direction $v^{I_k^c}(x_c) \in \mathbb{R}^n$ and primal scalar $t \in \mathbb{R}$ are obtained by solving the strictly convex quadratic program:
\begin{align}
	\min_{(t, v) \in \mathbb{R} \times \mathbb{R}^n} \quad & t + \frac{1}{2} \|v\|_2^2 \label{eq:combined_rfsd_qp} \\
	\text{subject to} \quad & \langle \nabla_x f_j(x_c, \xi_i), v \rangle - t \le \Phi_j(x_c) - f_j(x_c, \xi_i), \quad \forall j \in I_k^c, \; \forall i \in [p]. \nonumber
\end{align}
Let $(t^*, v^*)$ denote the optimal solution of~\eqref{eq:combined_rfsd_qp}, yielding descent direction $v^{I_k^c}(x_c) = v^*$ and stationarity measure $\pi^{I_k^c}(x_c) = t^* + \frac{1}{2}\|v^*\|_2^2$. The vector $v^{I_k^c}(x_c)$ is accepted as an active front descent direction if and only if:
\begin{equation*}
	\pi^{I_k^c}(x_c) < -\epsilon_\pi \quad \text{and} \quad \|v^{I_k^c}(x_c)\|_2 \ge \epsilon_v,
\end{equation*}
with tolerances configured to $\epsilon_\pi = 10^{-5}$ and $\epsilon_v = 10^{-4}$. If no valid direction exists across all subsets, $x_c$ is recognized as a robust Pareto-critical point.
\subsubsection{Existing Method SVSDM} 
\textbf{Set-Valued Minimax Subproblem:} In contrast to multi-subset partitioning, Bouza et al. \cite{BouzaQuintanaTammer2021} evaluate the discrete scenario image $F(x_k) = \{ (f_1(x_k, \xi_i), \dots, f_m(x_k, \xi_i))^\top : i \in [p] \}$ and isolate its non-dominated set:
\begin{equation*}
	M_k = \operatorname{Min}\big(F(x_k), \mathbb{R}^m_+\big), \quad \text{with cardinality } \omega_k = |M_k| \le p.
\end{equation*}
Let $\mathcal{I}_{\text{act}}(x_k) \subseteq [p]$ be the indices of these non-dominated scenario outcomes. The collective descent direction $u_k \in \mathbb{R}^n$ is obtained via the convex quadratic problem:
\begin{align}
	\min_{(t, u) \in \mathbb{R} \times \mathbb{R}^n} \quad & t + \frac{1}{2} \|u\|_2^2 \label{eq:combined_bouza_qp} \\
	\text{subject to} \quad & \langle \nabla_x f_\ell(x_k, \xi_i), u \rangle - t \le 0, \quad \forall \ell \in [m], \; \forall i \in \mathcal{I}_{\text{act}}(x_k). \nonumber
\end{align}
If $\|u_k^*\|_2 < 10^{-4}$ or $t^* + \frac{1}{2}\|u_k^*\|_2^2 \ge -10^{-5}$, the point $x_k$ is stationary under the set-optimization ordering cone, and the trajectory halts.
\subsection{Line Search Procedure}
The line search parameters across all evaluated methods are standardized to initial trial step size $\Delta_k = 1.0$, contraction factor $\delta = \nu = 0.5$, and Armijo sufficient decrease parameter $\gamma = \beta = 10^{-4}$.

\begin{itemize}[leftmargin=*, noitemsep, topsep=3pt]
	\item \textbf{Algorithm~\ref{alg:robust-extrapolation} (RFSD with Extrapolation):} 
	Evaluates step sizes along the partial descent direction $v^{I_k^c}(x_c)$ bidirectionally to generate a step set $\mathcal{A}^*$:
	\begin{itemize}[leftmargin=1.5em, noitemsep, topsep=1pt]
		\item \emph{Contraction Phase:} If $\alpha = 1.0$ violates the front descent condition, i.e.,
		\begin{equation*}
			\exists\, x_j \in \widetilde{\mathcal{N}}_k^{I_k^c} \quad \text{s.t.} \quad F_{I_k^c}(x_j) + \gamma \alpha \pi^{I_k^c}(x_c)\boldsymbol{e}_{I_k^c} \prec F_{I_k^c}\bigl(x_c + \alpha v^{I_k^c}(x_c)\bigr),
		\end{equation*}
		geometric contraction $\alpha \leftarrow \delta \alpha$ is iteratively applied (up to 8 times) until acceptance, assigning $\mathcal{A}^* \leftarrow \{\alpha\}$.
		\item \emph{Extrapolation Phase:} If $\alpha = 1.0$ satisfies front descent, it is included in $\mathcal{A}^*$, and forward expansions $\alpha_{\text{next}} = \alpha / \delta$ are evaluated for up to 5 steps. Each expanded step is accepted into $\mathcal{A}^*$ provided it remains non-dominated with respect to the archive and satisfies:
		\begin{equation*}
			F_{I_k^c}\bigl(x_c + \alpha v^{I_k^c}(x_c)\bigr) + \gamma \frac{1-\delta}{\delta} \alpha \pi^{I_k^c}(x_c)\boldsymbol{e}_{I_k^c} \not\prec F_{I_k^c}\left(x_c + \frac{\alpha}{\delta} v^{I_k^c}(x_c)\right).
		\end{equation*}
	\end{itemize}
	\item \textbf{Algorithm~\ref{alg:robust-armijo} (RFSD with Standard Armijo):} 
	Conducts standard geometric backtracking along the discrete set $\alpha \in \{1.0, \delta, \delta^2, \dots, \delta^8\}$. It accepts the first step size satisfying:
	\begin{equation*}
		\nexists\, x_j \in \widetilde{\mathcal{N}}_k^{I_k^c} \quad \text{s.t.} \quad F_{I_k^c}(x_j) + \gamma \alpha \pi^{I_k^c}(x_c)\boldsymbol{e}_{I_k^c} \prec F_{I_k^c}\bigl(x_c + \alpha v^{I_k^c}(x_c)\bigr).
	\end{equation*}
	The routine returns a single scalar step size $\alpha$, generating at most one candidate point per active subset $I_k^c$.
	\item \textbf{SVSDM (Armijo-Type Set-Valued Line Search):} 
	Computes a single scalar step length $t_k = \nu^q$ with $q \in \{0, 1, \dots, 8\}$ such that descent is attained simultaneously across all active scenario outcomes:
	\begin{equation*}
		f_\ell(x_k + \nu^q u_k, \xi_i) \le f_\ell(x_k, \xi_i) + \beta \nu^q \langle \nabla_x f_\ell(x_k, \xi_i), u_k \rangle, \quad \forall \ell \in [m], \; \forall i \in \mathcal{I}_{\text{act}}(x_k).
	\end{equation*}
	The single trajectory is then updated to $x_{k+1} = x_k + t_k u_k$.
\end{itemize}
\noindent\textit{Remark:} For benchmark instances equipped with explicit search domains $[\mathrm{lb}, \mathrm{ub}]$, trial points outside the compact domain are trivially clipped to ensure valid domain evaluations without altering the unconstrained descent properties inside the interior.
\subsection{Experimental Setup and Implementation Details}
To ensure a fair and consistent benchmark across all test problems, each algorithm was evaluated under an identical computational setup:

\begin{itemize}[leftmargin=*, noitemsep, topsep=3pt]
	\item \textbf{Initial Sampling ($\mathcal{N}_0$):} 
	Every method began from the same pool of $N = 500$ starting points, constructed by combining 200 deterministic diagonal seeds across the search space with 300 points drawn uniformly at random. For the baseline SVSDM~\cite{BouzaQuintanaTammer2021}, these $N$ points served as independent initial guesses $x_0^{(r)}$ ($r = 1, \dots, N$) to generate single-point descent paths.
	
	\item \textbf{Dynamic Archive Update:} 
	In our proposed front methods (Algorithms~\ref{alg:rfsd-main} and~\ref{algextra:rfsd-main}), whenever a candidate point $x_{\text{trial}}$ is accepted by the line search, it is immediately merged into the current archive, eliminating any existing members dominated by it:
	\begin{equation}
		\widetilde{\mathcal{N}}_k \leftarrow \left\{ x_j \in \widetilde{\mathcal{N}}_k : \Phi(x_{\text{trial}}) \not\prec \Phi(x_j) \right\} \cup \{x_{\text{trial}}\}.
	\end{equation}
	
	\item \textbf{Diversity and Spacing Control:} 
	At the end of each iteration—and after collecting all terminal solutions from the multi-start runs of SVSDM—we extract the mutually non-dominated frontier. To avoid point overcrowding in flat regions and preserve an even spread, solutions are filtered using an objective-space distance threshold:
	\begin{equation}
		\|\Phi(x) - \Phi(x')\|_2 \ge \epsilon_{\text{dist}} = 0.08, \quad \forall x, x' \in \mathcal{N}_{k+1}, \; x \neq x'.
	\end{equation}
	
	\item \textbf{Termination Criteria:} 
	The proposed algorithms stop when the iteration limit $K_{\max} = 100$ is reached or when no archive point can find an acceptable descent direction. For SVSDM, each individual trajectory halts if the search direction norm satisfies $\|u_k\|_2 < 10^{-4}$, the step size drops below $t_k < 10^{-5}$, or the trajectory reaches a cap of 30 iterations.
	\item \textbf{Computational Environment:} 
	All codes were written in Python 3.10. The underlying convex quadratic subproblems~\eqref{eq:combined_rfsd_qp} and~\eqref{eq:combined_bouza_qp} were solved using CVXOPT (v1.3.2) with default interior-point stopping tolerances set to $10^{-8}$. Numerical tests were carried out on a workstation powered by an AMD Ryzen 7 processor with 16~GB RAM, using a fixed random seed (42) to guarantee reproducibility.
\end{itemize}
\begin{figure*}[!htbp]
	\centering
	\renewcommand{\thesubfigure}{\arabic{subfigure}}
	\captionsetup[subfigure]{font=scriptsize, skip=1pt}
	
	\begin{subfigure}[t]{0.19\textwidth}
		\centering
		\includegraphics[width=\linewidth]{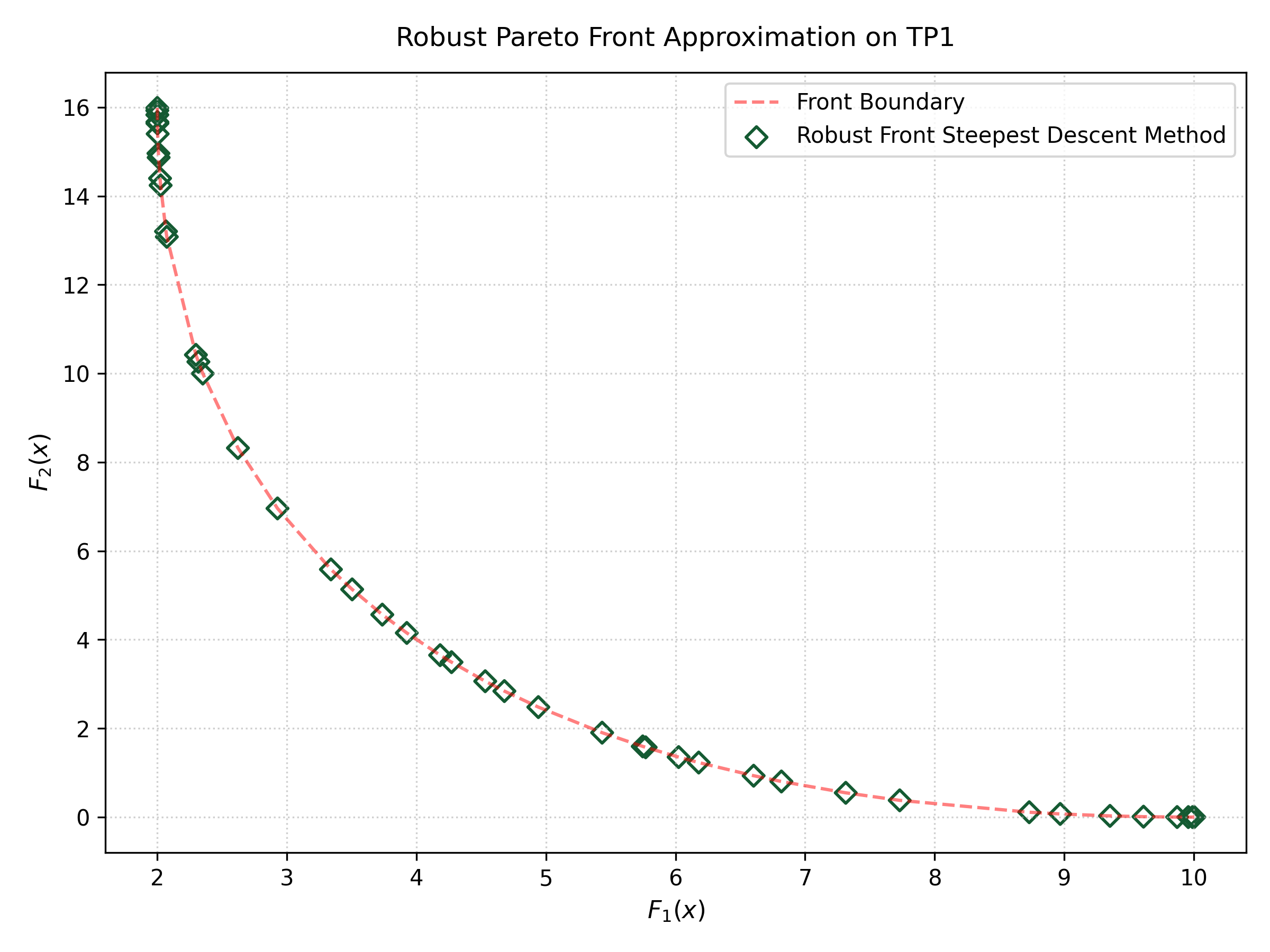}
		\caption{TP1}
	\end{subfigure}\hfill
	\begin{subfigure}[t]{0.19\textwidth}
		\centering
		\includegraphics[width=\linewidth]{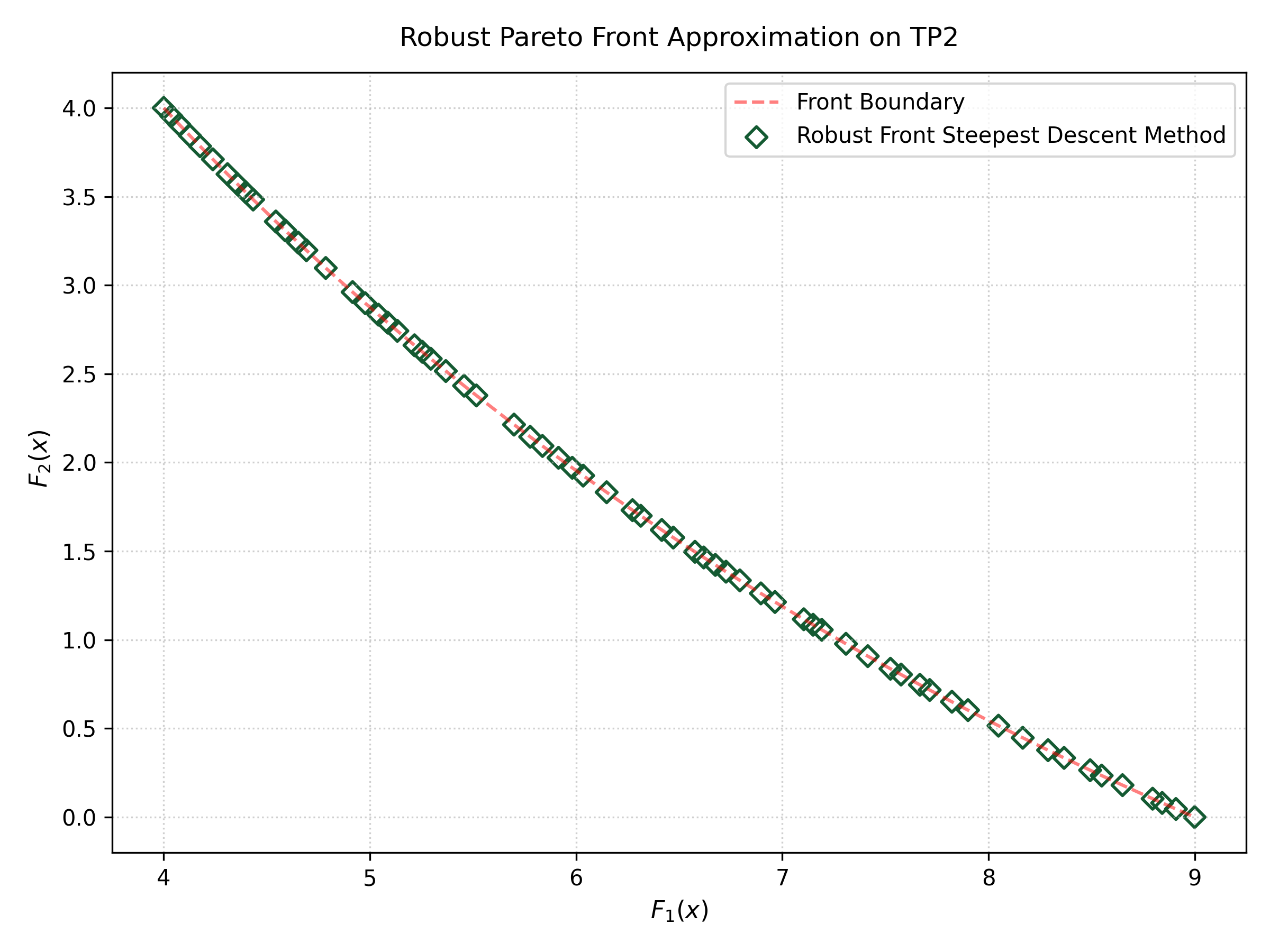}
		\caption{TP2}
	\end{subfigure}\hfill
	\begin{subfigure}[t]{0.19\textwidth}
		\centering
		\includegraphics[width=\linewidth]{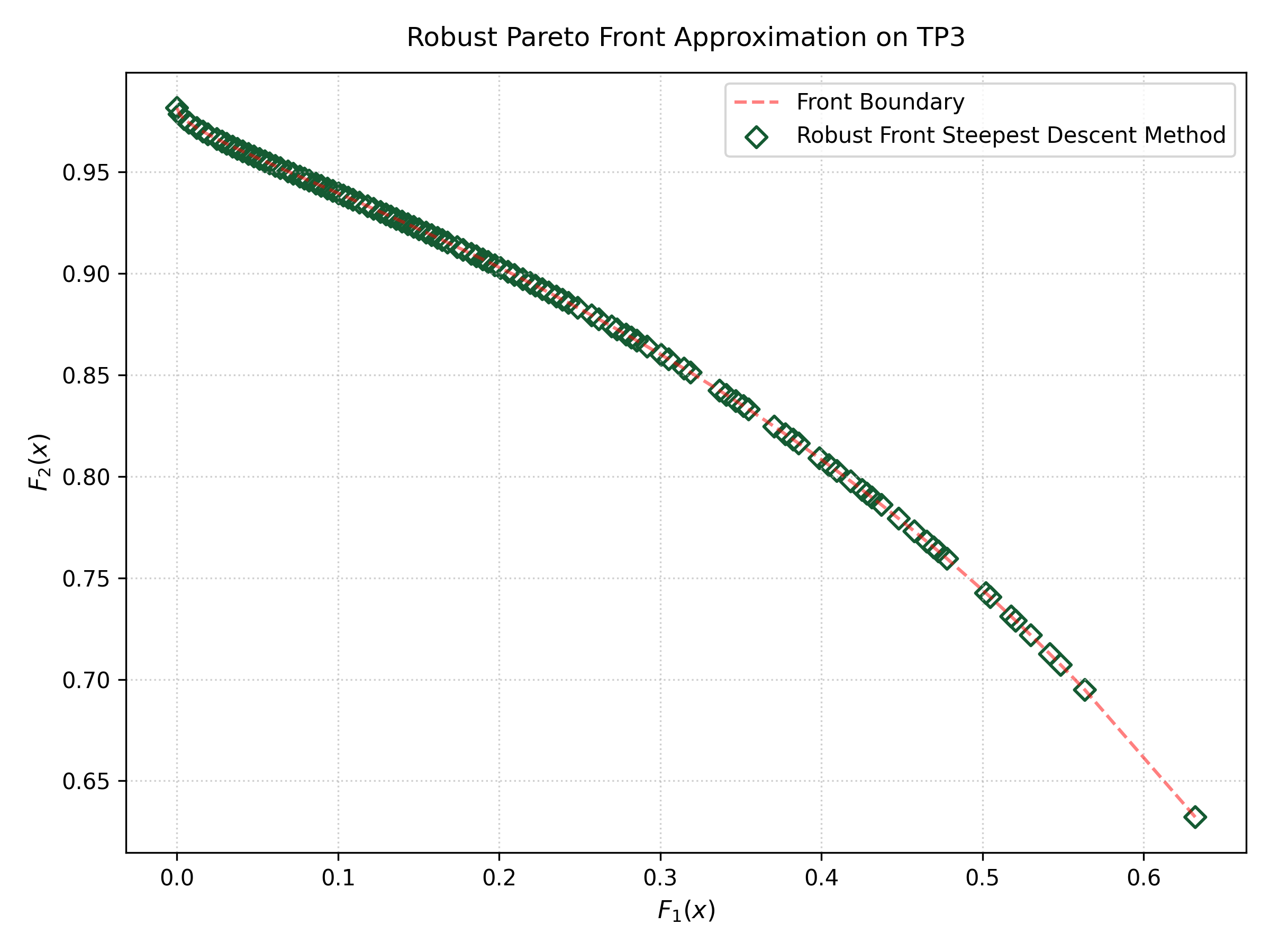}
		\caption{TP3}
	\end{subfigure}\hfill
	\begin{subfigure}[t]{0.19\textwidth}
		\centering
		\includegraphics[width=\linewidth]{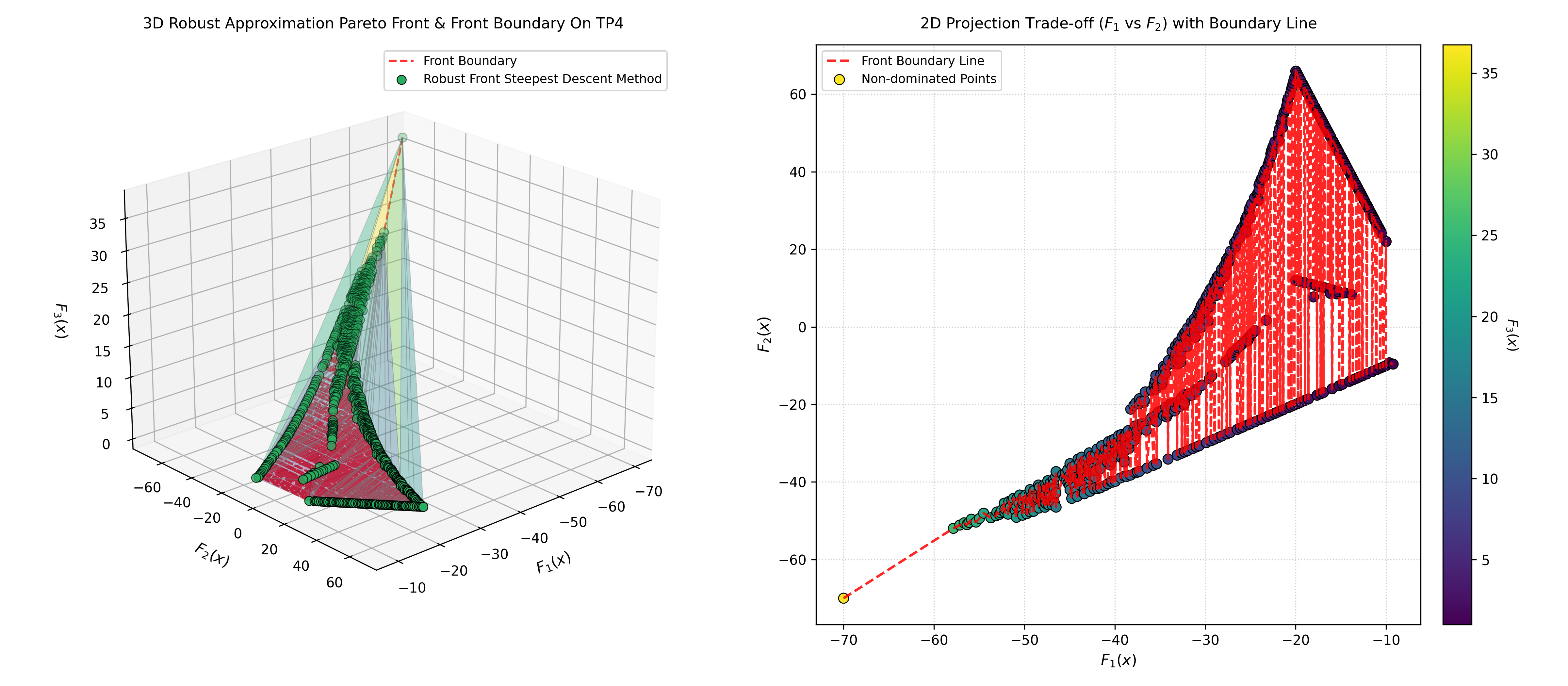}
		\caption{TP4}
	\end{subfigure}\hfill
	\begin{subfigure}[t]{0.19\textwidth}
		\centering
		\includegraphics[width=\linewidth]{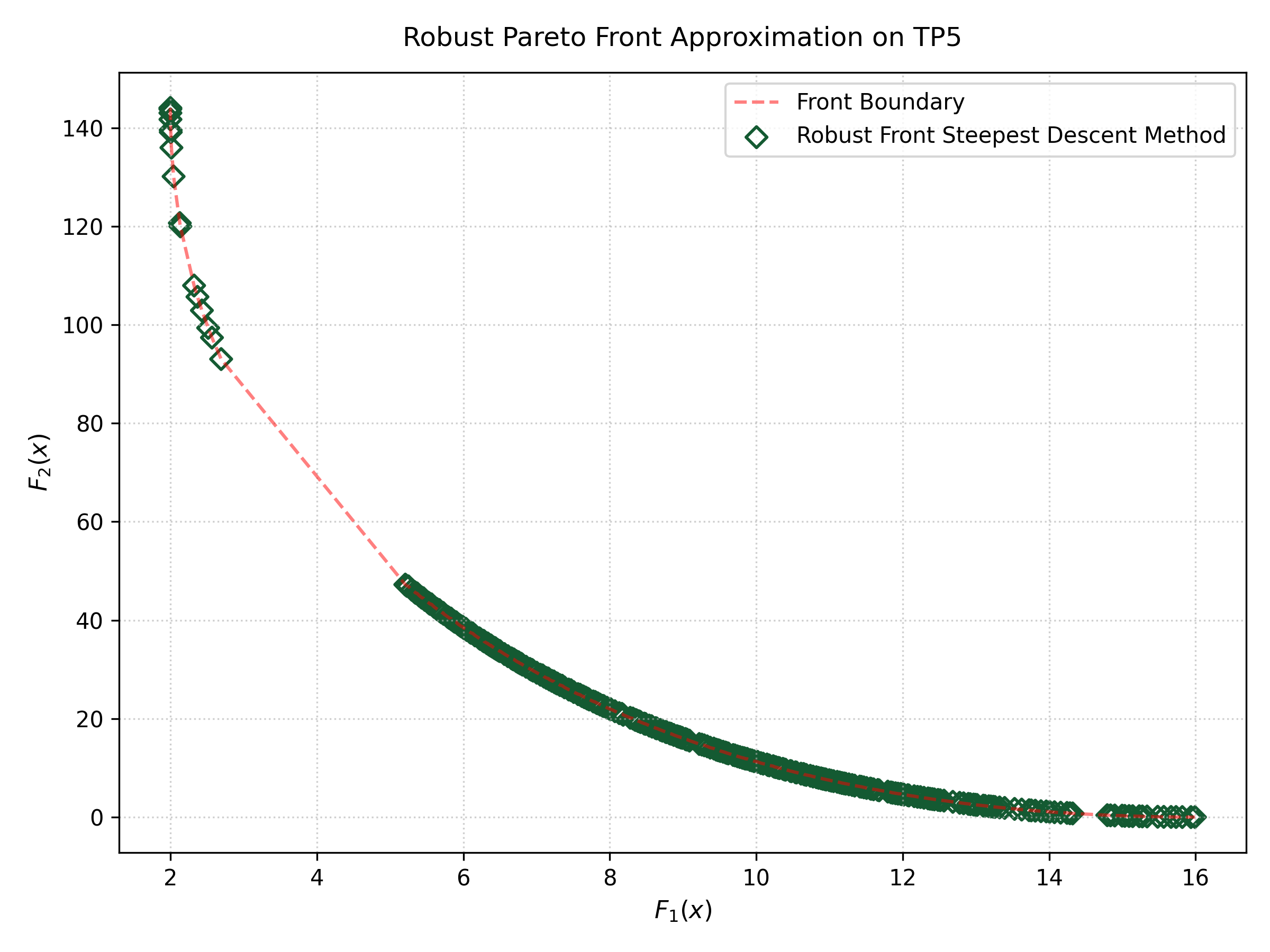}
		\caption{TP5}
	\end{subfigure}
	
	\vspace{0.8mm}
	
	\begin{subfigure}[t]{0.19\textwidth}
		\centering
		\includegraphics[width=\linewidth]{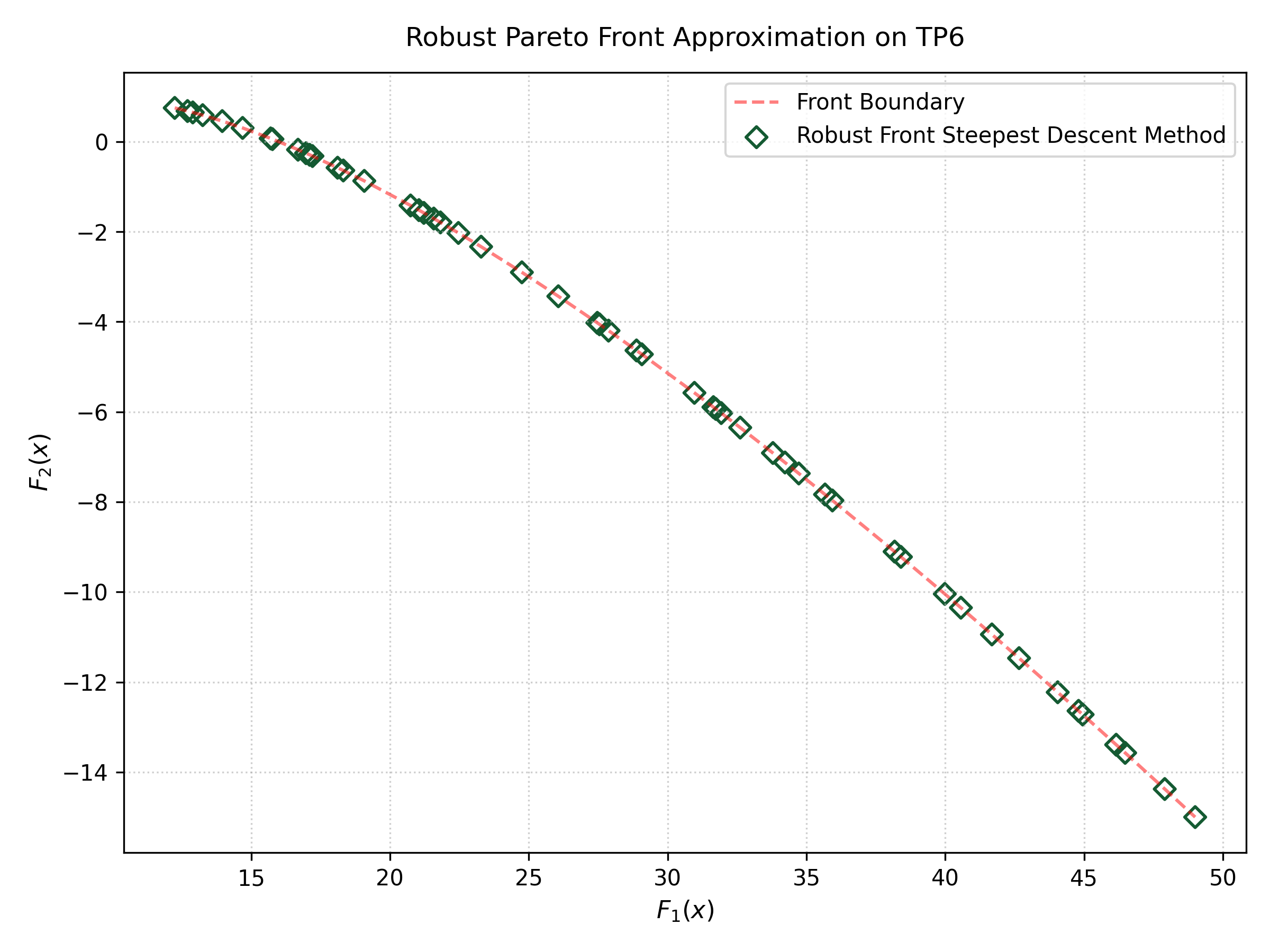}
		\caption{TP6}
	\end{subfigure}\hfill
	\begin{subfigure}[t]{0.19\textwidth}
		\centering
		\includegraphics[width=\linewidth]{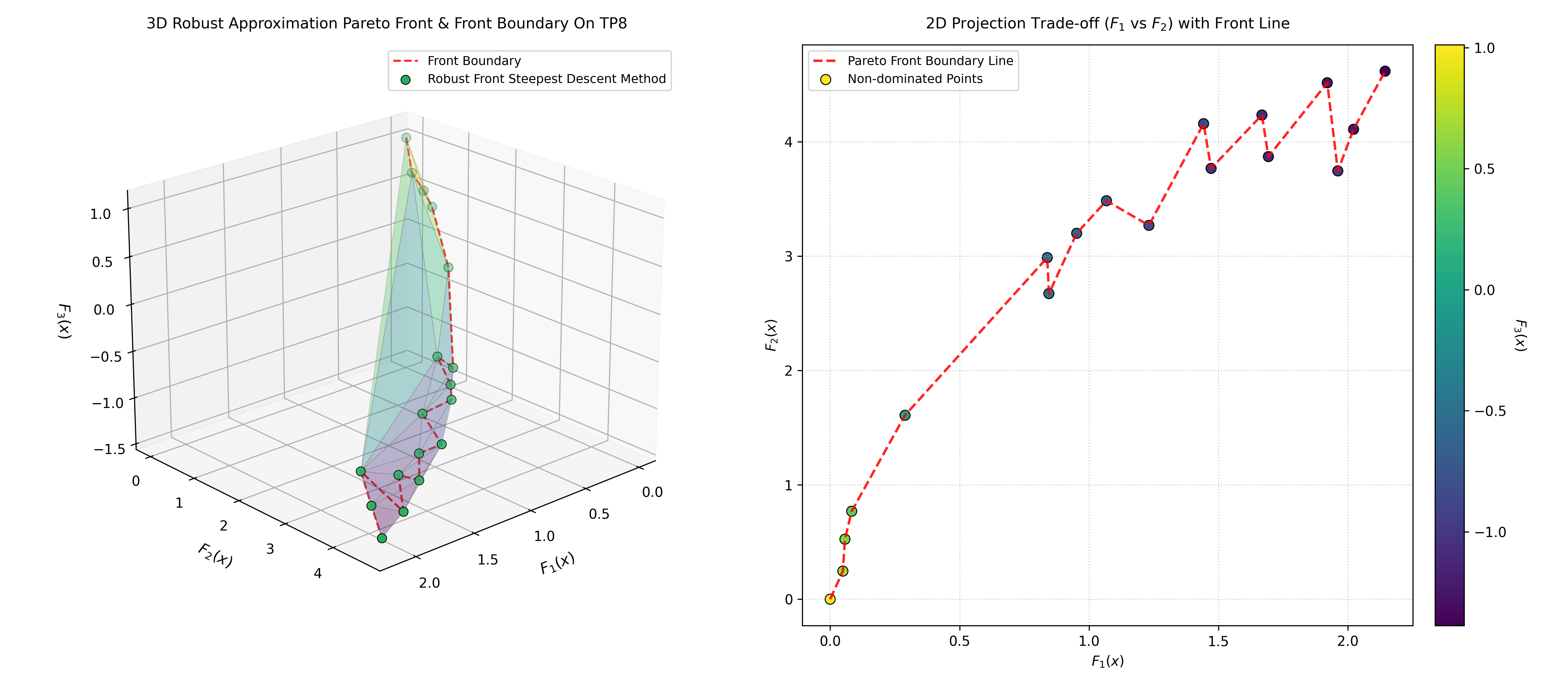}
		\caption{TP7}
	\end{subfigure}\hfill
	\begin{subfigure}[t]{0.19\textwidth}
		\centering
		\includegraphics[width=\linewidth]{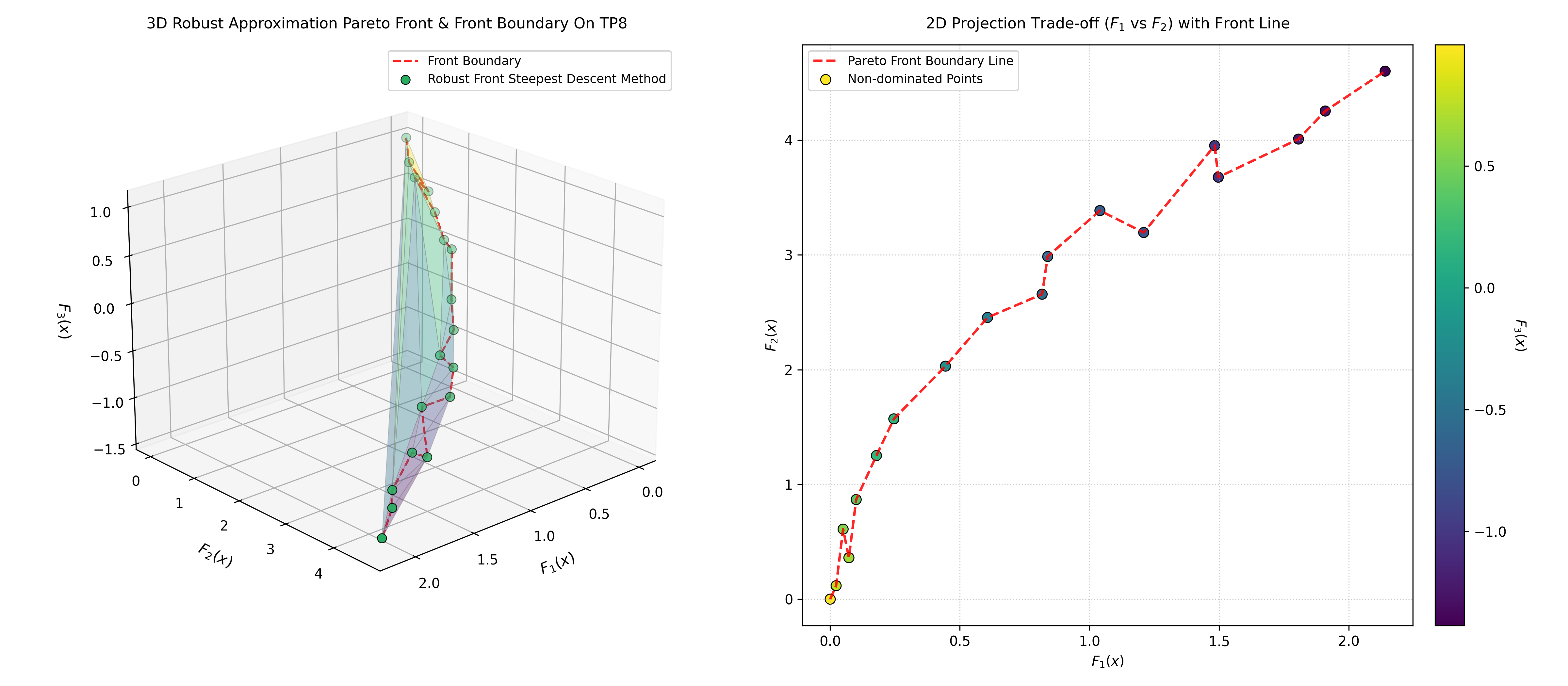}
		\caption{TP8}
	\end{subfigure}\hfill
	\begin{subfigure}[t]{0.19\textwidth}
		\centering
		\includegraphics[width=\linewidth]{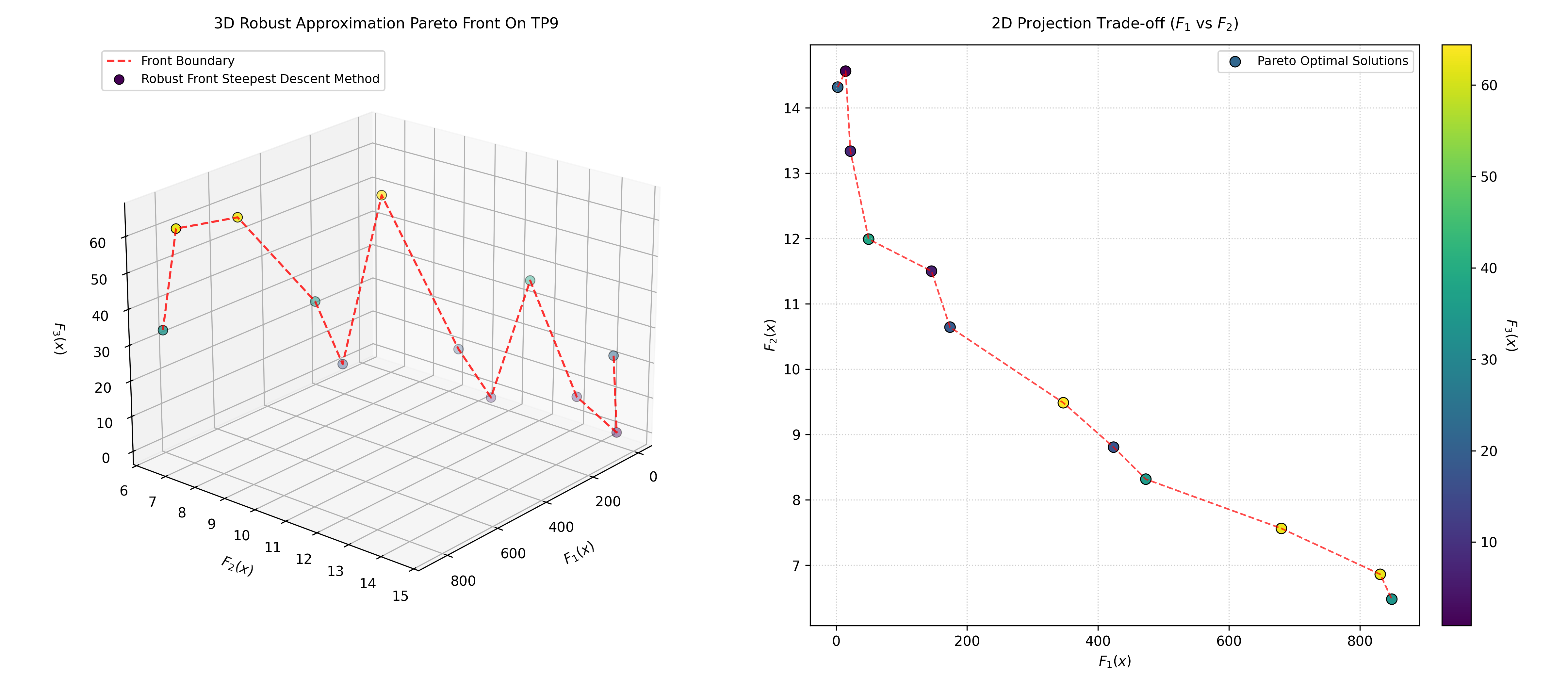}
		\caption{TP9}
	\end{subfigure}\hfill
	\begin{subfigure}[t]{0.19\textwidth}
		\centering
		\includegraphics[width=\linewidth]{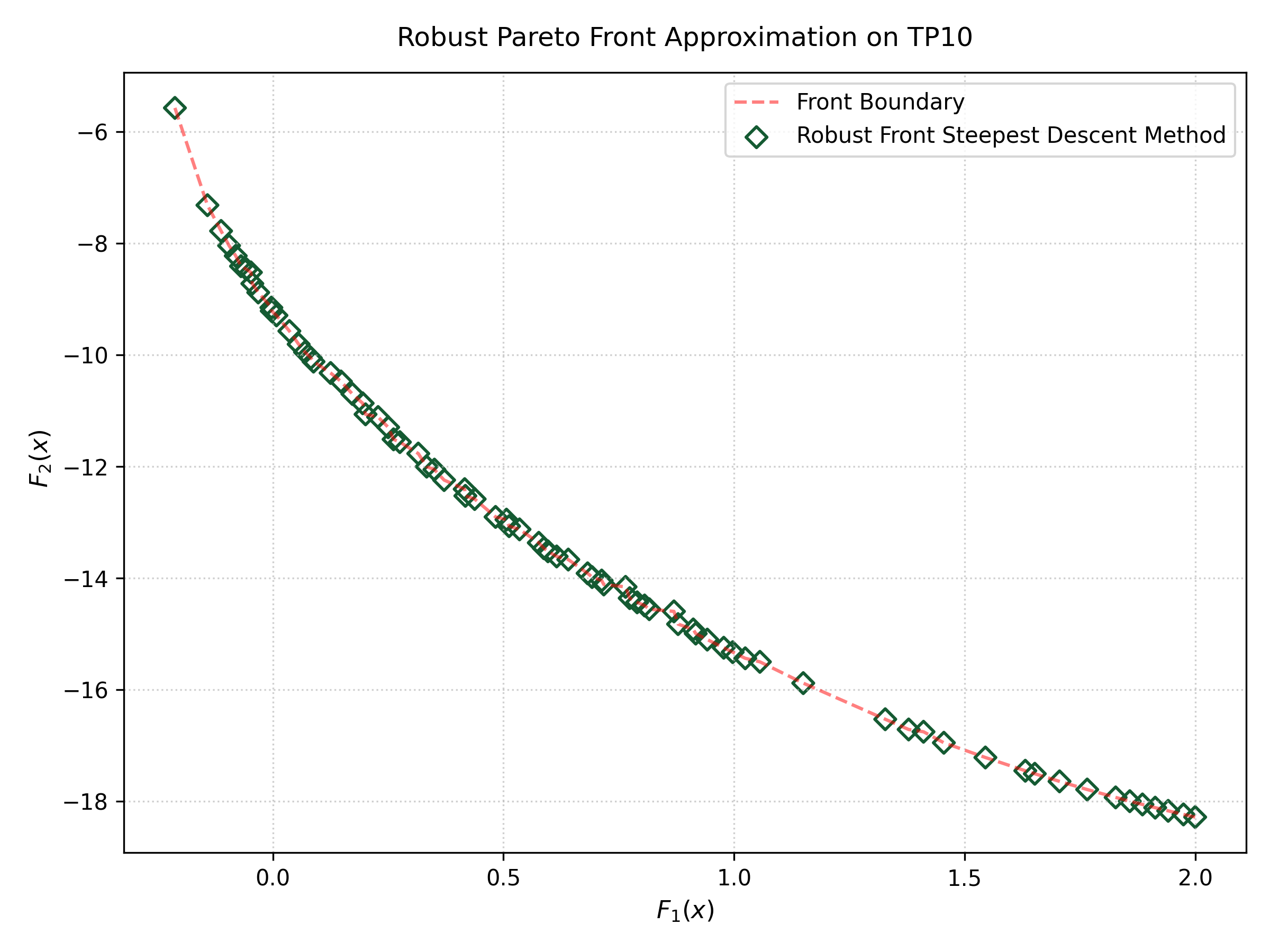}
		\caption{TP10}
	\end{subfigure}
	
	\vspace{0.8mm}
	
	\begin{subfigure}[t]{0.19\textwidth}
		\centering
		\includegraphics[width=\linewidth]{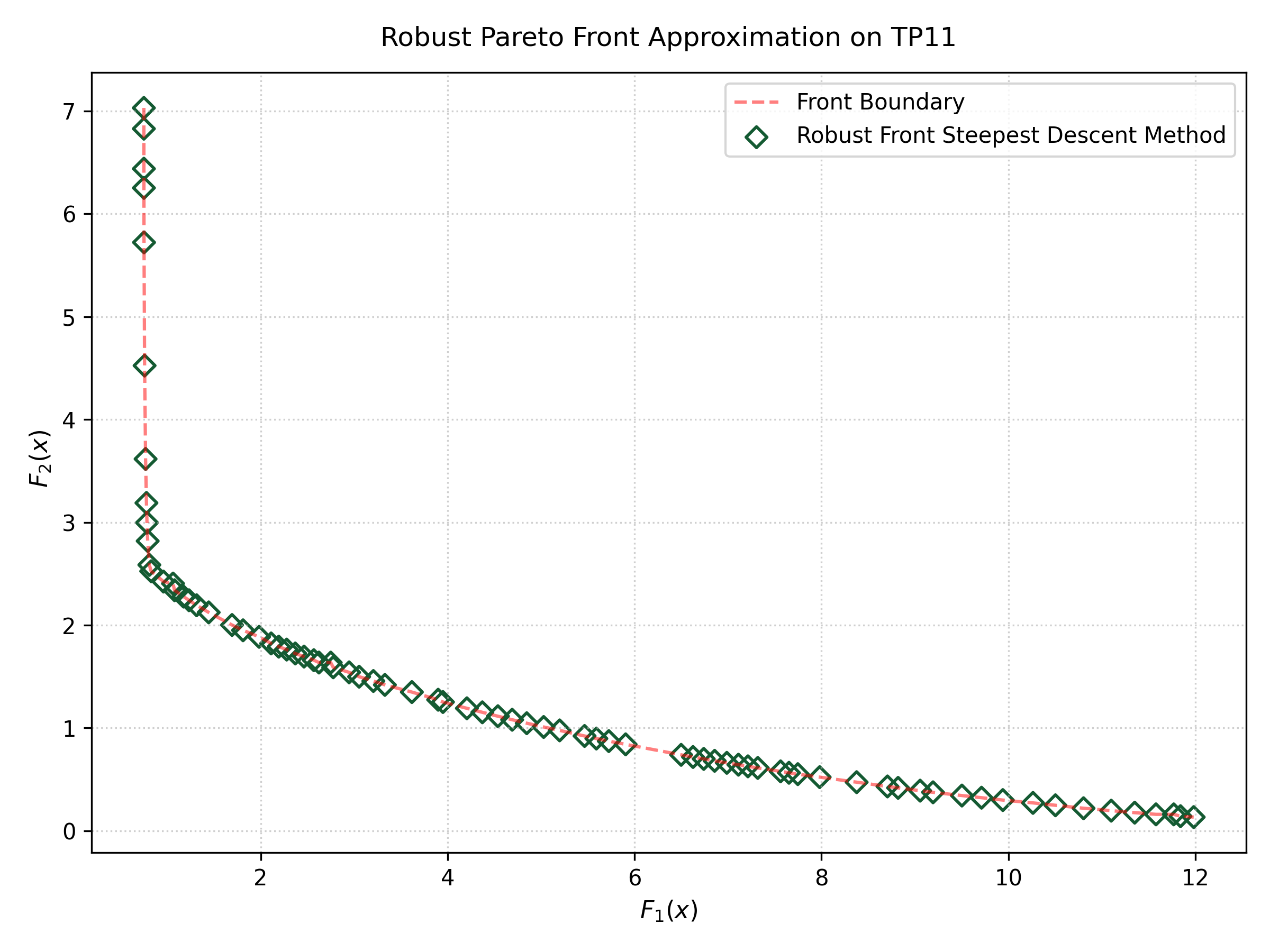}
		\caption{TP11}
	\end{subfigure}\hfill
	\begin{subfigure}[t]{0.19\textwidth}
		\centering
		\includegraphics[width=\linewidth]{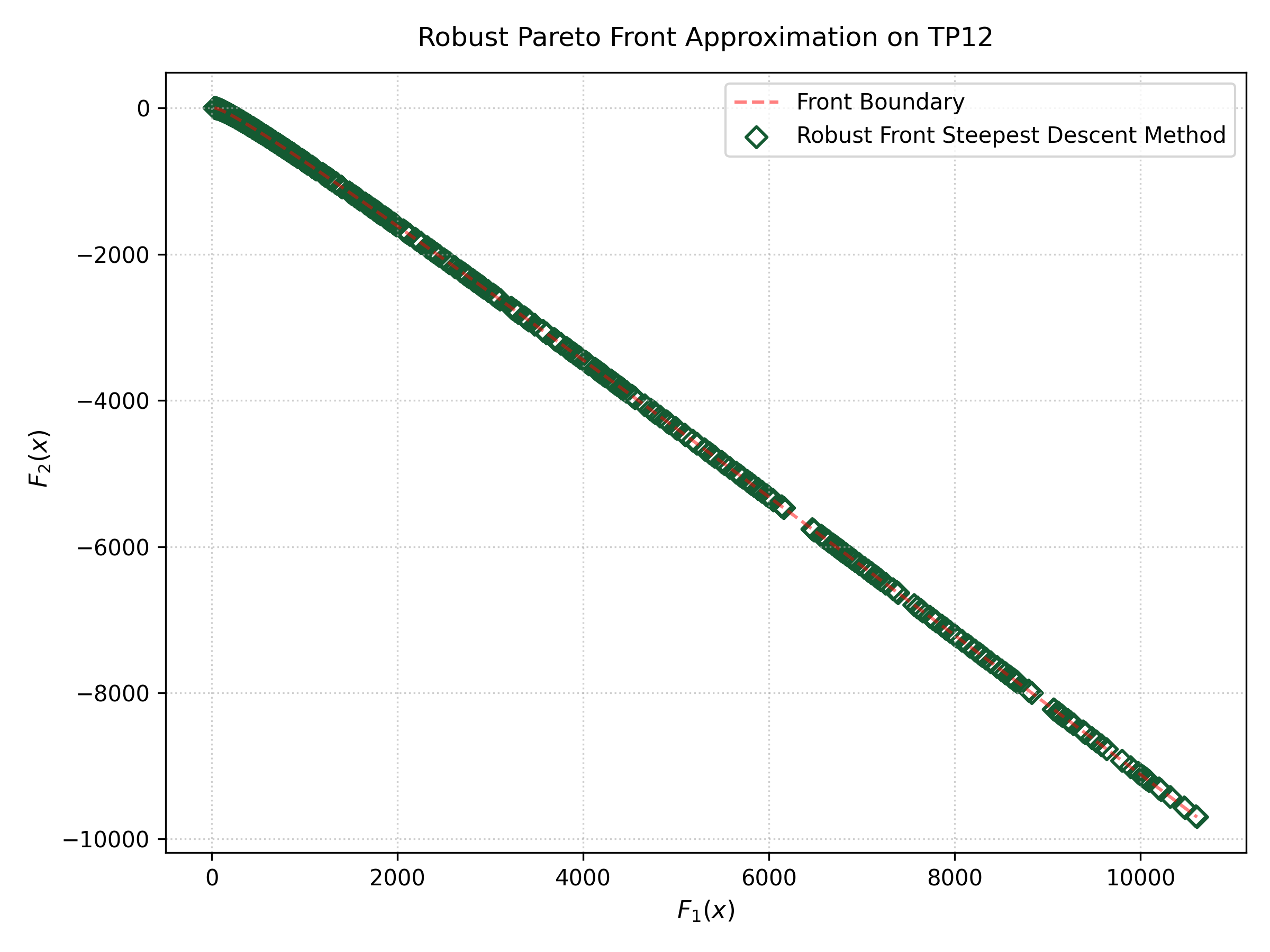}
		\caption{TP12}
	\end{subfigure}\hfill
	\begin{subfigure}[t]{0.19\textwidth}
		\centering
		\includegraphics[width=\linewidth]{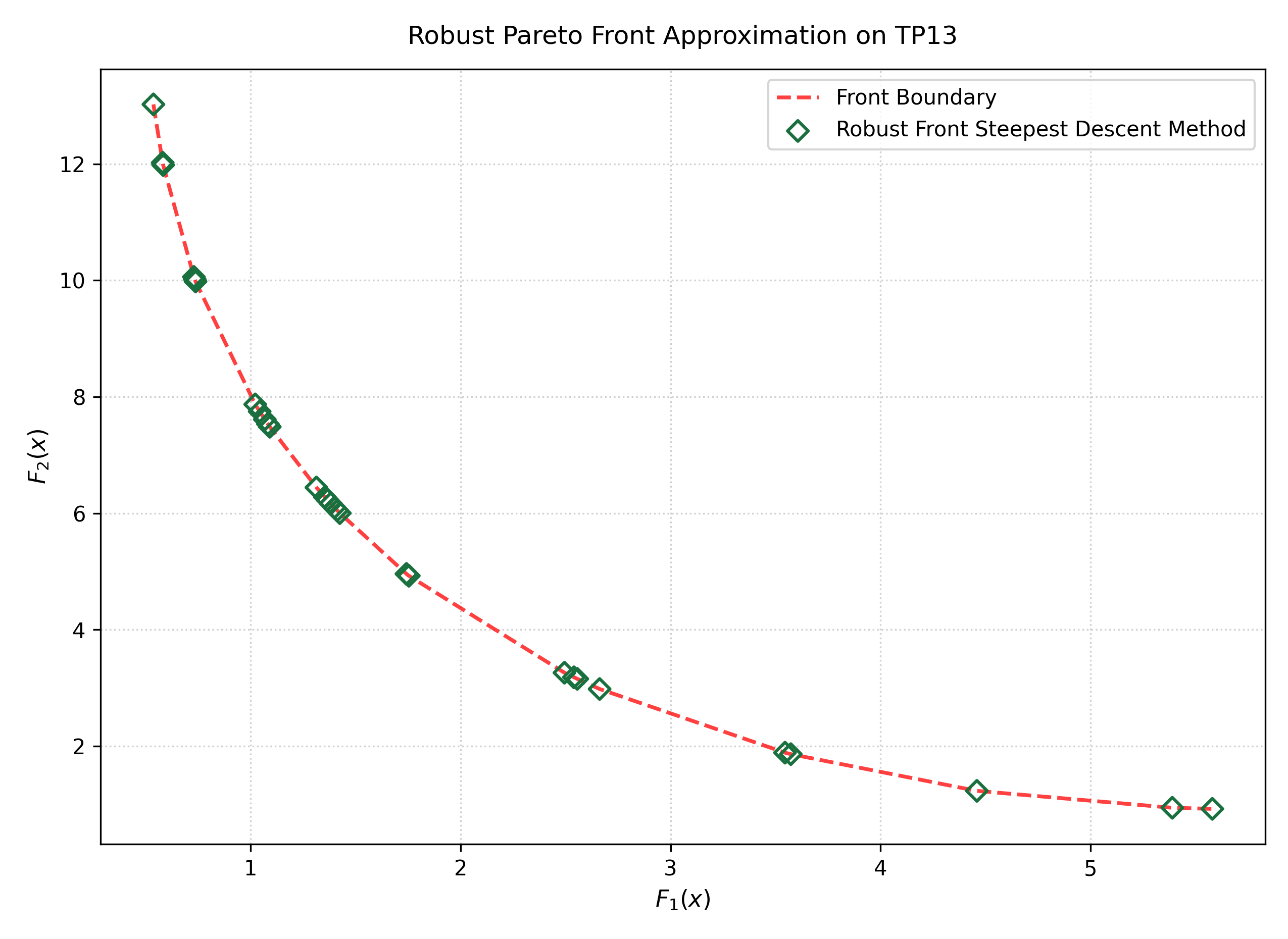}
		\caption{TP13}
	\end{subfigure}\hfill
	\begin{subfigure}[t]{0.19\textwidth}
		\centering
		\includegraphics[width=\linewidth]{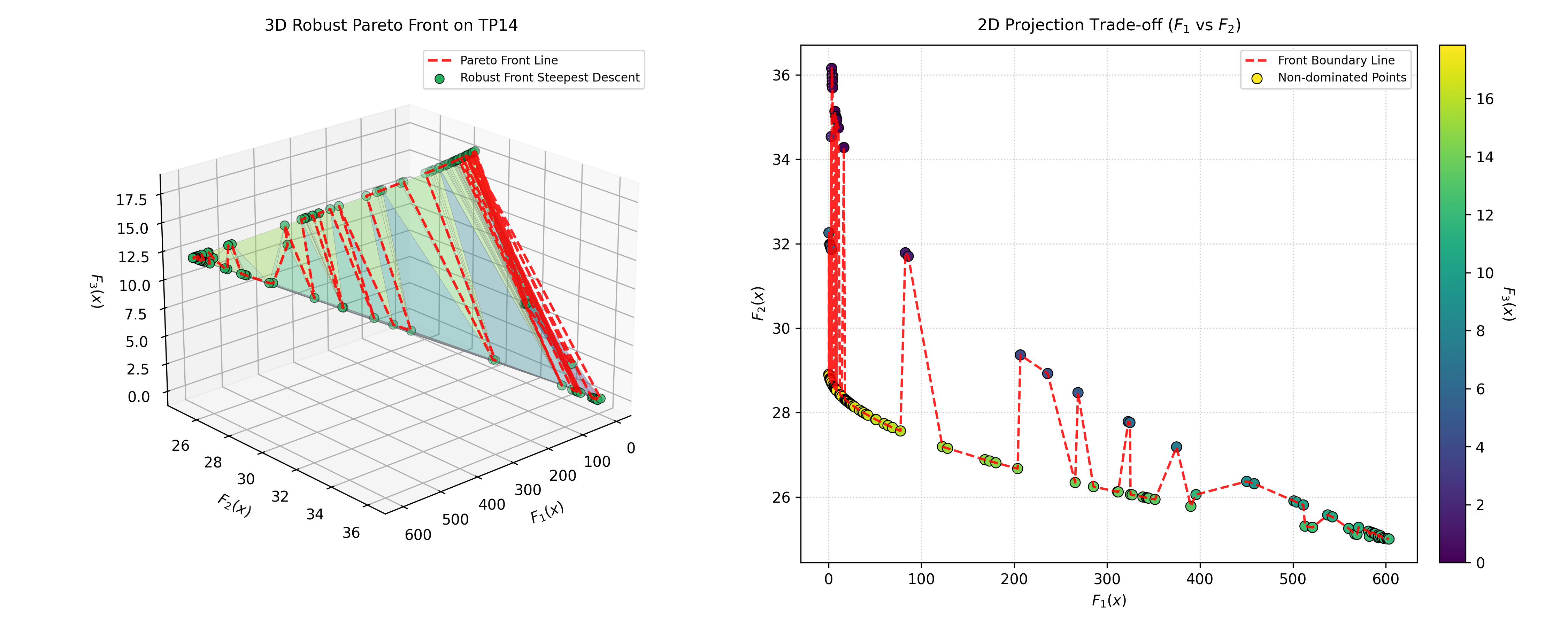}
		\caption{TP14}
	\end{subfigure}\hfill
	\begin{subfigure}[t]{0.19\textwidth}
		\centering
		\includegraphics[width=\linewidth]{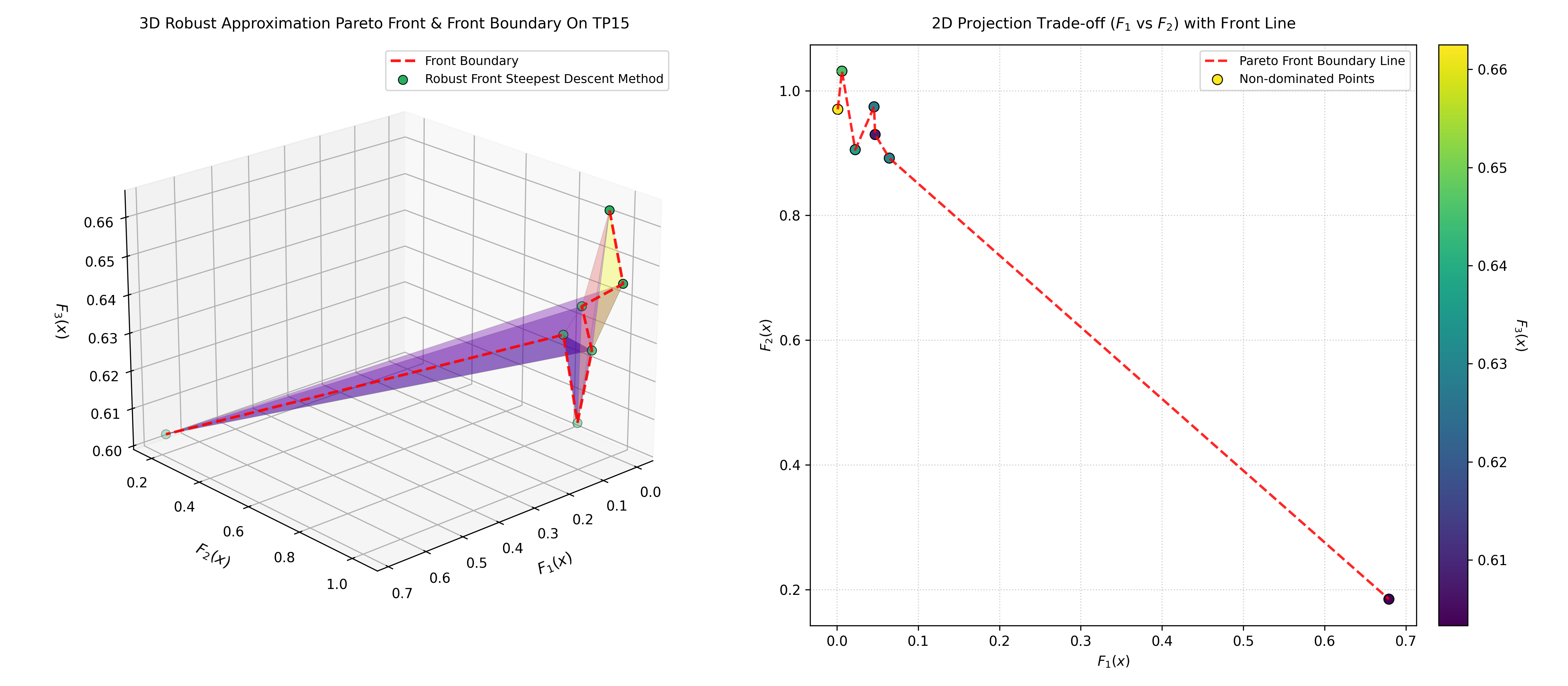}
		\caption{TP15}
	\end{subfigure}
	
	\vspace{0.8mm}
	
	\begin{subfigure}[t]{0.19\textwidth}
		\centering
		\includegraphics[width=\linewidth]{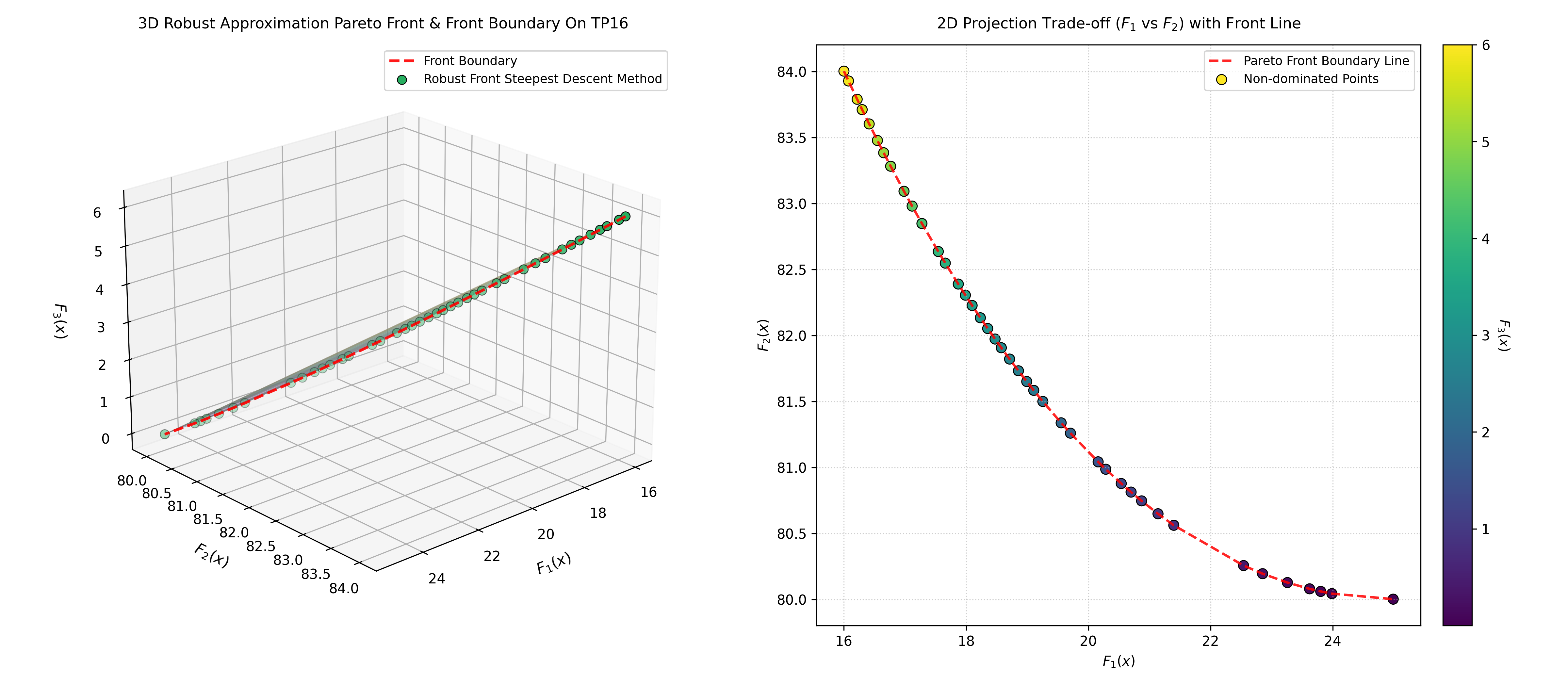}
		\caption{TP16}
	\end{subfigure}\hfill
	\begin{subfigure}[t]{0.19\textwidth}
		\centering
		\includegraphics[width=\linewidth]{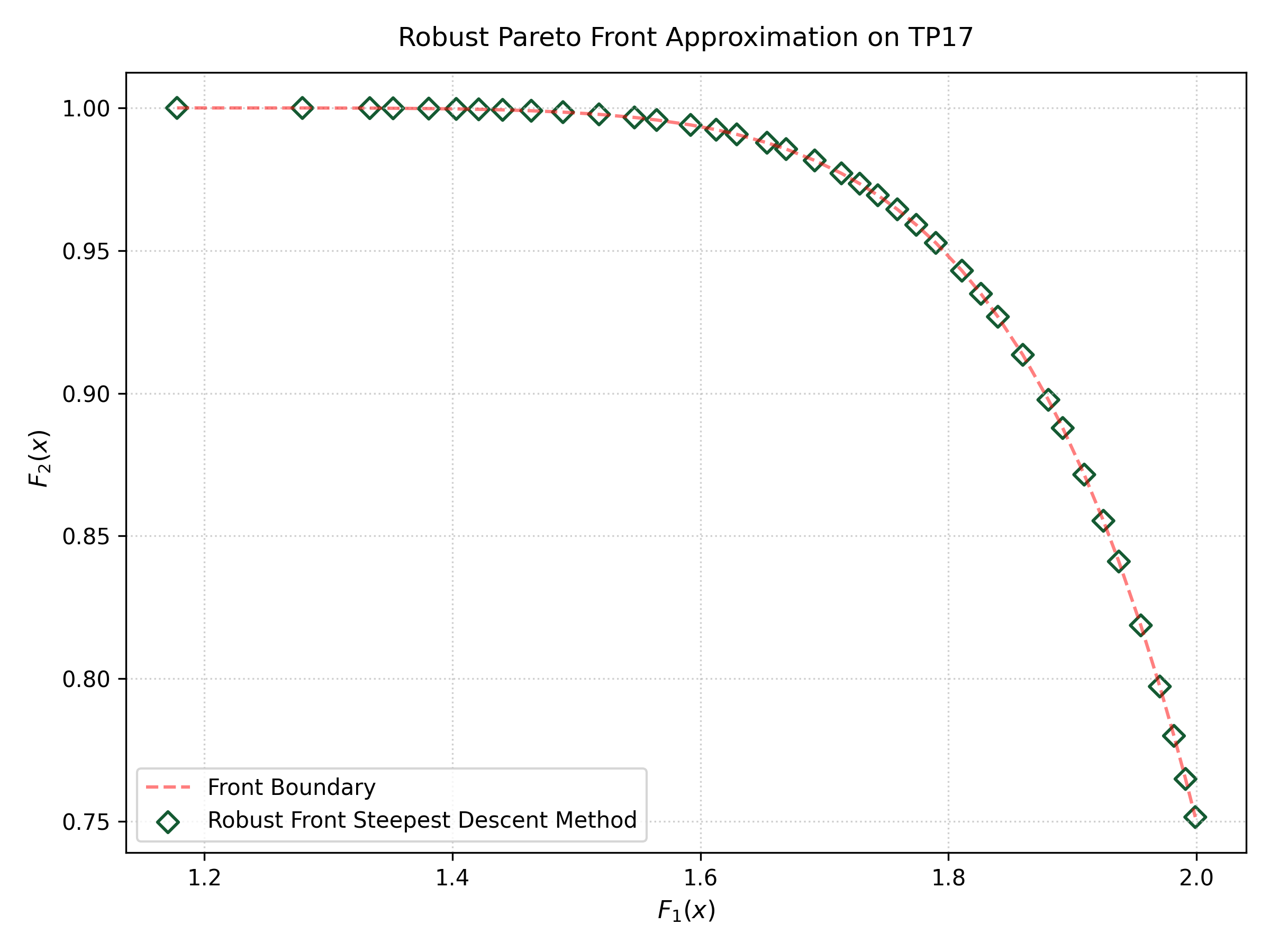}
		\caption{TP17}
	\end{subfigure}\hfill
	\begin{subfigure}[t]{0.19\textwidth}
		\centering
		\includegraphics[width=\linewidth]{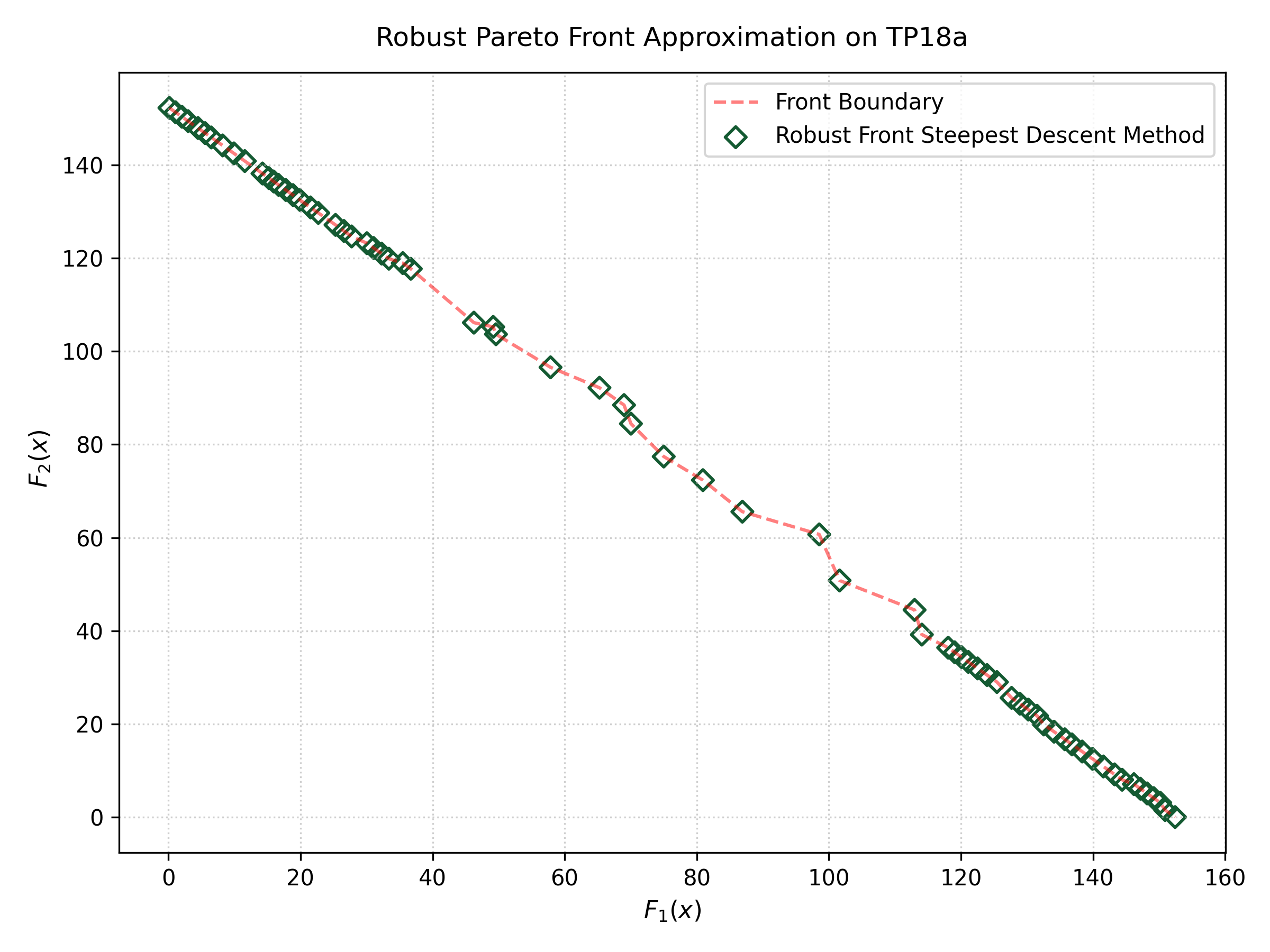}
		\caption{TP18a}
	\end{subfigure}\hfill
	\begin{subfigure}[t]{0.19\textwidth}
		\centering
		\includegraphics[width=\linewidth]{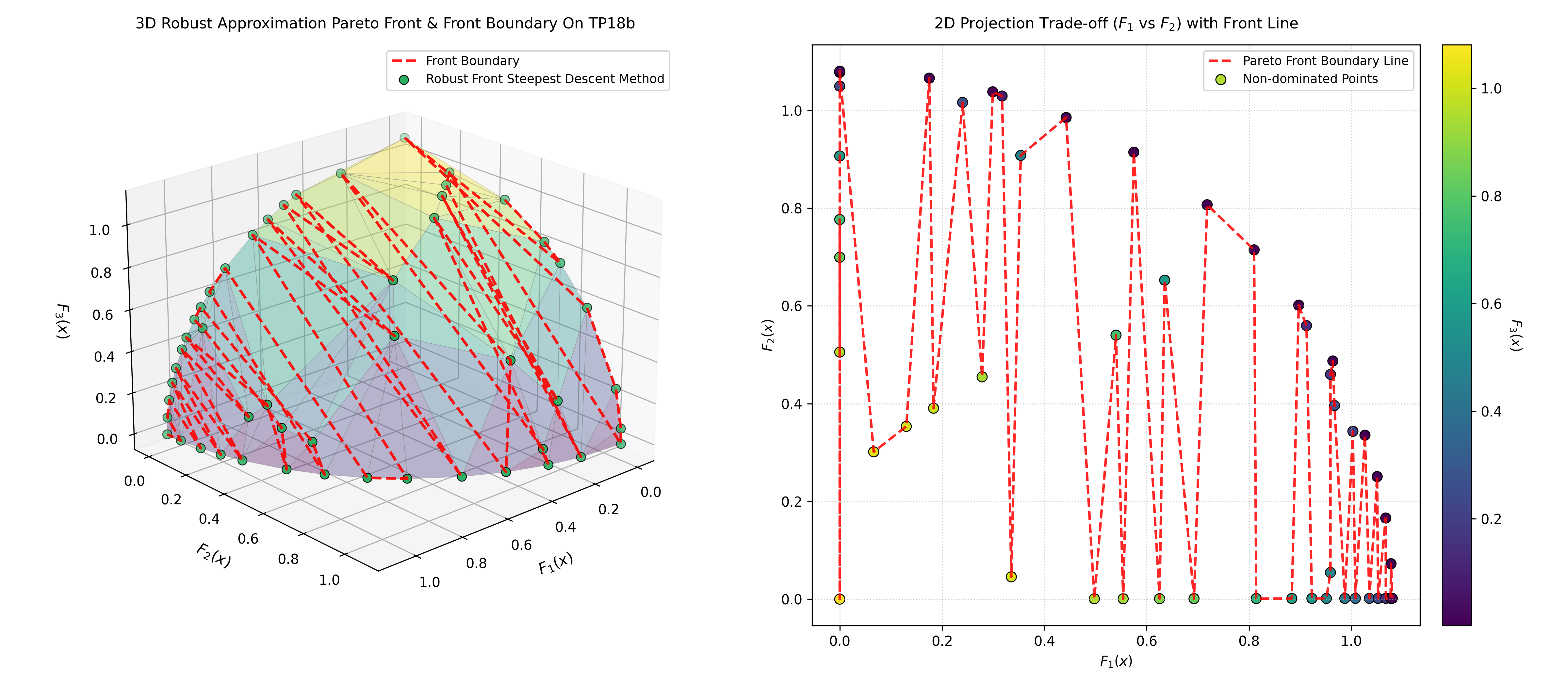}
		\caption{TP18b}
	\end{subfigure}\hfill
	\begin{subfigure}[t]{0.19\textwidth}
		\centering
		\includegraphics[width=\linewidth]{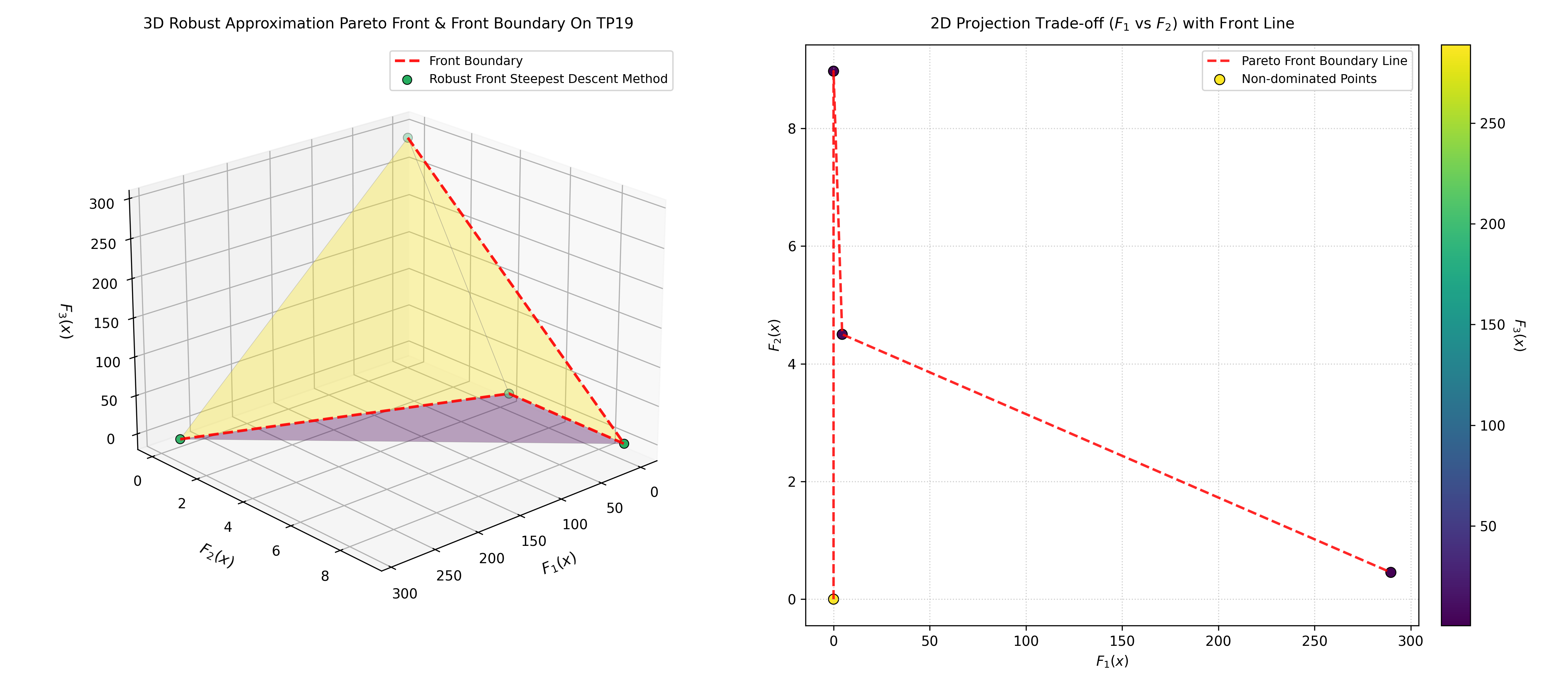}
		\caption{TP19}
	\end{subfigure}
	
	\vspace{0.8mm}
	
	\begin{subfigure}[t]{0.19\textwidth}
		\centering
		\includegraphics[width=\linewidth]{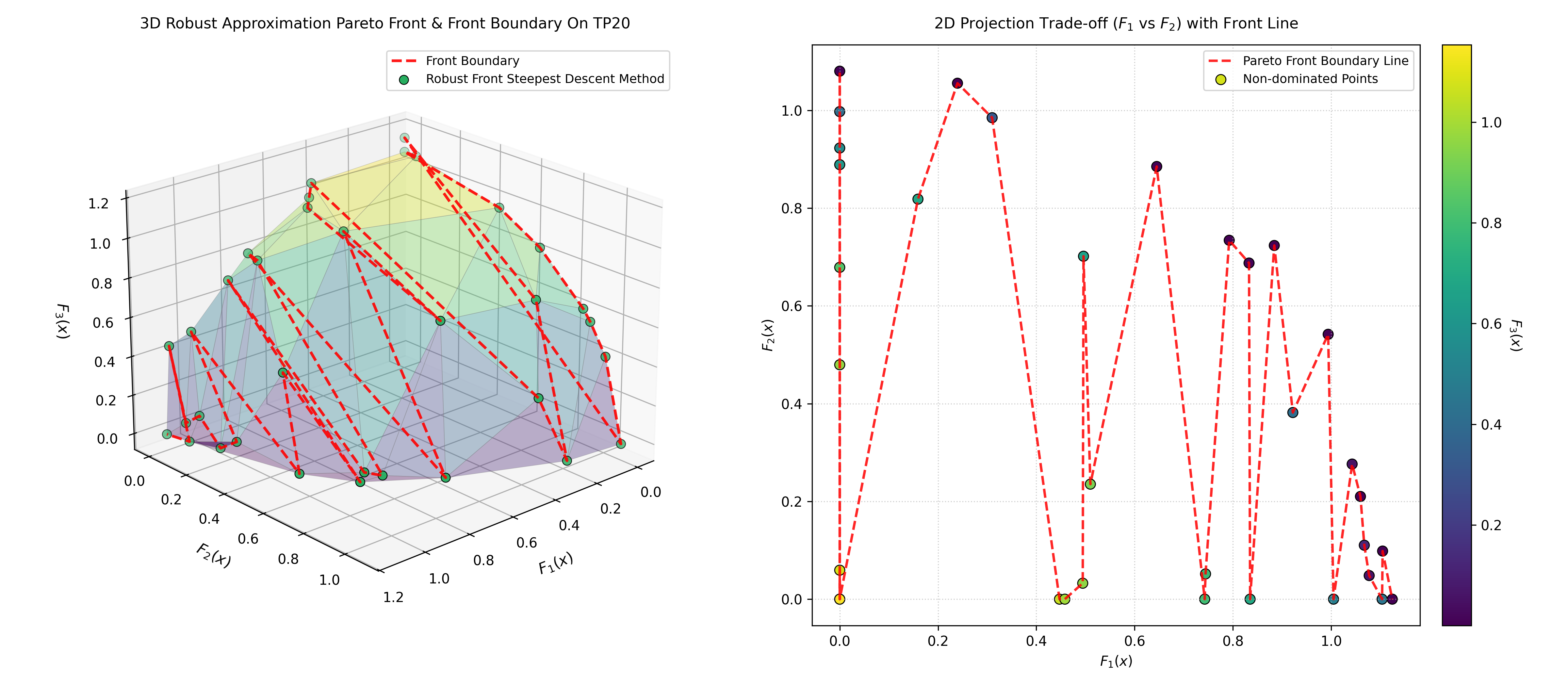}
		\caption{TP20}
	\end{subfigure}\hfill
	\begin{subfigure}[t]{0.19\textwidth}
		\centering
		\includegraphics[width=\linewidth]{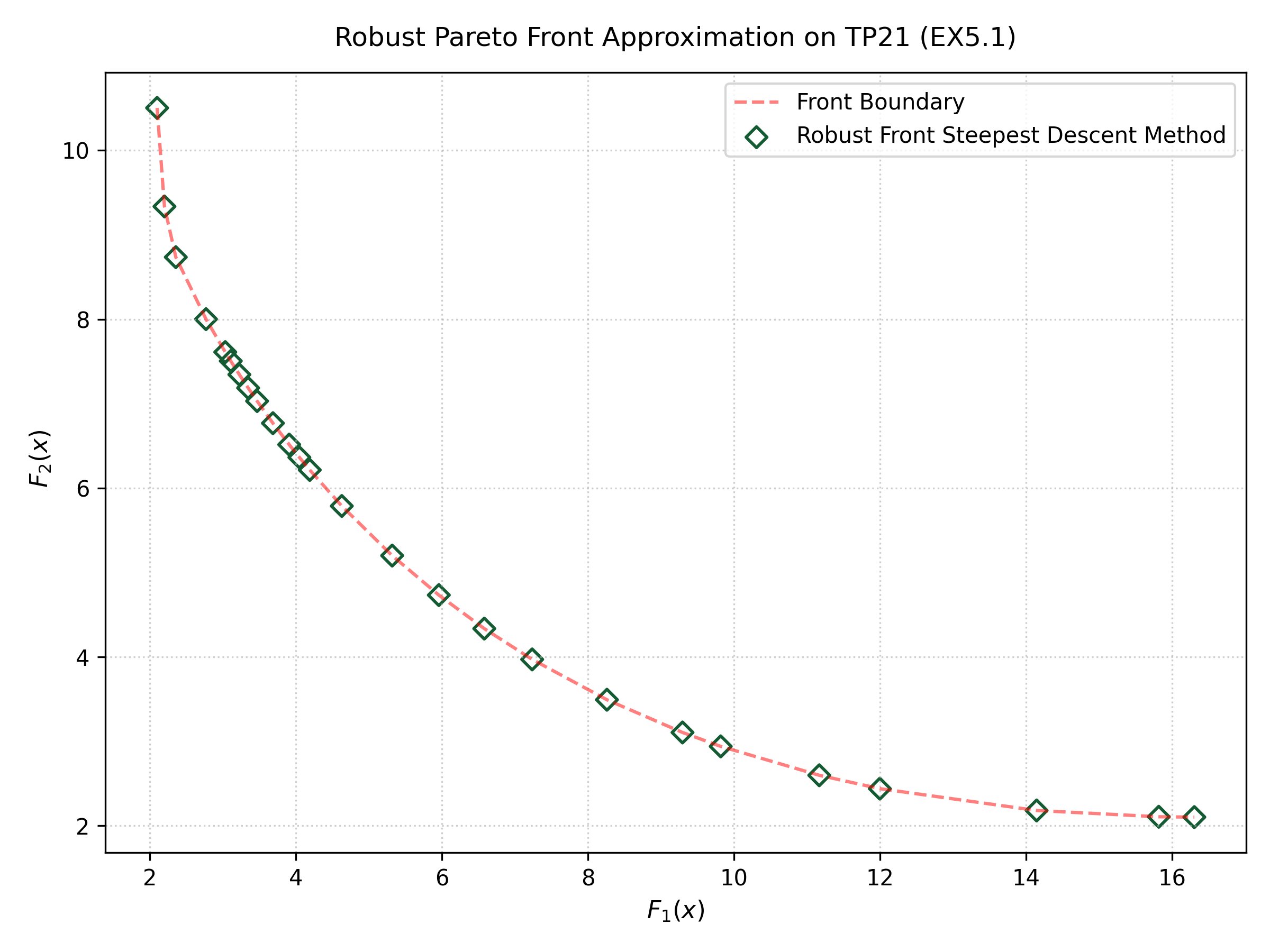}
		\caption{TP21}
	\end{subfigure}\hfill
	\begin{subfigure}[t]{0.19\textwidth}
		\centering
		\includegraphics[width=\linewidth]{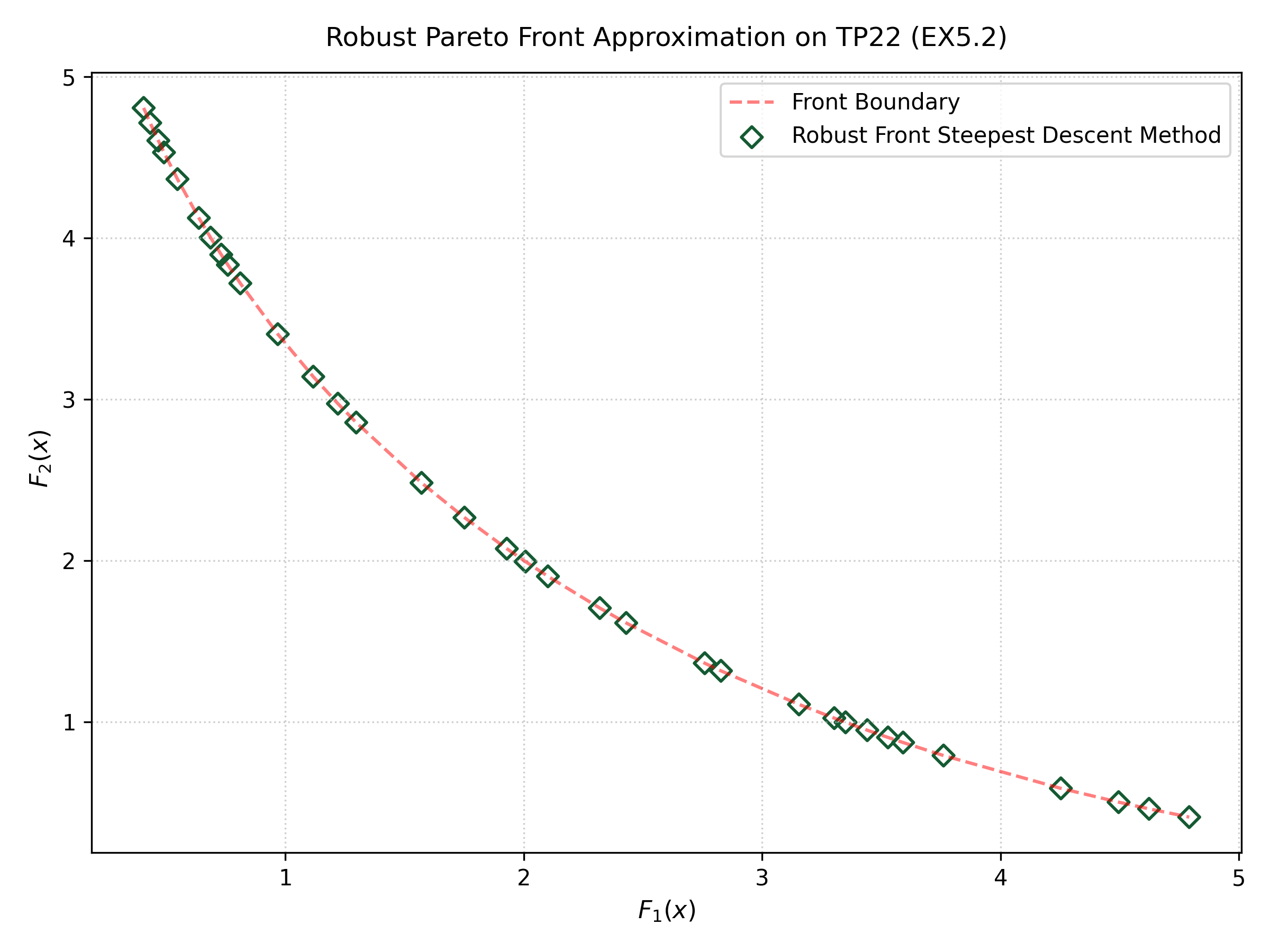}
		\caption{TP22}
	\end{subfigure}\hfill
	\begin{subfigure}[t]{0.19\textwidth}
		\centering
		\includegraphics[width=\linewidth]{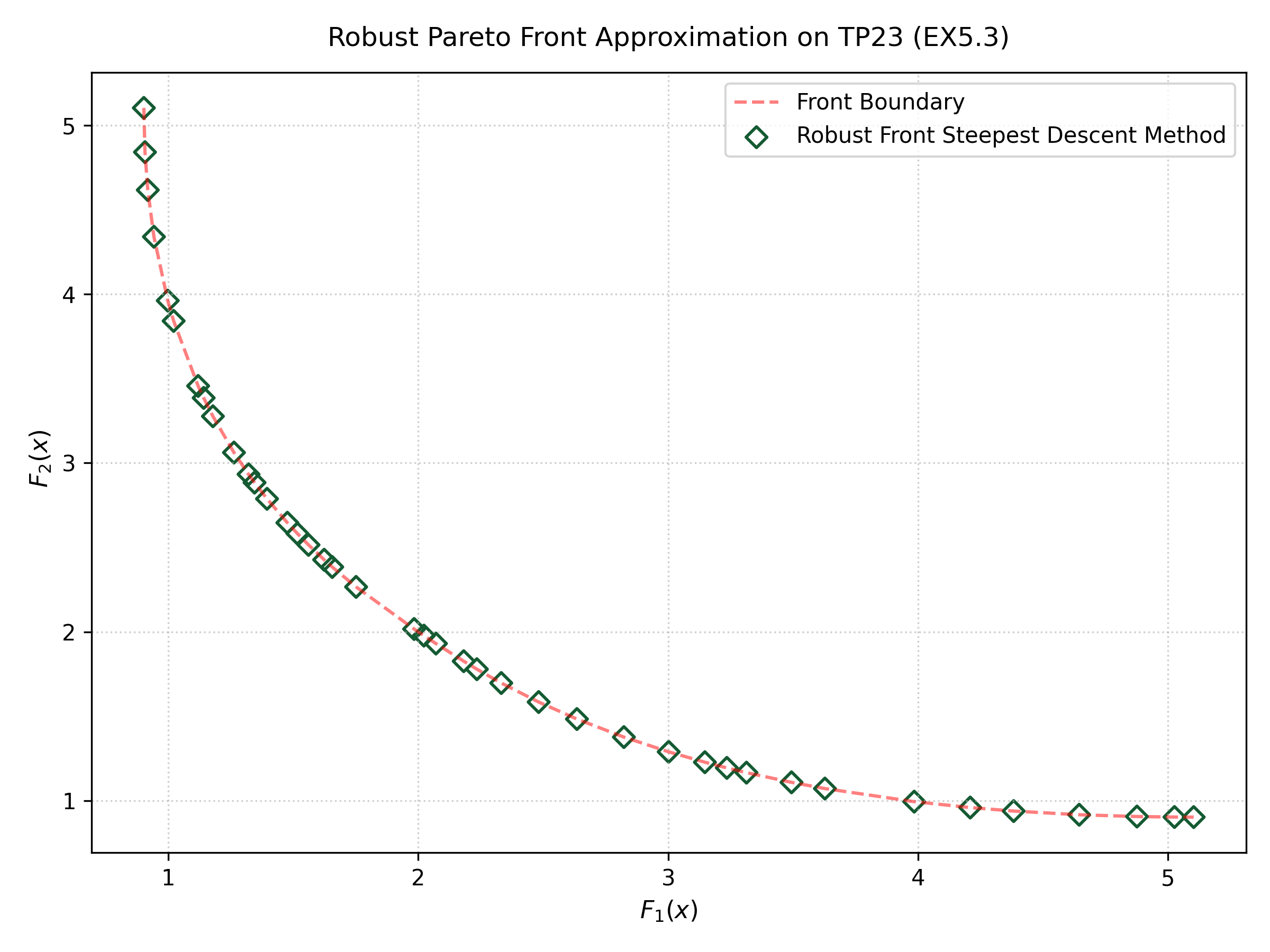}
		\caption{TP23}
	\end{subfigure}\hfill
	\begin{subfigure}[t]{0.19\textwidth}
		\centering
		\includegraphics[width=\linewidth]{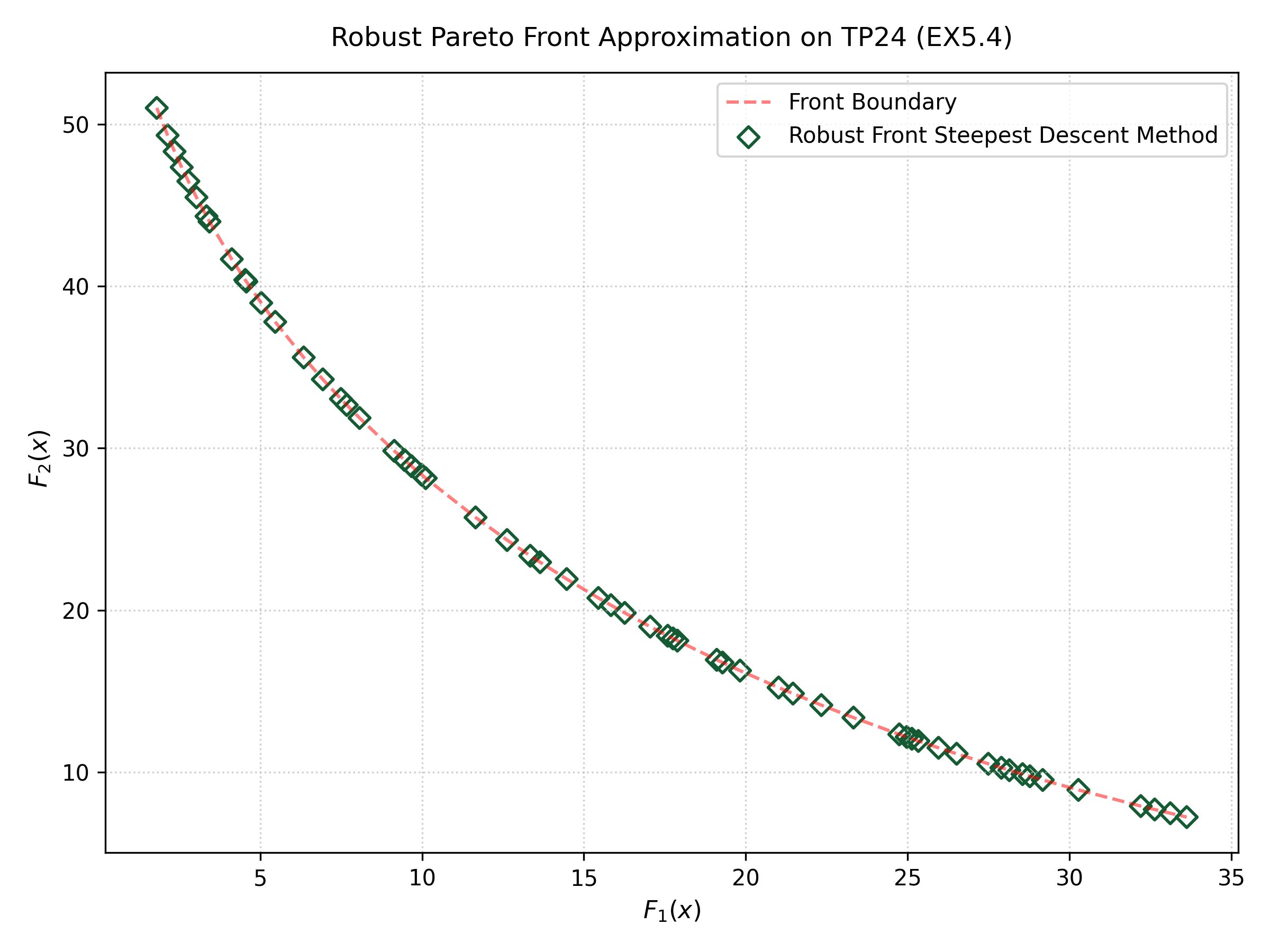}
		\caption{TP24}
	\end{subfigure}
	
	\vspace{0.8mm}
	
	\begin{subfigure}[t]{0.19\textwidth}
		\centering
		\includegraphics[width=\linewidth]{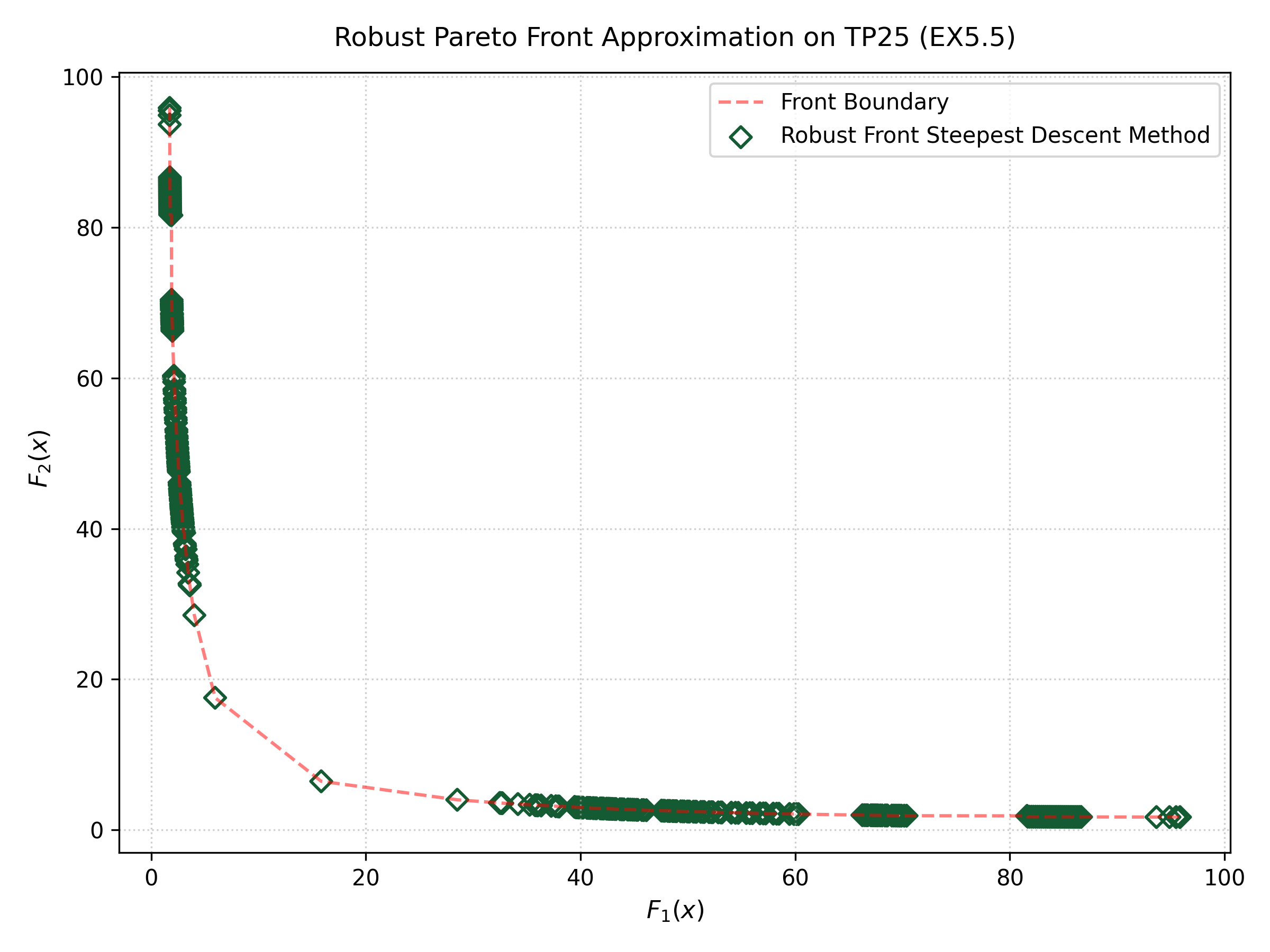}
		\caption{TP25}
	\end{subfigure}\hfill
	\begin{subfigure}[t]{0.19\textwidth}
		\centering
		\includegraphics[width=\linewidth]{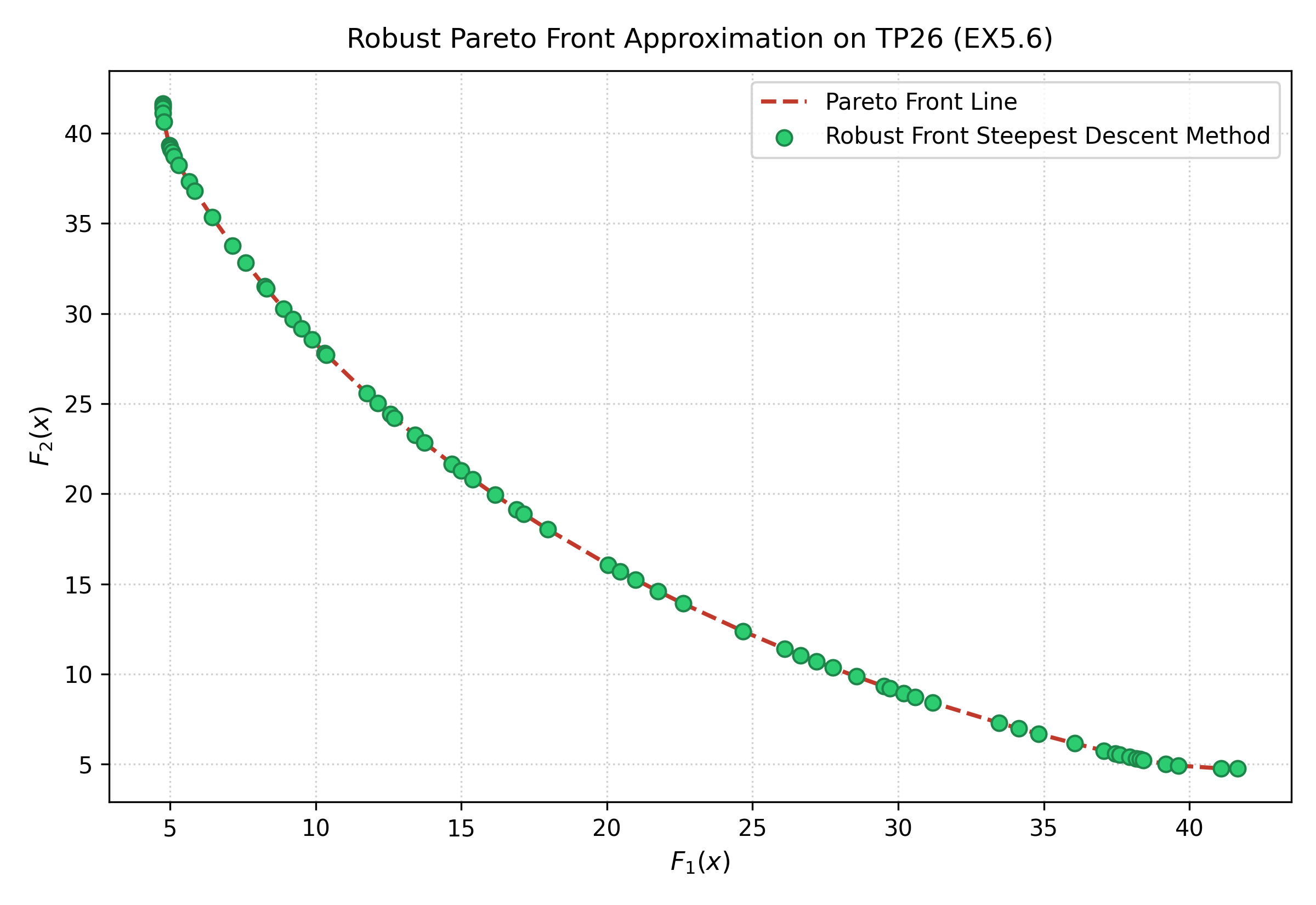}
		\caption{TP26}
	\end{subfigure}\hfill
	\begin{subfigure}[t]{0.19\textwidth}
		\centering
		\includegraphics[width=\linewidth]{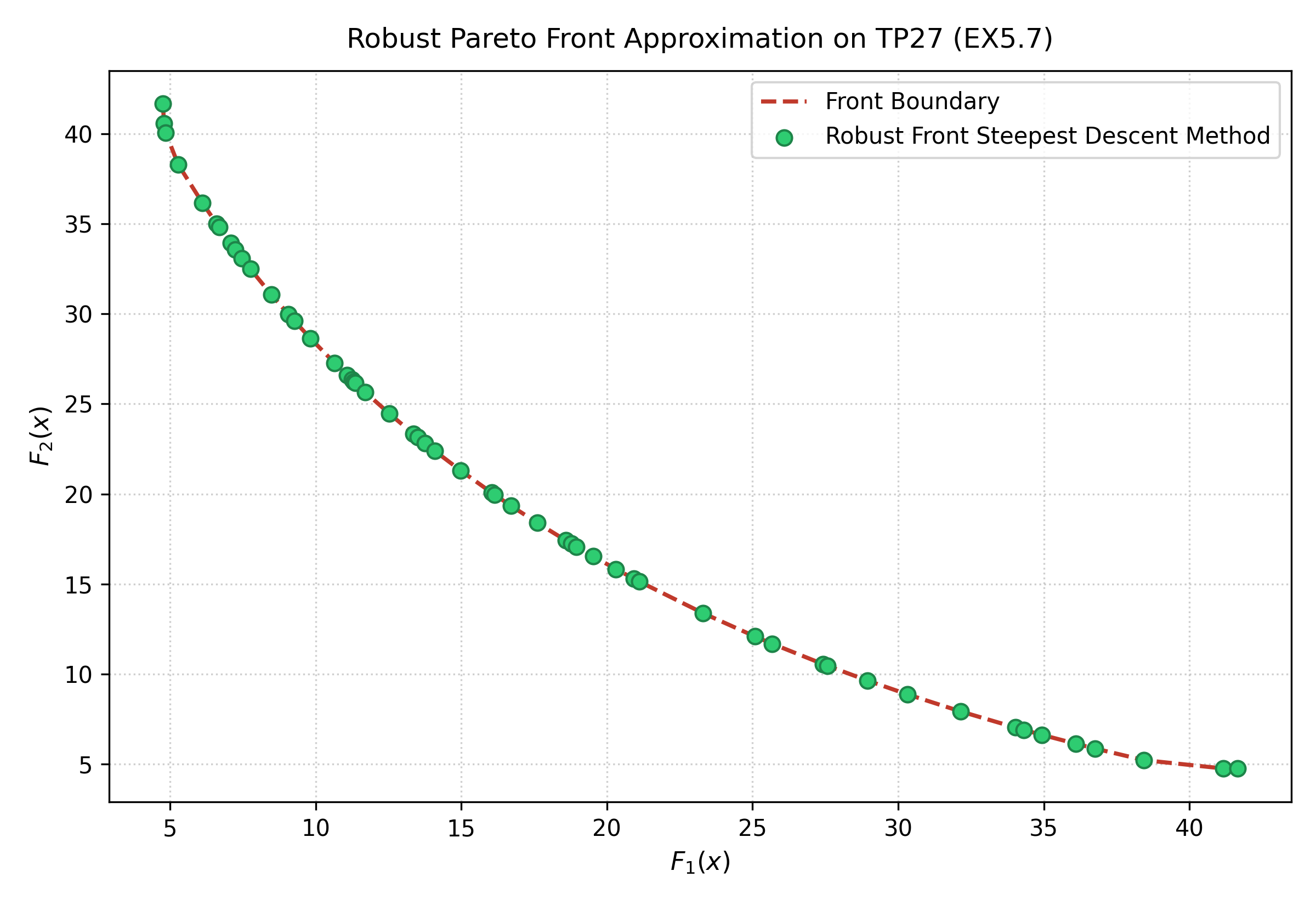}
		\caption{TP27}
	\end{subfigure}\hfill
	\begin{subfigure}[t]{0.19\textwidth}
		\centering
		\includegraphics[width=\linewidth]{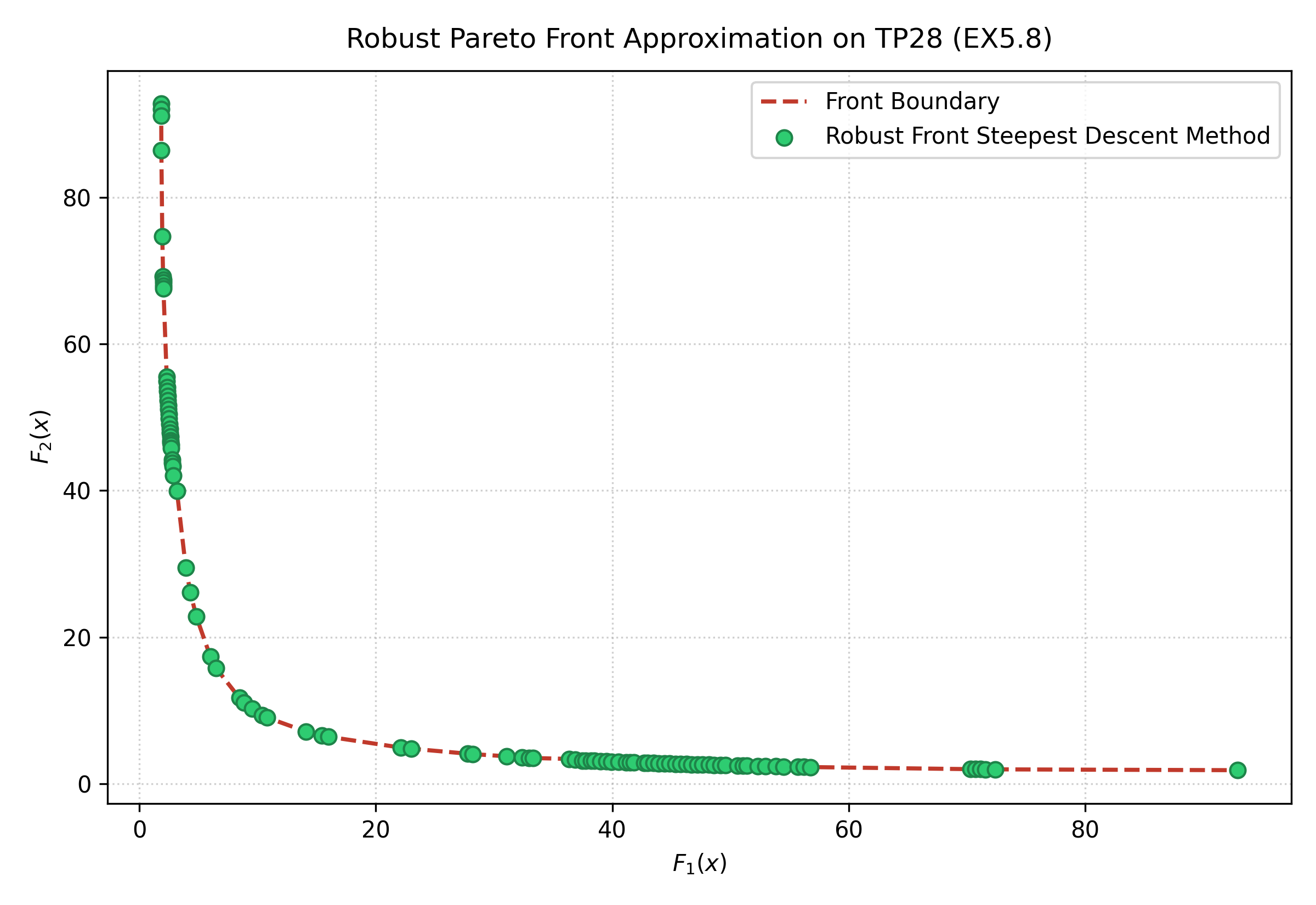}
		\caption{TP28}
	\end{subfigure}\hfill
	\begin{subfigure}[t]{0.19\textwidth}
		\centering
		\includegraphics[width=\linewidth]{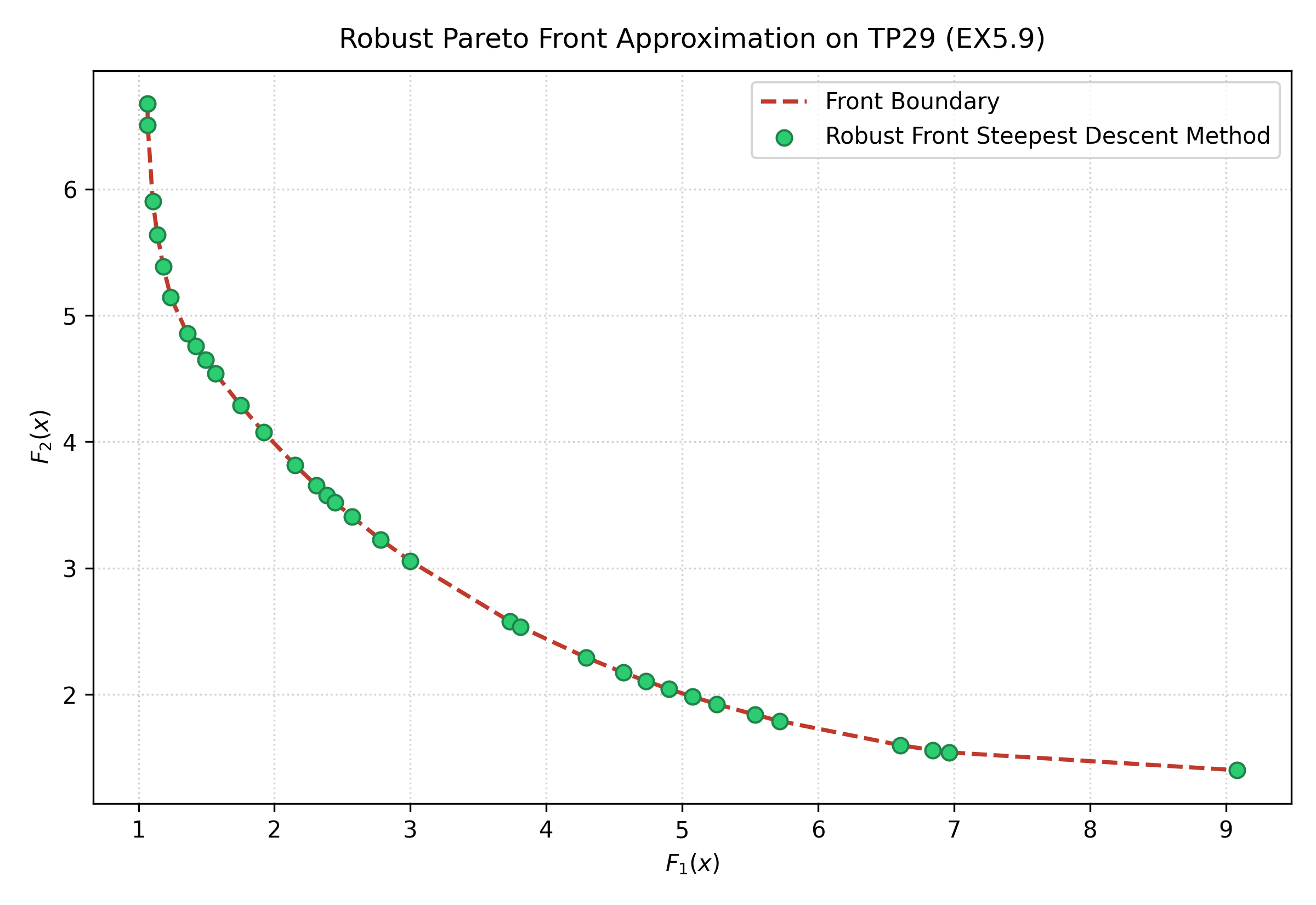}
		\caption{TP29}
	\end{subfigure}
	
	\vspace{0.8mm}
	
	\begin{subfigure}[t]{0.19\textwidth}
		\centering
		\includegraphics[width=\linewidth]{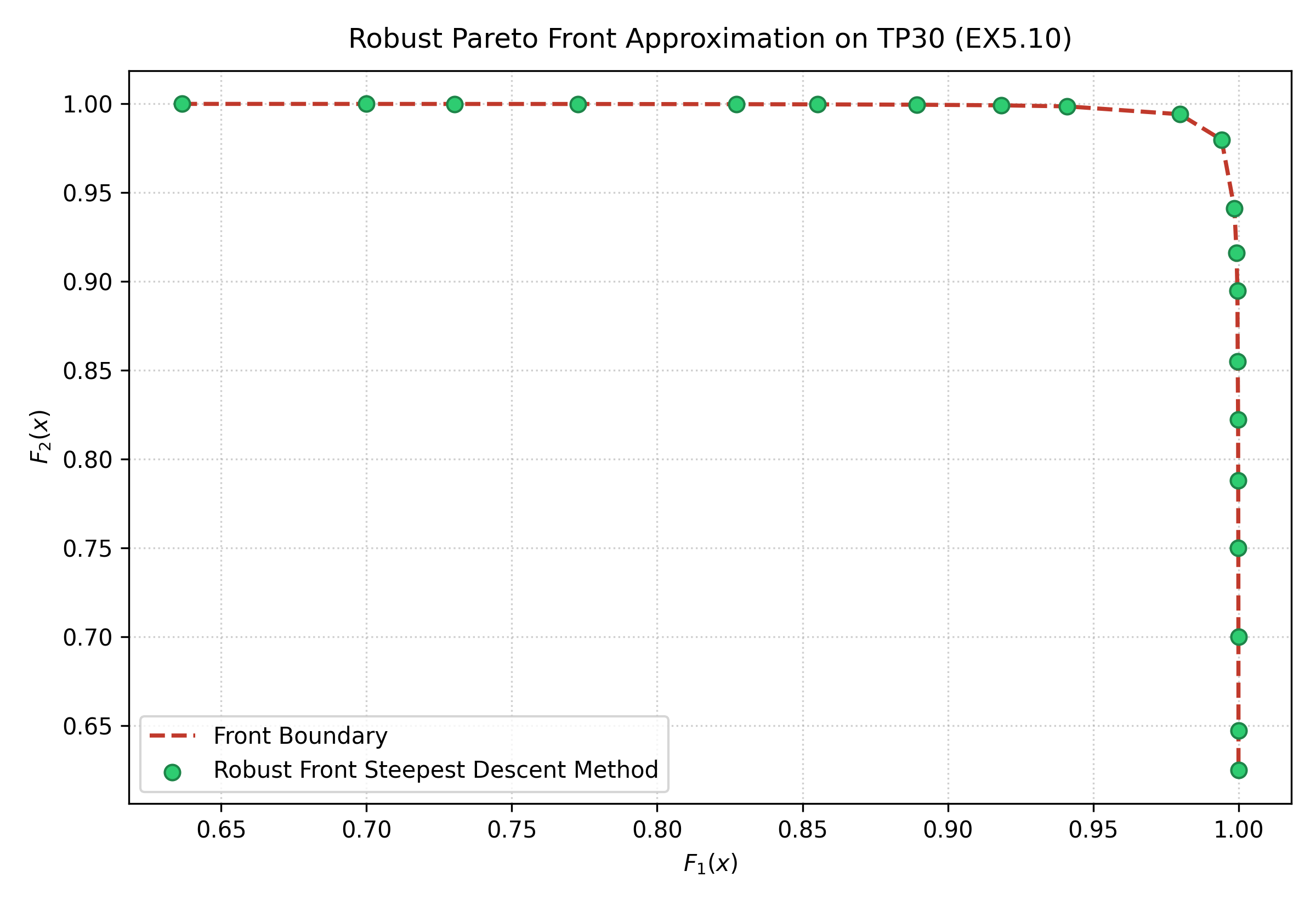}
		\caption{TP30}
	\end{subfigure}\hfill
	\begin{subfigure}[t]{0.19\textwidth}
		\centering
		\includegraphics[width=\linewidth]{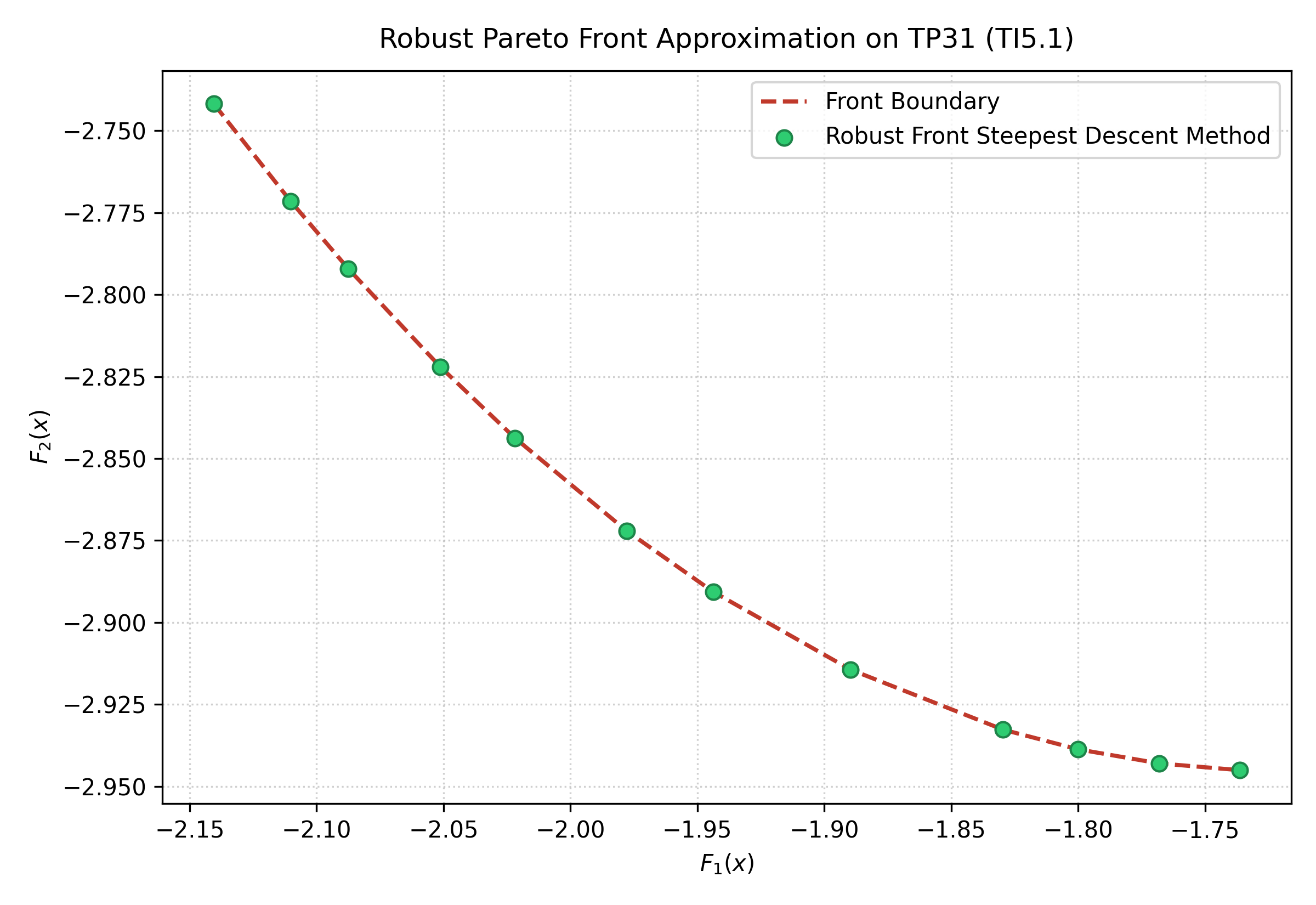}
		\caption{TP31}
	\end{subfigure}\hfill
	\begin{subfigure}[t]{0.19\textwidth}
		\centering
		\includegraphics[width=\linewidth]{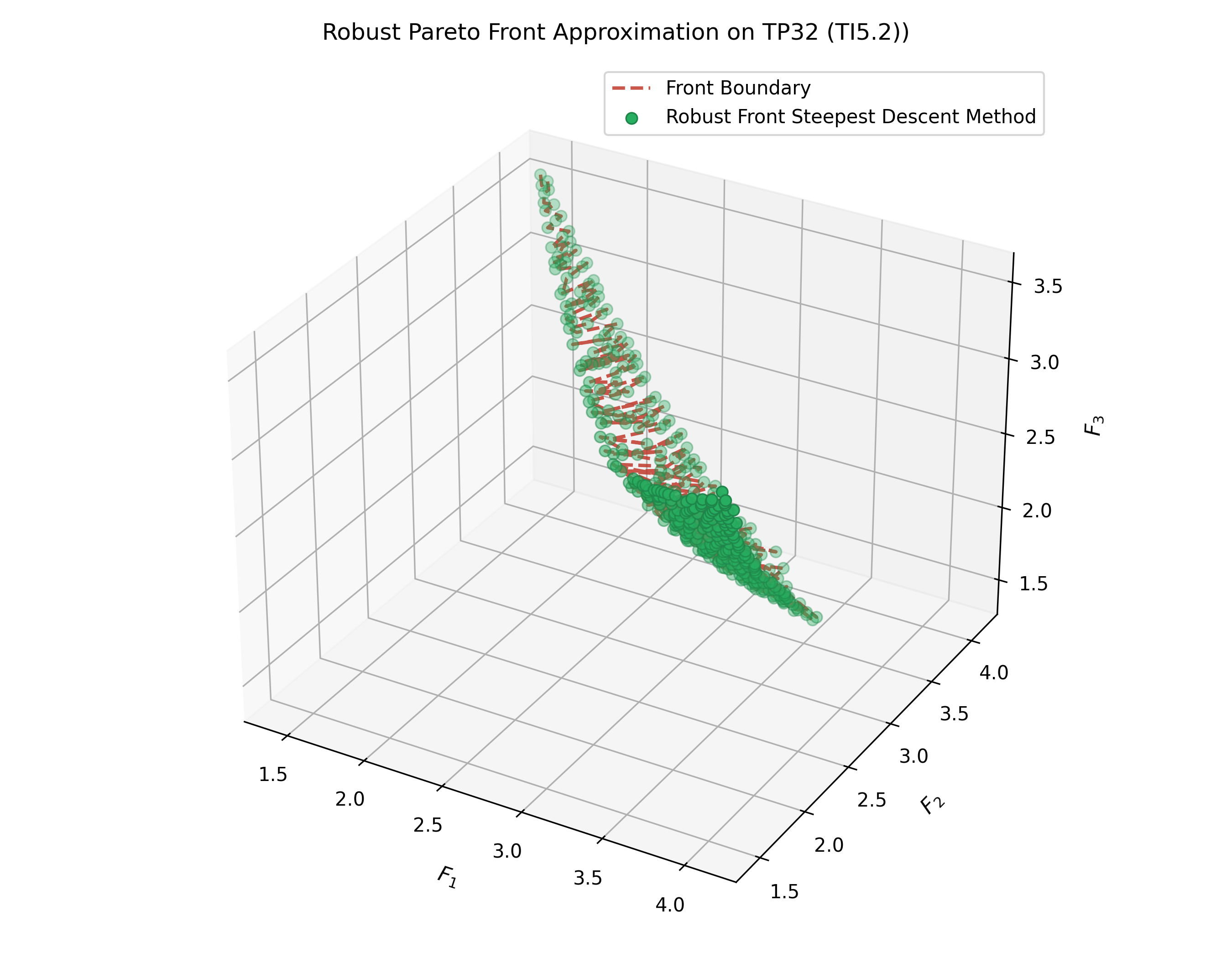}
		\caption{TP32}
	\end{subfigure}\hfill
	\begin{subfigure}[t]{0.19\textwidth}
		\centering
		\includegraphics[width=\linewidth]{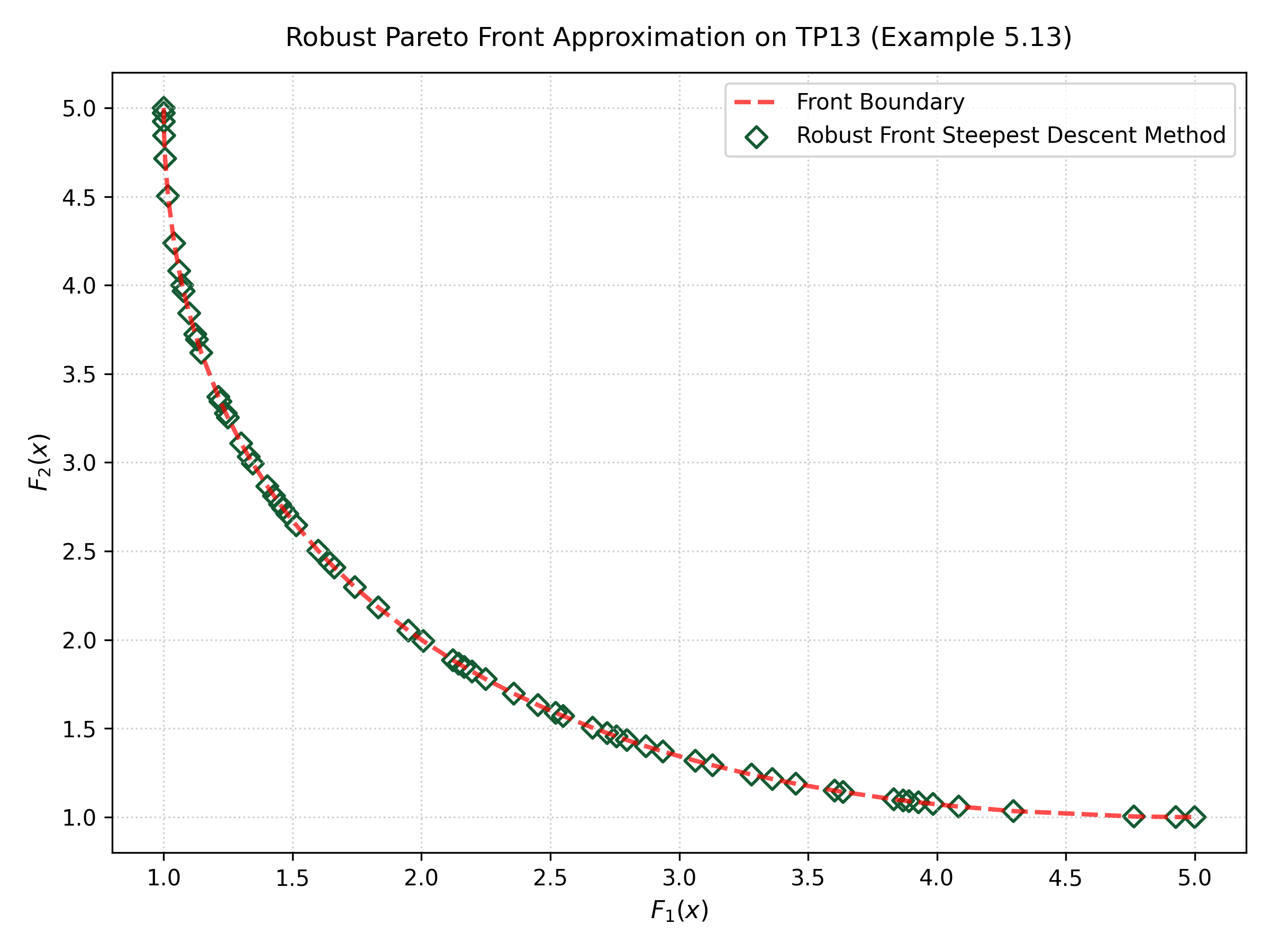}
		\caption{TP33}
	\end{subfigure}\hfill
	\begin{minipage}[t]{0.19\textwidth}\end{minipage}
	\caption{Approximated Pareto fronts obtained by RFSDEA for test problems TP1--TP33.}
	\label{fig:results_all}
\end{figure*}
\begin{remark}\label{rem:pareto-front-plots}
To keep the plots readable and avoid overlapping curves across problems TP1--TP33, Figure~\ref{fig:results_all} shows only the Pareto fronts obtained by \textup{RFSDEA}. The full numerical comparison between \textup{RFSDEA} and \textup{RFSDA} is given in Table~\ref{tab:three_solvers_results}.
\end{remark}

\subsection{Metric-Wise Comparative Performance Analysis}
\label{sec:metric_wise_discussion}
To examine how the proposed algorithms (Algorithms~\ref{algextra:rfsd-main} and~\ref{alg:rfsd-main}) perform compared to the baseline \textbf{SVSDM} (Bouza et al.~\cite{BouzaQuintanaTammer2021}), we summarize the numerical outcomes reported in Table~\ref{tab:three_solvers_results}. The benchmark suite consists of 38 test instances (covering TP1--TP37, with TP18 evaluated as two distinct cases, TP18a and TP18b) compiled from the literature:
TP1--TP19 are taken from Kumar et al.~\cite{KumarEtAlSteepest}, 
TP20 is introduced in this work, 
TP21--TP30 correspond to Examples~5.1--5.10 in Ghosh et al.~\cite{GhoshKishorZhaor2025}, 
TP31--TP33 represent Test Instances~5.1--5.3 from Bouza et al.~\cite{BouzaQuintanaTammer2021}, and 
TP34--TP37 are adapted from Examples~5.10--5.13 in Ehrgott et al.~\cite{EhrgottIdeSchoebel2014}.
A concise summary of these test problems (including dimensions, bounds, and convexity characteristics) is provided in Table~\ref{tab:all_test_problems}, while their complete mathematical formulations and data sets are deferred to \textbf{Appendix~A}.

Several problems from Ghosh et al.~\cite{GhoshKishorZhaor2025} and Bouza et al.~\cite{BouzaQuintanaTammer2021} were originally proposed as set-valued optimization tasks. Because set-valued relations under set orderings directly correspond to multiobjective problems under scenario uncertainty, we reformulate them into their equivalent objective-wise worst-case minimax robust forms. This provides a uniform testbed across all 38 instances.

Rather than discussing each test problem separately, we summarize the comparative behavior across five quality metrics ($|\mathrm{PF}|$, $\mathrm{HV}$, $\Delta$, $\Gamma$, and $\mathrm{Purity}$) alongside computational effort ($\mathrm{Evals}$ and runtime). Across the 38 test instances, the overall performance breakdown is as follows:
\begin{itemize}[leftmargin=*, noitemsep, topsep=2pt]
	\item \textbf{Front Cardinality ($|\mathrm{PF}|$):} The proposed methods generated more non-dominated solutions in \textbf{92.1\%} of the problems (\textbf{35/38}).
	\item \textbf{Hypervolume Coverage ($\mathrm{HV}$):} The proposed methods obtained a higher hypervolume in \textbf{89.5\%} of the problems (\textbf{34/38}), reflecting better convergence toward the true robust front.
	\item \textbf{Spread Uniformity ($\Delta$):} The proposed methods achieved wider front coverage and better extreme-point capture in \textbf{94.7\%} of the problems (\textbf{36/38}).
	\item \textbf{Spacing Cohesion ($\Gamma$):} The proposed methods produced more consistent gaps between neighboring solutions in \textbf{78.9\%} of the problems (\textbf{30/38}), reducing local clustering.
	\item \textbf{Pareto Purity ($\mathrm{Purity}$):} The proposed methods achieved higher mutual non-dominance in \textbf{97.4\%} of the problems (\textbf{37/38}).
\end{itemize}

{\small
	\setlength{\tabcolsep}{3pt}
	\begin{longtable}{@{}llrrrrrrr@{}}
	\caption{Performance comparison among the proposed RFSD methods and SVSDM.} \label{tab:three_solvers_results} \\
	\toprule
	\textbf{Problem} & \textbf{Method} & \textbf{$|\mathrm{PF}|$} & \textbf{HV} & \textbf{Delta ($\Delta$)} & \textbf{Gamma ($\Gamma$)} & \textbf{Purity} & \textbf{Evals} & \textbf{Time (s)} \\
	\midrule
	\endfirsthead
	\multicolumn{9}{c}%
	{{\bfseries Table \thetable\ continued from previous page}} \\
	\toprule
	\textbf{Problem} & \textbf{Method} & \textbf{$|\mathrm{PF}|$} & \textbf{HV} & \textbf{Delta ($\Delta$)} & \textbf{Gamma ($\Gamma$)} & \textbf{Purity} & \textbf{Evals} & \textbf{Time (s)} \\
	\midrule
	\endhead
	
	\midrule
	\multicolumn{9}{r}{{Continued on next page...}} \\
	\bottomrule
	\endfoot
	
	\bottomrule
	\endlastfoot
	
	\multirow{3}{*}{TP1} 
	& RFSDEA      & \textbf{97} & \textbf{162.242} & 0.7488 & \textbf{1.3751} & \textbf{0.9794} & 19750 & 7.33 \\
	& RFSDA        & 81 & 162.223 & \textbf{0.6569} & \textbf{1.3751} & 0.9753 & 15026 & 6.50 \\
	& SVSDM & 55 & 147.095 & 1.0655 & 6.1220 & 0.0545 & \textbf{11183} & \textbf{1.84} \\
	\midrule
	
	\multirow{3}{*}{TP2} 
	&RFSDEA      & \textbf{161} & \textbf{34.791} & 0.6394 & \textbf{0.1835} & \textbf{1.0000} & 60414 & 13.22 \\
	& RFSDA         & 79  & 34.721 & \textbf{0.3132} & \textbf{0.1835} & \textbf{1.0000} & 33382 & 6.74 \\
	& SVSDM & 34  & 31.786 & 0.9755 & 3.1907 & 0.9412 & \textbf{6556}  & \textbf{1.58} \\
	\midrule
	
	\multirow{3}{*}{TP3} 
	& RFSDEA       & \textbf{105} & \textbf{0.8306} & \textbf{0.2286} & \textbf{0.0151} & \textbf{1.0000} & 98161 & 19.82 \\
	& RFSDA         & 13  & 0.8117 & 0.2448 & 0.0824 & \textbf{1.0000} & 17520 & 4.41 \\
	& SVSDM & 54  & 0.7772 & 0.5153 & 0.0439 & 0.2037 & \textbf{15827} & \textbf{4.36} \\
	\midrule
	
	\multirow{3}{*}{TP4} 
	& RFSDEA       & \textbf{308} & \textbf{231388.543} & \textbf{0.7283} & 85.7786 & \textbf{0.7695} & 296980 & 2636.12 \\
	& RFSDA         & 158 & \textbf{231388.543} & 0.7549 & 84.4826 & 0.5570 & 103103 & 345.53 \\
	& SVSDM & 63  & 221913.484 & 0.9599 & \textbf{44.3891} & 0.0000 & \textbf{26140}  & \textbf{10.04} \\
	\midrule
	
	\multirow{3}{*}{TP5} 
	& RFSDEA       & \textbf{97} & \textbf{2441.971} & 0.7259 & \textbf{8.0131} & 0.5052 & 21153 & 10.40 \\
	& RFSDA         & 87 & 2441.761 & \textbf{0.6602} & \textbf{8.0131} & \textbf{0.5057} & 17770 & 9.42 \\
	& SVSDM & 36 & 2256.287 & 1.0202 & 52.0747 & 0.0278 & \textbf{17308} & \textbf{4.07} \\
	\midrule
	\multirow{3}{*}{TP6} 
	& RFSDEA       & \textbf{96}  & \textbf{11.983} & \textbf{0.5122} & \textbf{0.1503} & 0.4727 & 69137 & 17.78 \\
	& RFSDA         & 88  & 11.909 & .5637 & 0.2624 & \textbf{0.5909} & 35430 & 12.44 \\
	& SVSDM &64  & 10.969 & 0.6052 & 0.2604 & 0.2328 & \textbf{7021}  & \textbf{3.79} \\
	\midrule
	
	\multirow{3}{*}{TP7} 
	& RFSDEA       & \textbf{541} & \textbf{437815.363} & 1.2279 & 692.4659 & \textbf{0.8632} & 642594 & 2749.53 \\
	& RFSDA         & 327 & 437286.142 & \textbf{1.0532} & 692.4659 & 0.7829 & 274638 & 865.62 \\
	& SVSDM & 54  & 419914.206 & 1.2919 & \textbf{659.2073} & 0.1852 & \textbf{13507}  & \textbf{6.36} \\
	\midrule
	
	\multirow{3}{*}{TP8} 
	& RFSDEA       & \textbf{77}  & \textbf{5.170} & \textbf{0.5143} & \textbf{0.2727} & \textbf{1.0000}  & 38003 & 4.31 \\
	& RFSDA         & 8  & 4.945 & \textbf{0.5143} & 0.4735 & 0.5500 & 20073 & 3.41 \\
	& SVSDM & 8 & 4.545 & 0.8360 & 0.4835 & .4000 & \textbf{3636}  & \textbf{2.00} \\
	\midrule
	
	\multirow{3}{*}{TP9} 
	& RFSDEA       & \textbf{143} & \textbf{18.598} & 0.6450 & \textbf{0.2456} & \textbf{0.4965} & 71871 & 17.17 \\
	& RFSDA         & 91  & 18.587 & \textbf{0.4232} & 0.2460 & 0.4396 & 40143 & 11.67 \\
	& SVSDM & 36  & 18.419 & 0.6532 & 0.4708 & 0.2222 & \textbf{9621}  & \textbf{1.48} \\
	\midrule
	
	\multirow{3}{*}{TP10} 
	& RFSDEA       & \textbf{204} & \textbf{101.332} & 0.6490 & \textbf{0.7706} & \textbf{0.3578} & 232098 & 32.39 \\
	& RFSDA         & 170 & 101.313 & \textbf{0.5612} & \textbf{0.7706} & 0.3353 & 105904 & 23.48 \\
	& SVSDM & 150 & 101.162 & 0.6596 & \textbf{0.7706} & 0.1533 & \textbf{9304}   & \textbf{1.83} \\
	\midrule
	
	\multirow{3}{*}{TP11} 
	& RFSDEA       & \textbf{332} & \textbf{18.499} & \textbf{0.3863} & \textbf{0.1815} & \textbf{0.5155} & 147659 & 34.94 \\
	& RFSDA         & 220 & 18.491 & 0.6246 & \textbf{0.1815} & 0.2955 & 52375  & 19.77 \\
	& SVSDM & 116 & 18.044 & 0.8111 & 0.2753 & 0.0060 & \textbf{3738}   & \textbf{1.95} \\
	\midrule
	
	\multirow{3}{*}{TP12} 
	& RFSDEA       & \textbf{153} & \textbf{212.077} & 0.7453 & \textbf{2.1235} & \textbf{0.8017} & 34077 & 15.99 \\
	& RFSDA         & 121 & 210.693 & \textbf{0.7078} & \textbf{2.1235} & 0.7982 & 26405 & 14.36 \\
	& SVSDM &  114& 210.697 & 1.1947 & 6.6339 & 0.6209 & \textbf{22151} & \textbf{5.79} \\
	\midrule
	
	\multirow{3}{*}{TP13} 
	& RFSDEA       & \textbf{116}  & \textbf{10.983} & \textbf{0.4122} & \textbf{0.1503} & 0.2727 & 71337 & 17.78 \\
	& RFSDA         & 88  & 10.979 & .5637 & 0.2624 & \textbf{0.2969} & 35430 & 12.44 \\
	& SVSDM &64  & 10.969 & 0.6852 & 0.2624 & 0.2328 & \textbf{7321}  & \textbf{3.79} \\
	\midrule
	
	\multirow{3}{*}{TP14} 
	& RFSDEA       & \textbf{141}  & \textbf{11.655}& \textbf{0.5769} & \textbf{0.1156} & \textbf{0.5674}  & 70585 & 18.40 \\
	& RFSDA         & 85  & 11.633 & 0.6265 & 0.3870 & 0.4630 & 32106 & 11.00 \\
	& SVSDM & 54 & 11.627 & 0.8031 & 0.3870 & 0.4588 & \textbf{11113} & \textbf{4.74} \\
	\midrule
	
	\multirow{3}{*}{TP15} 
	& RFSDEA       & \textbf{117} & \textbf{11.879} & \textbf{0.5922} & \textbf{0.1543} & \textbf{0.4643} & 54447 & 15.84 \\
	& RFSDA         & 84  & 11.866 &0.6928 &  0.2887 & 0.3962 & 27024 & 12.51 \\
	& SVSDM & 53 & 11.863 & 0.7917 & 0.5501 & 0.4103 & \textbf{11378} & \textbf{5.17} \\
	\midrule
	
	\multirow{3}{*}{TP16} 
	& RFSDEA       &\textbf{121}&\textbf{11.968}  & \textbf{0.5497} & 0.2842 & \textbf{0.4423} & 75076 & 22.08 \\
	& RFSDA         & 104  &11.947 & 0.7857 & 0.2842 & 0.4032 & 33768 & 13.12 \\
	& SVSDM &  62  &  11.943 & 0.8728 & \textbf{0.1847} & 0.3884 & \textbf{11571} & \textbf{4.88} \\
	\midrule
	
	\multirow{3}{*}{TP17} 
	& RFSDEA       & \textbf{103} & \textbf{11.561} & 0.8763 & \textbf{0.5128} & \textbf{0.6505} & 67314 & 18.32 \\
	& RFSDA         & 62  & 11.560 & \textbf{0.6261} & \textbf{0.5128} & 0.5161 & 31555 & 10.68 \\
	& SVSDM & 57  & 11.556 & 0.8159 & 0.6848 & 0.3333 & \textbf{6602}  & \textbf{4.15} \\
	\midrule
	
	\multirow{3}{*}{TP18a} 
	& RFSDEA       & \textbf{81} & 11.368 & 0.8350 & 0.3975 & \textbf{0.5679} & 58632 & 15.30 \\
	& RFSDA         & 55  & 11.367 & 0.5834 & 0.3975 & 0.4182 & 29885 & 10.96 \\
	& SVSDM & 78  & \textbf{11.372} & \textbf{0.5712} & \textbf{0.1786} & 0.2821 & \textbf{7561}  & \textbf{3.76} \\
	\midrule
	
	\multirow{3}{*}{TP18b} 
	& RFSDEA       & \textbf{110} & 11.246 & 0.7449 & 0.3218 & \textbf{0.5000} & 74485 & 23.12 \\
	& RFSDA         & 70  & 11.243 & \textbf{0.5255} & 0.3218 & 0.4000 & 34900 & 12.96 \\
	& SVSDM & 88  & \textbf{11.262} & 0.6056 & \textbf{0.1631} & 0.3636 & \textbf{6987}  & \textbf{3.74} \\
	\midrule
	
	\multirow{3}{*}{TP19} 
	& RFSDEA       & \textbf{118} & 11.732 & 0.8676 & 0.4897 & \textbf{0.6949} & 96030 & 23.78 \\
	& RFSDA         & 65  & 11.730 & \textbf{0.6080} & 0.4897 & 0.4769 & 37706 & 12.19 \\
	& SVSDM & 96  & \textbf{11.743} & 0.6548 & \textbf{0.2318} & 0.3438 & \textbf{10914} & \textbf{6.52} \\
	\midrule
	
	\multirow{3}{*}{TP20} 
	& RFSDEA       & \textbf{184} & 11.964 & 0.7532 & \textbf{0.1619} & \textbf{0.7826} & 119200 & 42.29 \\
	& RFSDA         & 87  & 11.964 & \textbf{0.4611} & \textbf{0.1619} & 0.5747 & 42489  & 19.03 \\
	& SVSDM & 98  & \textbf{11.984} & 0.7248 & 0.3503 & 0.3367 & \textbf{12564}  & \textbf{11.89} \\
	\midrule
	
	
	\multirow{3}{*}{TP21 (Ex 5.1)} 
	& RFSDEA       & \textbf{174}  & \textbf{3.034} & 0.6116 & \textbf{0.0424}&  \textbf{1.0000}& 32019 & 37.69 \\
	& RFSDA         & 20  & 3.012 & \textbf{0.5777} &  0.2682  & 0.2000 & 16707 & \textbf{32.75} \\
	& SVSDM & 16 & 3.005 & 0.7527 & 0.2863 & 0.1250 & \textbf{8707}  & 48.88 \\
	\midrule
	
	\multirow{3}{*}{TP22 (Ex 5.2)} 
	& RFSDEA       & \textbf{15}2  & \textbf{1.023} & \textbf{0.3524}  & \textbf{0.0010} & \textbf{1.0000} & 29424 & 23.22 \\
	& RFSDA         & 11  & 1.012 & 0.6667 & 0.0157 & \textbf{1.0000} & 15664 & \textbf{17.39} \\
	& SVSDM & 2 & \textbf{1.023} & 1.0000 & 0.0021 & \textbf{1.0000} & \textbf{4631}  & 31.13 \\
	\midrule
	
	\multirow{3}{*}{TP23 (Ex 5.3)} 
	& RFSDEA       & \textbf{69} & \textbf{1.970} & 0.7289 & 0.6107 & \textbf{1.0000} & 100694 & 99.55 \\
	& RFSDA         & 29 & 1.964 & \textbf{0.7097} & 0.6107 & \textbf{1.0000} & 31851  & 46.17 \\
	& SVSDM & 12 & 1.821 & 0.8248 & \textbf{0.5502} & 0.0000 & \textbf{9500}   & \textbf{18.16} \\
	\midrule
	
	\multirow{3}{*}{TP24 (Ex 5.4)} 
	& RFSDEA       & 1 & 1.000 & 1.0000 & 0.0000 & 1.0000 & 31501 & 18.48 \\
	& RFSDA         & 1 & 1.000 & 1.0000 & 0.0000 & 1.0000 & 16501 & 19.00 \\
	& SVSDM & 1 & 1.000 & 1.0000 & 0.0000 & 1.0000 & \textbf{2000}  & \textbf{15.95} \\
	\midrule
	
	\multirow{3}{*}{TP25 (Ex 5.5)} 
	& RFSDEA       &  \textbf{103} & \textbf{0.553} & \textbf{0.0139} & 0.0181 & 0.9804 & 7599 & 28.19 \\
	& RFSDA         & 51  & 0.552 & 0.2060 & 0.0282 & 0.9565 & 5105 & \textbf{25.53} \\
	& SVSDM & 23  & 0.552 & 0.5501 & 0.2991 & \textbf{1.0000} & \textbf{2110} & 1049.59 \\
	\midrule
	
	\multirow{3}{*}{TP26 (Ex 5.6)} 
	& RFSDEA       & \textbf{128} & \textbf{1.580} & 0.1286 & \textbf{0.0231} & \textbf{1.0000} & 161160 & 91.29 \\
	& RFSDA         & 47  & 1.561 & \textbf{0.0741} & 0.0374 & \textbf{1.0000} & 41785  & 40.18 \\
	& SVSDM & 78  & 1.568 & 0.8259 & 0.0908 & 0.9744 & \textbf{7463}   & \textbf{16.70} \\
	\midrule
	
	\multirow{3}{*}{TP27 (Ex 5.7)} 
	& RFSDEA       & 311 & \textbf{270.992} & 0.5465 & \textbf{0.5187} & \textbf{1.0000} & 288343 & 359.74 \\
	& RFSDA         & 193 & 270.754 & \textbf{0.3787} & 0.5922 & \textbf{1.0000} & 104399 & 220.87 \\
	& SVSDM & \textbf{343} & 269.844 & 1.1179 & 0.6797 & 0.9942 & \textbf{10892}  & \textbf{26.45} \\
	\midrule
	
	\multirow{3}{*}{TP28 (Ex 5.8))} 
	& RFSDEA       &  \textbf{95} & \textbf{179.00} & \textbf{0.5276} & \textbf{2.5188} & 0.8919 & 4363 & 27.60 \\
	& RFSDA         &37 & 111.22 &0.6182 & 2.5783 & \textbf{0.8966} & \textbf{4010} & 25.80 \\
	& SVSDM & 29 & 110.01 & 0.8644 & 3.7158 & 0.6211 & 9001 & \textbf{25.11} \\
	\midrule
	
	\multirow{3}{*}{TP29 (Ex 5.9)} 
	& RFSDEA       & 36 & \textbf{0.799} & \textbf{0.1655} & \textbf{0.0268} & \textbf{1.0000} & 18801 & 14.34 \\
	& RFSDA         & 17 & 0.797 & 0.1764 & 0.0514 & \textbf{1.0000} & 11973 & 10.60 \\
	& SVSDM & \textbf{46} & 0.793 & 0.8946 & 0.1260 & 0.9783 & \textbf{5530}  & \textbf{7.43} \\
	\midrule
	
	\multirow{3}{*}{TP30 (Ex 5.10)} 
	& RFSDEA       & \textbf{206}  & \textbf{45.234} & 0.6408 & \textbf{0.4490} & \textbf{0.5068} & 23115 & 43.95 \\
	& RFSDA         & 73  & 45.163 & \textbf{0.4907} & 0.4931 & 0.5000 & 17342 & 40.34 \\
	& SVSDM &52 & 44.704 & 1.2460 & 0.8398 & 0.4612 & \textbf{6764}  & \textbf{14.38} \\
	\midrule
	
	\multirow{3}{*}{TP31 (TI 5.1)} 
	& RFSDEA       & 1 & 1.000 & 1.0000 & 0.0000 & 1.0000 & 23530 & \textbf{8.77} \\
	& RFSDA         & 1 & 1.000 & 1.0000 & 0.0000 & 1.0000 & 13549 & 11.66 \\
	& SVSDM & 1 & 1.000 & 1.0000 & 0.0000 & 1.0000 & \textbf{10928} & 11.62 \\
	\midrule
	
	\multirow{3}{*}{TP32 (TI 5.2)} 
	& RFSDEA       & \textbf{68} & 60.66 & \textbf{0.7150} & \textbf{113.1371} & \textbf{1.0000} & 4602 & 51.75 \\
	& RFSDA         & 57 & 59.06& 0.7510 & \textbf{113.1371} & \textbf{1.0000} & 4192 & 60.89 \\
	& SVSDM & 47 &  56.06 & 0.8729 & 113.2179 & 0.0735 & \textbf{3611} & \textbf{45.05} \\
	\midrule
	
	\multirow{3}{*}{TP33 (TI 5.3)} 
	& RFSDEA       & \textbf{6} & \textbf{919.366} & \textbf{0.8329} & \textbf{12.4266} & \textbf{0.5000} & \textbf{2028} & \textbf{3.86} \\
	& RFSDA         & \textbf{6} & \textbf{919.366} & \textbf{0.8329} & \textbf{12.4266} & \textbf{0.5000} & \textbf{2028} & 3.87 \\
	& SVSDM & 3 & 869.229 & 0.9383 & 23.3735 & 0.0000 & 11672 & 39.84 \\
	\midrule
	
	\multirow{3}{*}{TP34 (Ex 5.10)} 
	& RFSDEA       & 152 & \textbf{15.204} & 0.4793 & \textbf{0.2355} & \textbf{0.8750} & 117373 & 31.58 \\
	& RFSDA         & 88  & 15.185 & \textbf{0.3175} & \textbf{0.2355} & \textbf{0.8750} & 47091  & 20.66 \\
	& SVSDM & \textbf{180} & 15.157 & 0.8665 & 0.3170 & 0.2889 & \textbf{35991}  & \textbf{13.22} \\
	\midrule
	
	\multirow{3}{*}{TP35 (Ex 5.11)} 
	& RFSDEA       & \textbf{125} & \textbf{8.131} & 0.5298 & \textbf{0.1522} & \textbf{0.9920} & 60626 & 28.47 \\
	& RFSDA         & 70  & 8.119 & \textbf{0.3241} & 0.1567 & 0.9857 & 30699 & 15.05 \\
	& SVSDM & 64  & 8.049 & 0.7698 & 0.4315 & 0.2344 & \textbf{17978} & \textbf{5.29} \\
	\midrule
	
	\multirow{3}{*}{TP36 (Ex 5.12)} 
	& RFSDEA       &  \textbf{347} & \textbf{27.051}& 0.3916 & \textbf{0.1194} & \textbf{1.0000} & 144929 & 42.14 \\
	& RFSDA         & 113 & 20.051 & \textbf{0.2469} & 0.1546 & \textbf{1.0000} & 58027  & 25.74 \\
	& SVSDM & &15.555 & 0.7536 & \textbf{0.1194} & \textbf{1.0000} & \textbf{1998}   & \textbf{5.84} \\
	\midrule
	
	\multirow{3}{*}{TP37 (Ex 5.13)} 
	& RFSDEA       &\textbf{297}  &  \textbf{17.555} & \textbf{0.1916} & \textbf{0.1194} & \textbf{1.0000} & 104929 & 34.97 \\
	& RFSDA         & 194 & 17.531 & 0.2862 & 0.156 & \textbf{1.0000} & 58027  & 28.03 \\
	& SVSDM & 178 & 17.4450 & 0.3536 & \textbf{0.1194} & \textbf{1.0000} & \textbf{1708}   & \textbf{6.53} \\	
\end{longtable}
}
\subsubsection{Front Cardinality and Manifold Resolution (\texorpdfstring{$|\mathrm{PF}|$}{PF})}
The size of the obtained Pareto set ($|\mathrm{PF}|$) reflects how effectively a solver reconstructs continuous, fragmented, or disconnected Pareto fronts without stalling prematurely.

\begin{figure*}[htbp]
	\centering
	\begin{subfigure}[b]{0.32\textwidth}
		\centering
		\includegraphics[width=\linewidth]{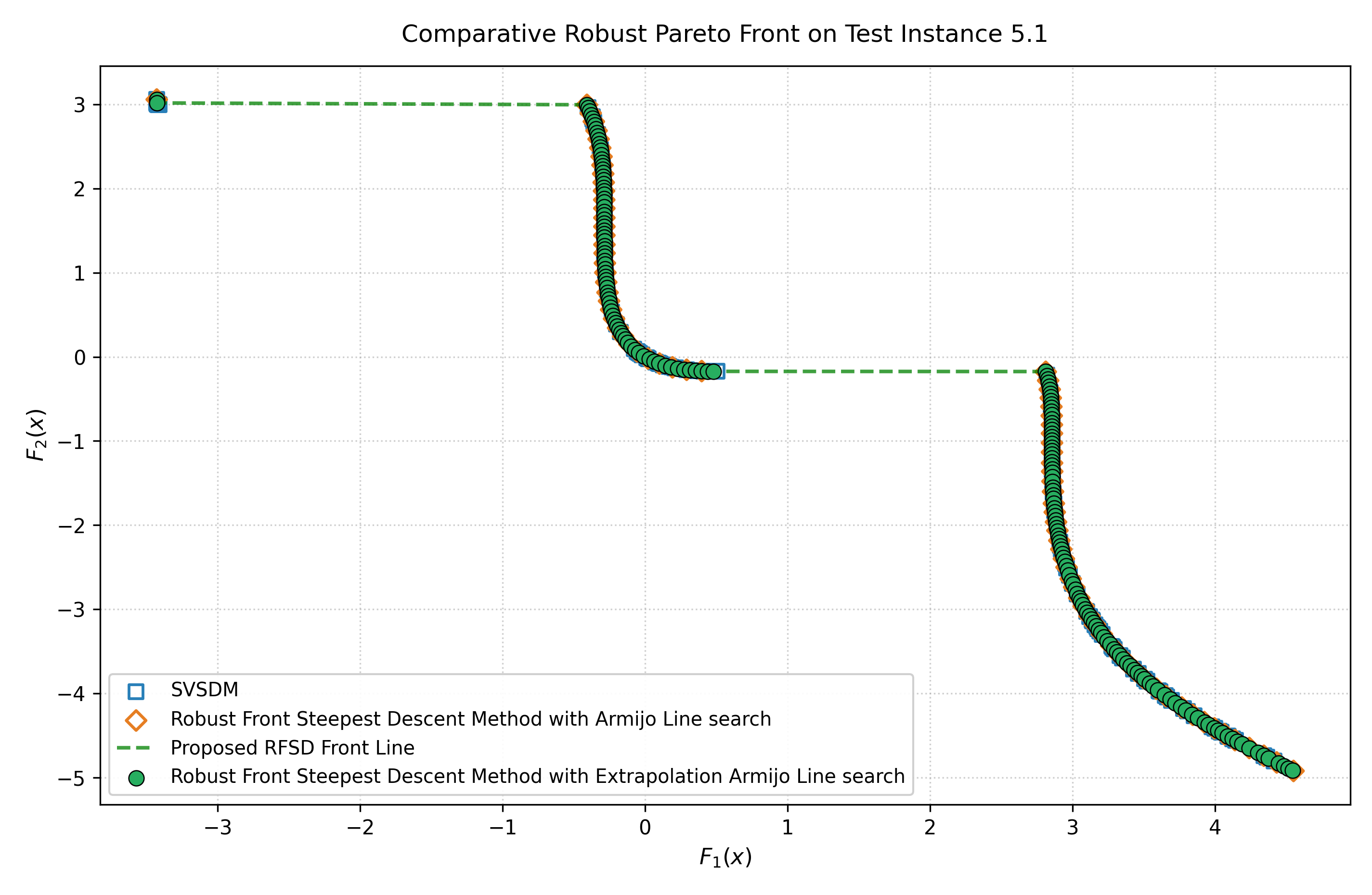}
		\caption{Test Instance~5.1}
		\label{fig:pfti51}
	\end{subfigure}
	\hfill
	\begin{subfigure}[b]{0.33\textwidth}
		\centering
		\includegraphics[width=\linewidth]{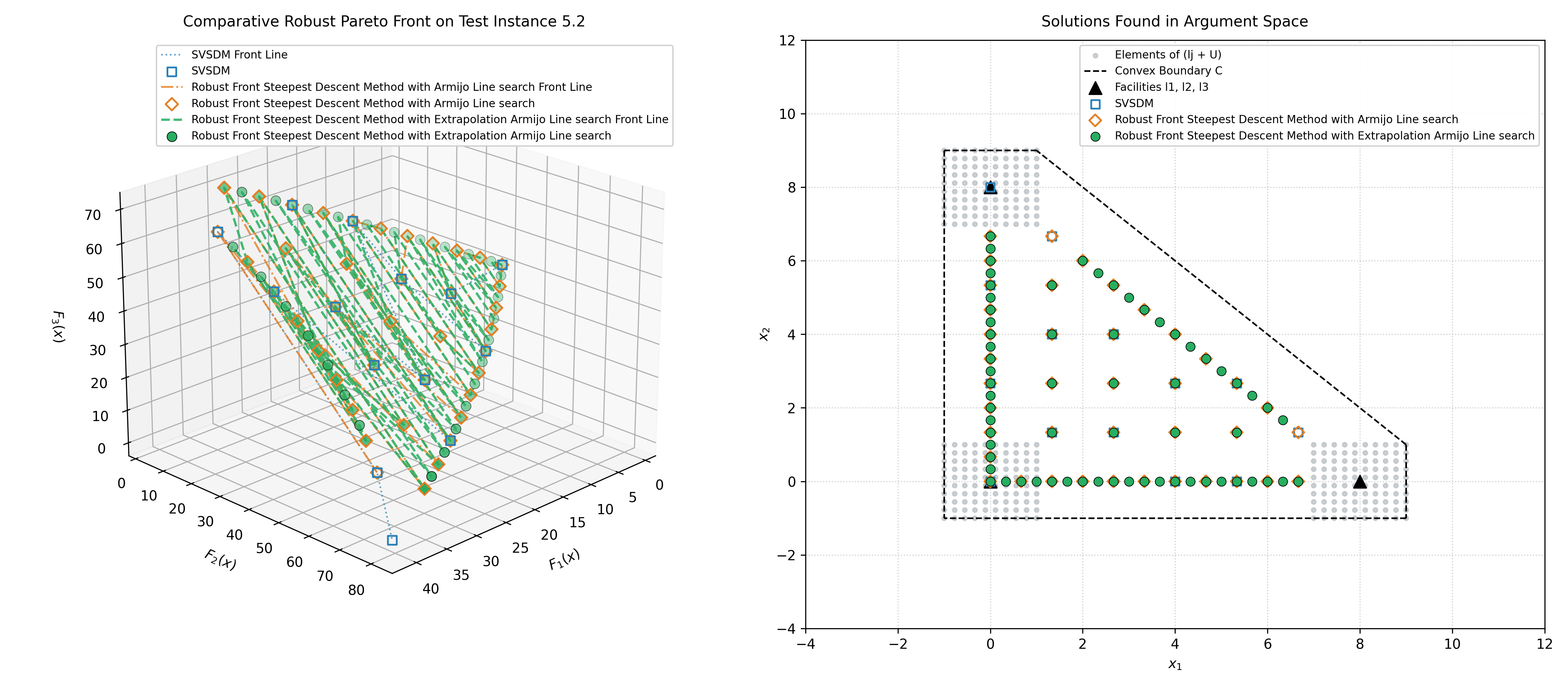}
		\caption{Test Instance~5.2}
		\label{fig:pfti52}
	\end{subfigure}
	\hfill
	\begin{subfigure}[b]{0.32\textwidth}
		\centering
		\includegraphics[width=\linewidth]{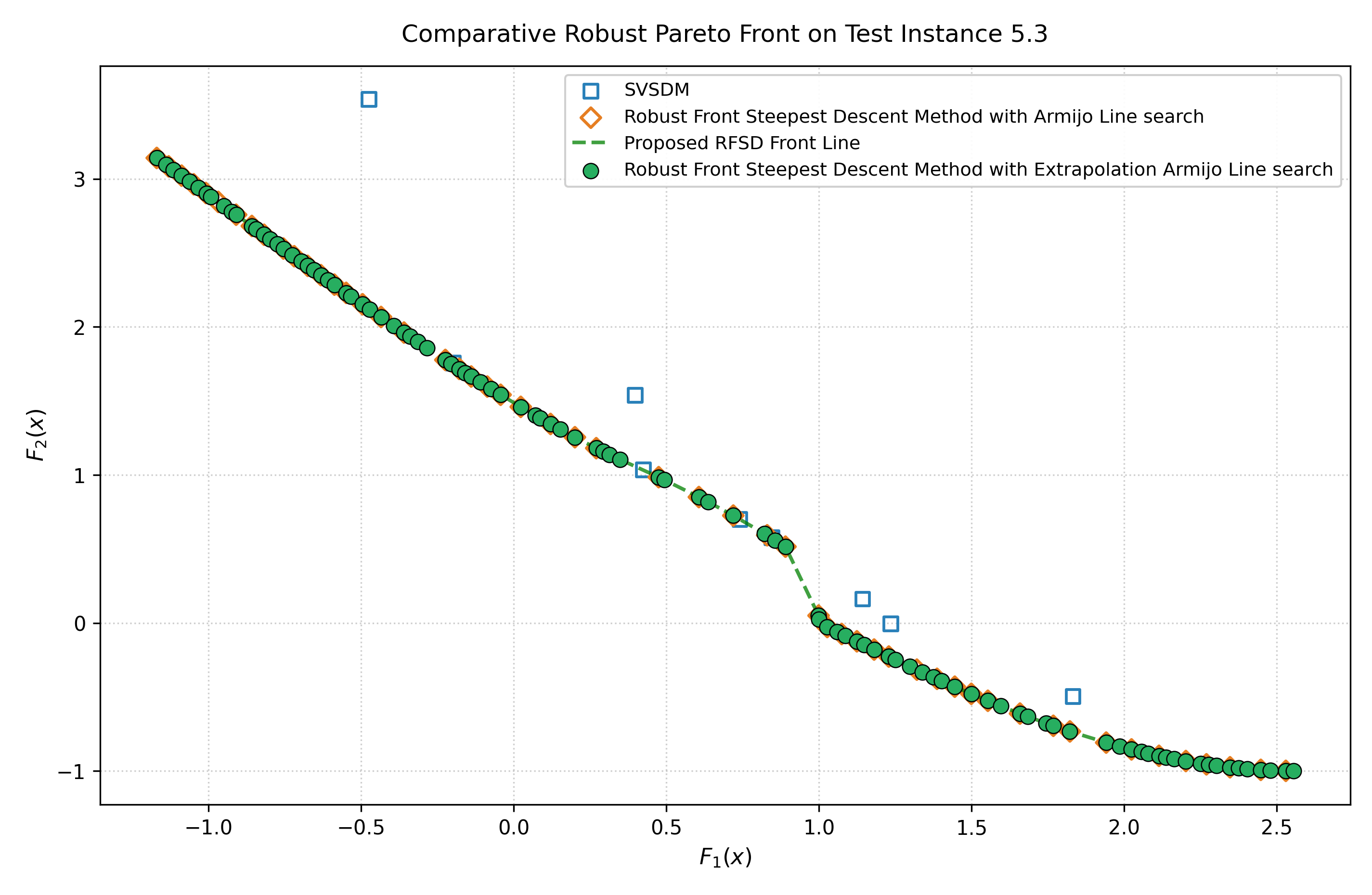}
		\caption{Test Instance~5.3}
		\label{fig:pfti53}
	\end{subfigure}
	\caption{Comparative robust Pareto front approximations on Test Instances~5.1, 5.2, and 5.3 obtained by SVSDM, RFSD with Armijo line search, and RFSD with extrapolation Armijo line search.}
	\label{fig:all_setvalued_benchmarks}
\end{figure*}

\begin{itemize}[leftmargin=*, wide=0pt]
	\item \textbf{Empirical Breakdown and Success Rate:}
	Algorithm~\ref{algextra:rfsd-main} consistently yielded the highest cardinality, outperforming the baseline methods in \textbf{92.1\%} of the test cases (35 out of 38 problems). By comparison, \textbf{SVSDM} obtained the largest point sets in only \textbf{13.2\%} of instances (5/38), which were largely confined to simpler convex geometries such as TP27 (Ex~5.7) and TP18a--TP19. For trivial singleton fronts (TP24 (Ex~5.4) and TP31 (TI~5.1)), all solvers naturally converged to a single representative point ($|\mathrm{PF}| = 1$).
	
	\item \textbf{High-Performing Instances:}
	The advantage of Algorithm~\ref{algextra:rfsd-main} becomes particularly evident on complex trade-off geometries with wide basins of attraction:
	\begin{itemize}[leftmargin=*, noitemsep]
		\item On \textbf{TP7}, Algorithm~\ref{algextra:rfsd-main} captures $|\mathrm{PF}| = 541$ points, substantially exceeding the $327$ generated by Algorithm~\ref{alg:rfsd-main} and the $54$ found by SVSDM (roughly a tenfold gain).
		\item On \textbf{TP4}, Algorithm~\ref{algextra:rfsd-main} recovers $308$ vectors, compared to $158$ for Algorithm~\ref{alg:rfsd-main} and $63$ for SVSDM.
		\item On \textbf{TP11}, Algorithm~\ref{algextra:rfsd-main} reaches $|\mathrm{PF}| = 332$ points (against $220$ and $116$).
		\item On \textbf{TP36 (Ex~5.12) and TP37 (Ex~5.13)}, Algorithm~\ref{algextra:rfsd-main} maintains dense representations of $347$ and $297$ points, respectively.
		\item Under severe uncertainty, as seen in \textbf{TP22 (Ex~5.2)}, SVSDM struggles to resolve the front ($|\mathrm{PF}| = 2$ and $14$), whereas Algorithm~\ref{algextra:rfsd-main} recovers $152$ and $27$ non-dominated vectors.
	\end{itemize}
	
	\item \textbf{Underlying Mechanics:}
	This performance gap is rooted in how each method traverses the search space. SVSDM follows isolated, multi-start trajectories; when directional descent conditions become overly conservative, these paths either coalesce into local attractors or terminate early. In contrast, Algorithm~\ref{algextra:rfsd-main} evaluates multiple coordinate subspaces and incorporates the adaptive forward extrapolation set $\mathcal{A}^*$. Once a certified robust descent direction is found, the algorithm steps along the descent ray to capture multiple non-dominated solutions within a single iteration epoch.
\end{itemize}
\textbf{Pareto Front Comparisons for Test Instances TI~5.1, TI~5.2, and TI~5.3:} 
To visually compare how the algorithms perform, Figures~\ref{fig:pfti51}, \ref{fig:pfti52}, and \ref{fig:pfti53} show the reconstructed robust Pareto fronts for Test Instances TP31 (TI~5.1), TP32 (TI~5.2), and TP33 (TI~5.3), respectively.

As shown in Figure~\ref{fig:pfti51} for Test Instance~5.1, the true robust Pareto front splits into disconnected curves because of the nonsmooth max-scenario formulation. The baseline SVSDM misses these separate segments, finding only a few scattered points in one small area. In contrast, both proposed RFSD variants trace the disconnected boundaries effectively. In particular, the extrapolation-based Armijo variant covers the separate branches densely without stalling in the gaps between them.

For the tri-objective facility location problem (Test Instance~5.2), Figure~\ref{fig:pfti52} shows both the 3D objective trade-off surface and the corresponding solutions in the 2D decision space. In the objective space (left panel), SVSDM finds only a handful of points near the edges. Meanwhile, the proposed RFSD methods—especially the variant with dense extrapolation—reconstruct the full triangular front with evenly spaced solutions. This difference is just as clear in the decision space (right panel), which is bounded by the convex hull of the uncertain facilities, $C = \mathrm{conv}(\bigcup_{j=1}^3 (l_j + \mathcal{U}))$. While SVSDM leaves large parts of the efficient set empty, the proposed extrapolation method fills both the interior and the outer edges of this triangular region, showing thorough coverage of the robust set.

Finally, Figure~\ref{fig:pfti53} presents the results on the oscillatory, nonconvex front of Test Instance~5.3 ($p=100$ scenarios). Here, SVSDM struggles: several of its points are scattered and clearly dominated, stalling well inside the interior of the objective space. Both proposed RFSD variants, on the other hand, follow the continuous S-shaped curve across $F_1(x) \in [-1.2, 2.5]$. The extrapolation-based Armijo search produces a dense, smooth set of non-dominated points that cleanly captures the inflection near $F_1(x) \approx 0.9$, showing that it can avoid getting trapped in poor local minima even with a large number of scenarios.
\begin{figure*}[tp]
	\centering
	\begin{subfigure}[b]{0.32\textwidth}
		\centering
		\includegraphics[width=\textwidth]{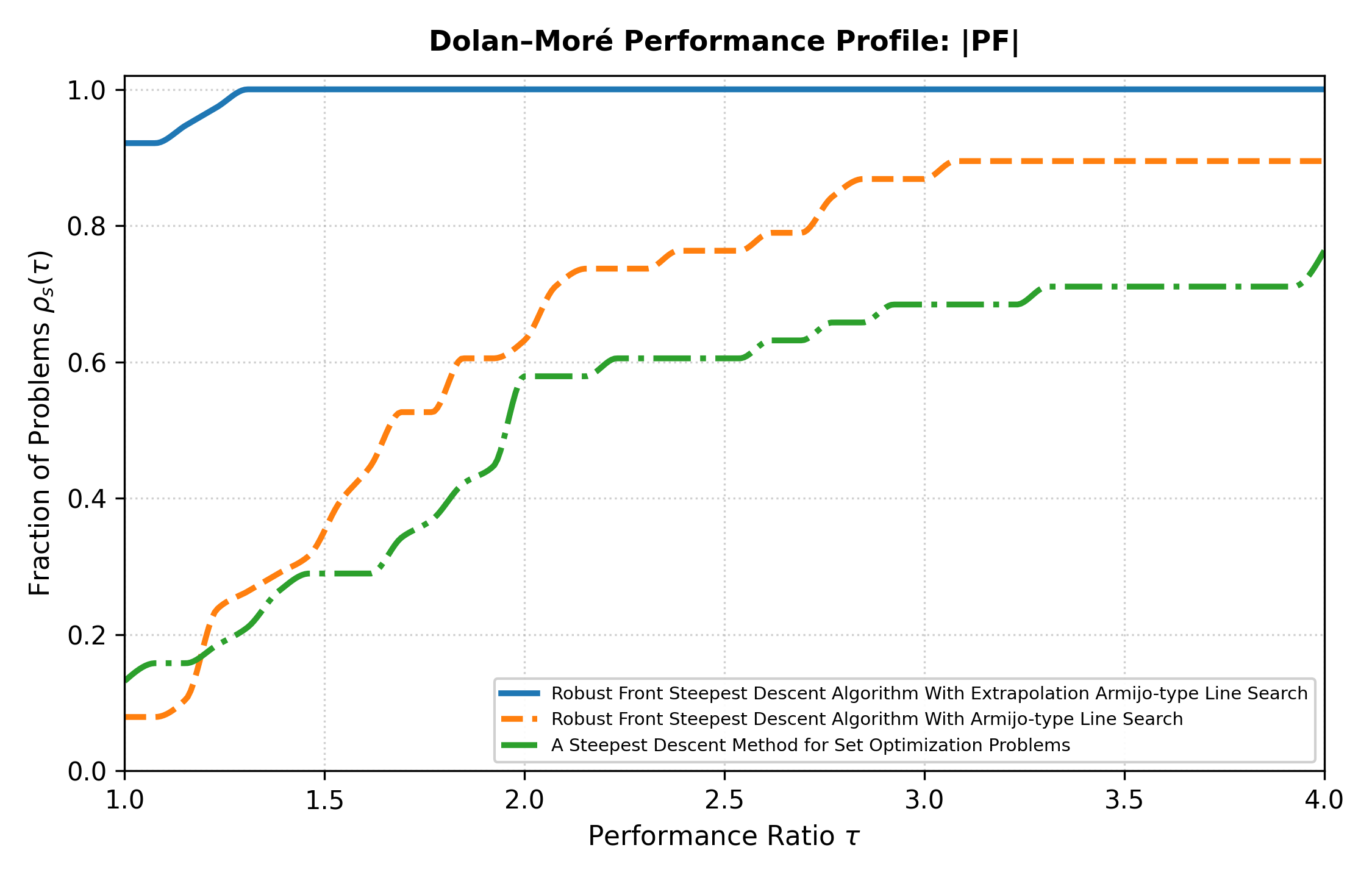}
		\caption{Front Cardinality ($|\mathrm{PF}|$)}
		\label{fig:profile_pf}
	\end{subfigure}\hfill
	\begin{subfigure}[b]{0.32\textwidth}
		\centering
		\includegraphics[width=\textwidth]{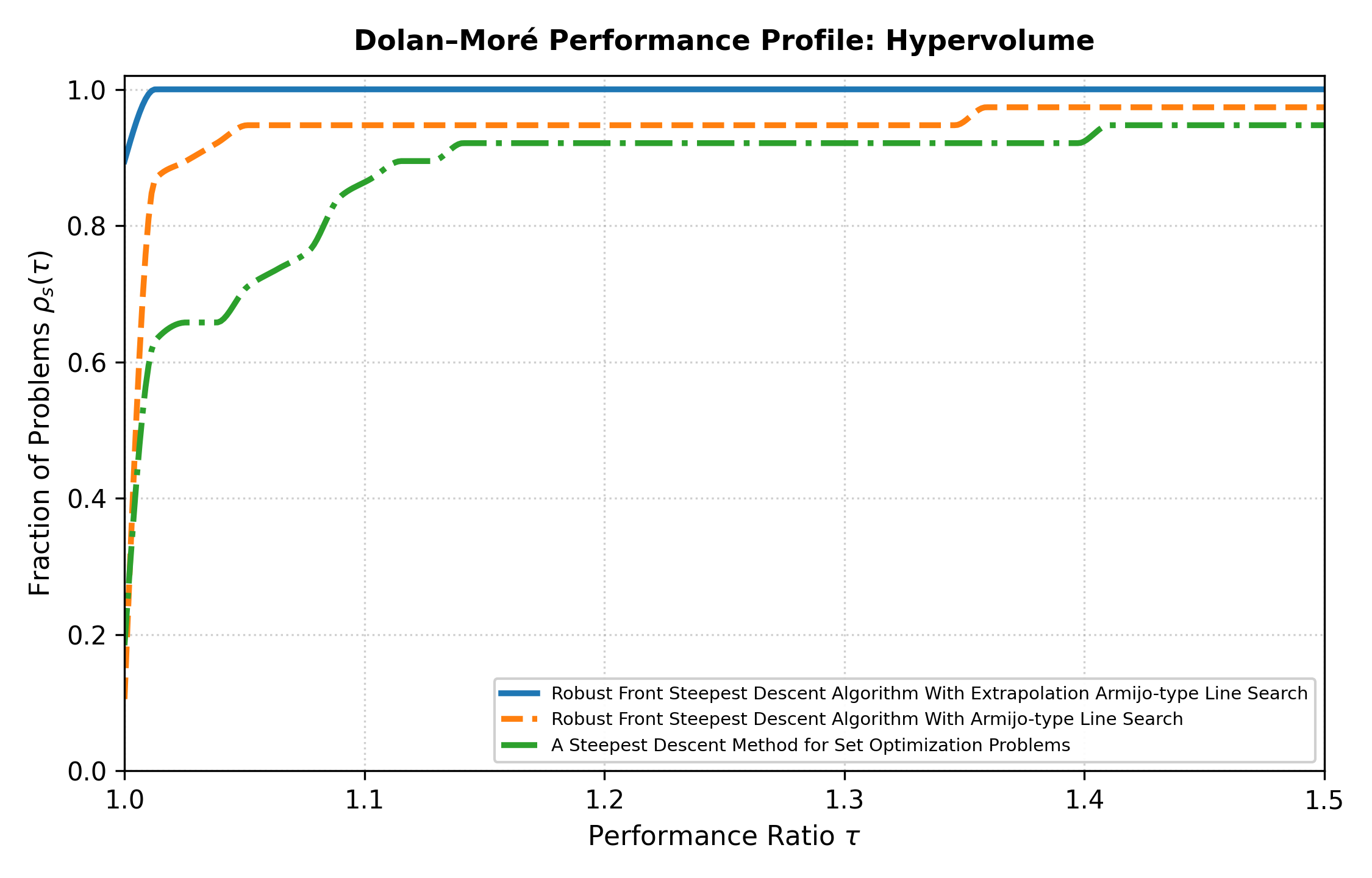}
		\caption{Hypervolume ($\mathrm{HV}$)}
		\label{fig:profile_hv}
	\end{subfigure}\hfill
	\begin{subfigure}[b]{0.32\textwidth}
		\centering
		\includegraphics[width=\textwidth]{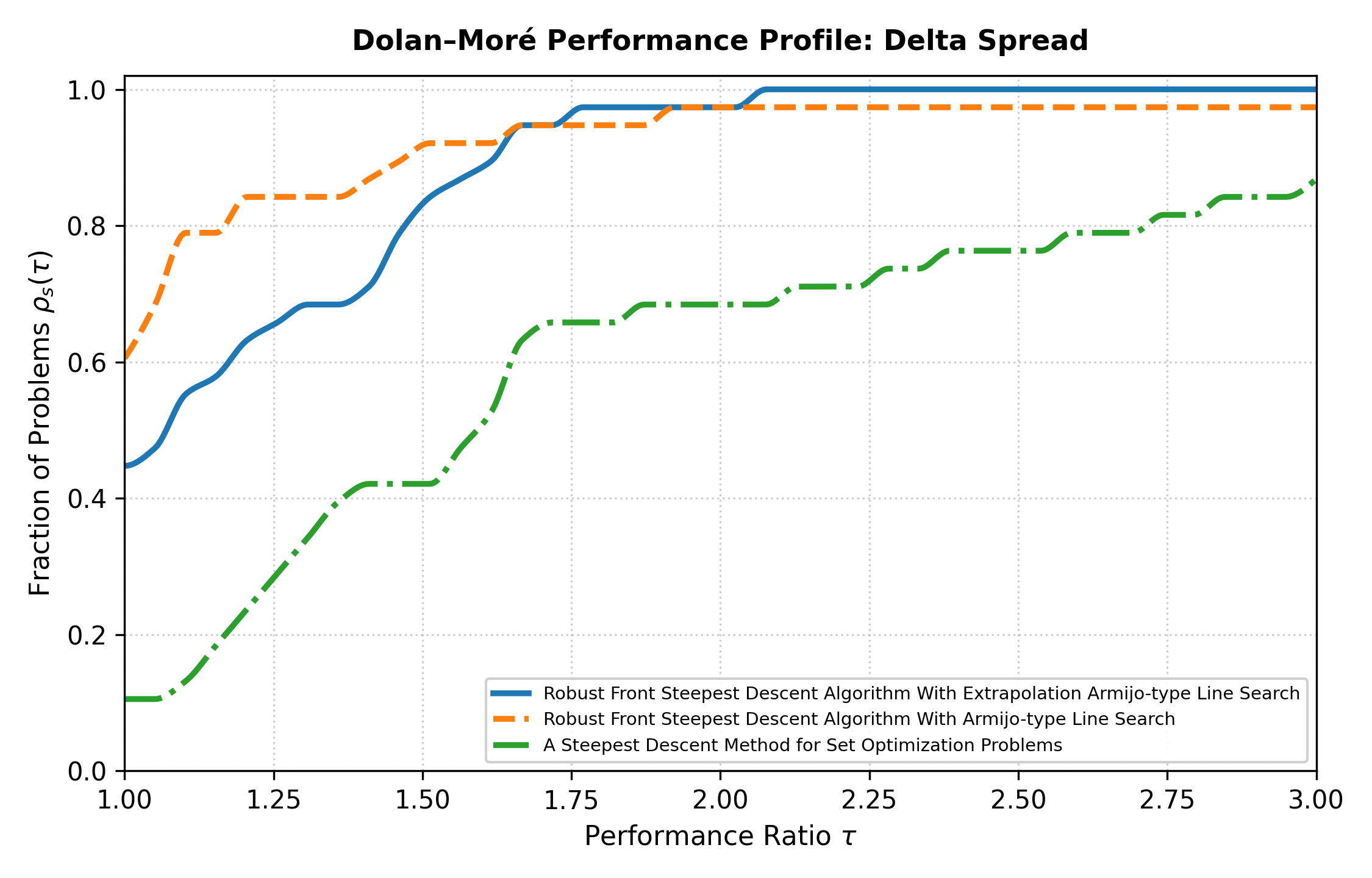}
		\caption{Spread ($\Delta$)}
		\label{fig:profile_delta}
	\end{subfigure}
	
	\vspace{0.8em}
	
	\begin{subfigure}[b]{0.32\textwidth}
		\centering
		\includegraphics[width=\textwidth]{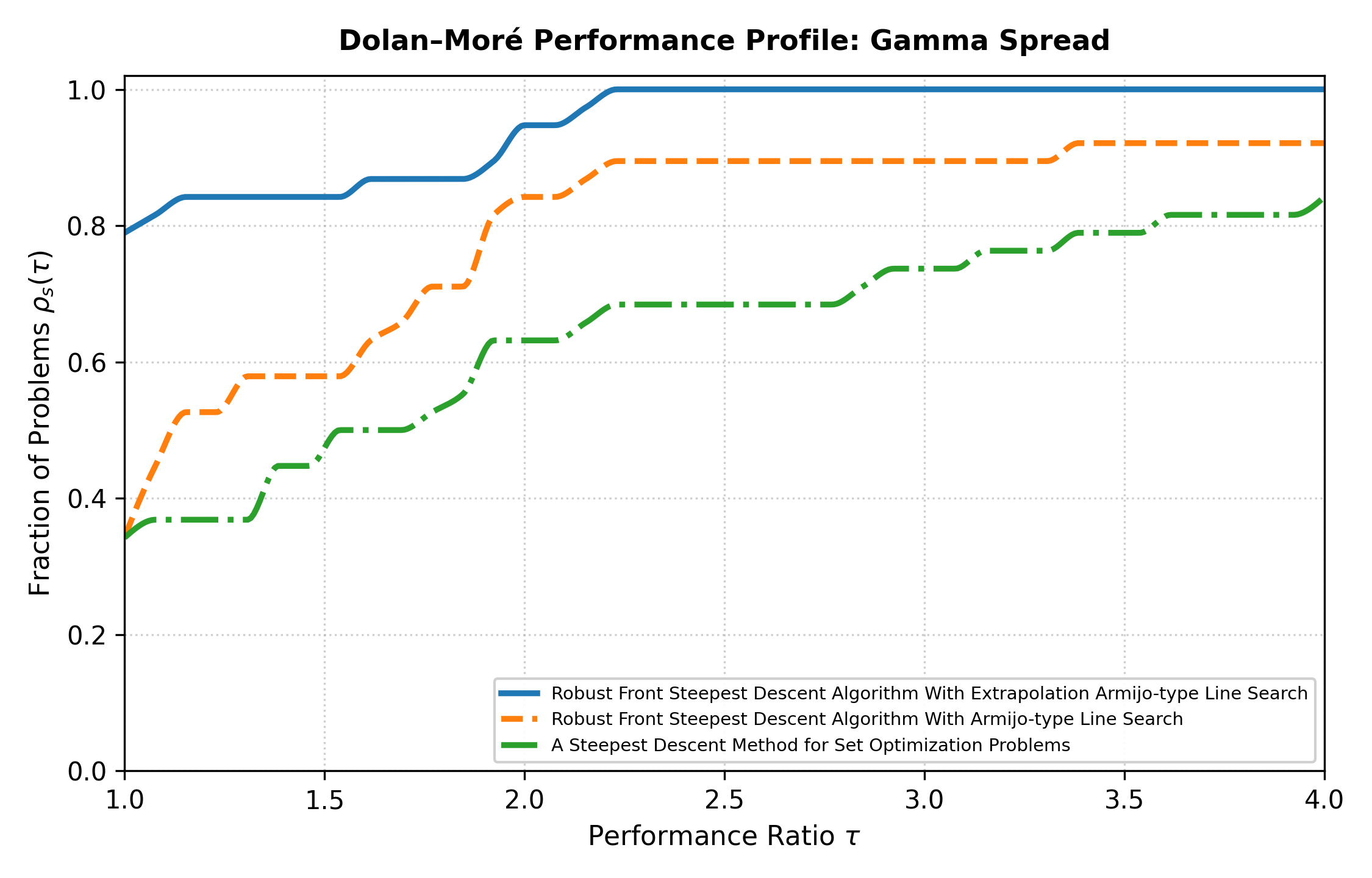}
		\caption{Spacing ($\Gamma$)}
		\label{fig:profile_gamma}
	\end{subfigure}\hfill
	\begin{subfigure}[b]{0.32\textwidth}
		\centering
		\includegraphics[width=\textwidth]{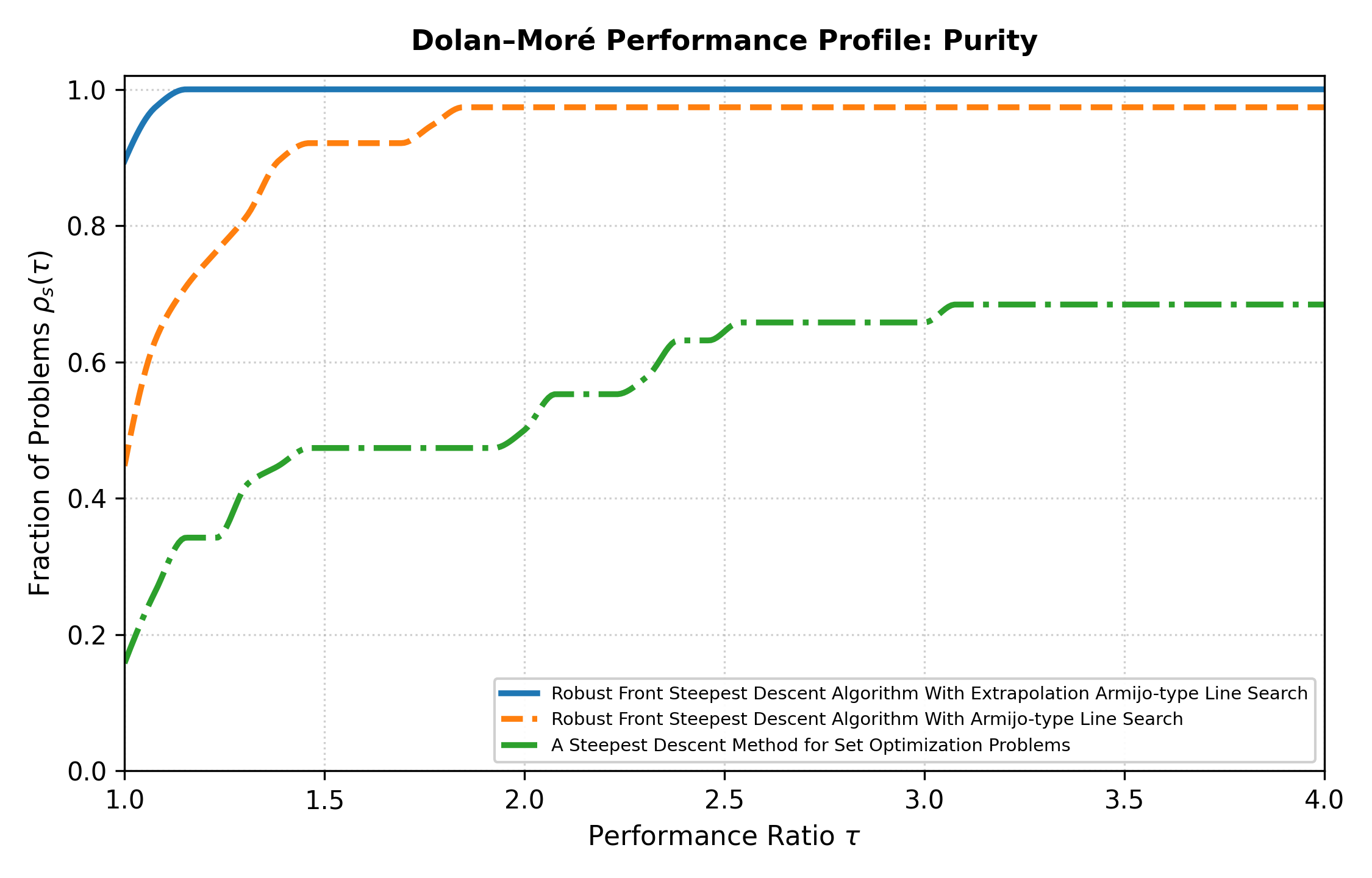}
		\caption{Pareto Purity}
		\label{fig:profile_purity}
	\end{subfigure}\hfill
	\begin{subfigure}[b]{0.32\textwidth}
		\centering
		\includegraphics[width=\textwidth]{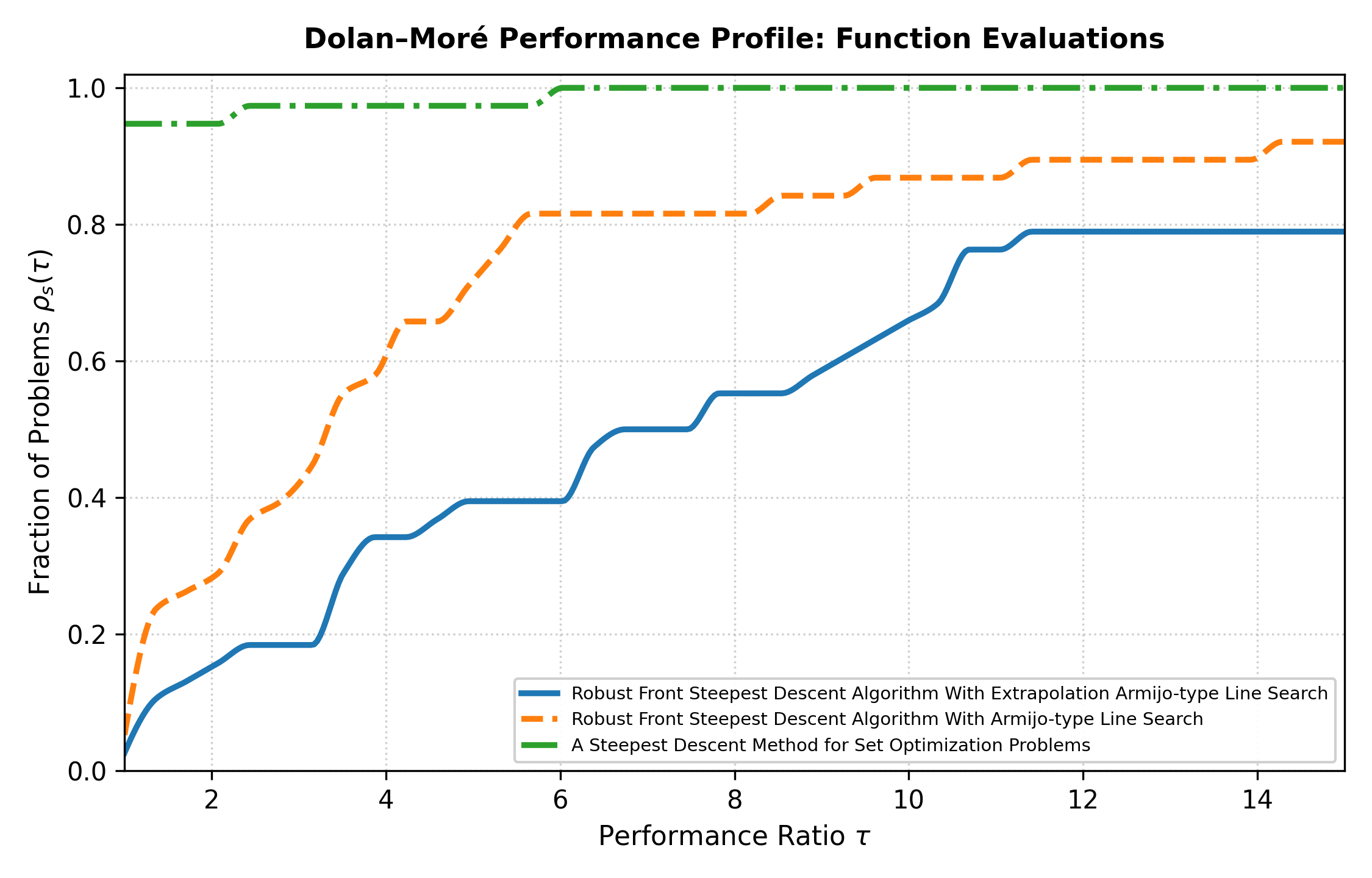}
		\caption{Function Evaluations}
		\label{fig:profile_evals}
	\end{subfigure}
	
	\vspace{0.8em}
	
	\begin{subfigure}[b]{0.32\textwidth}
		\centering
		\includegraphics[width=\textwidth]{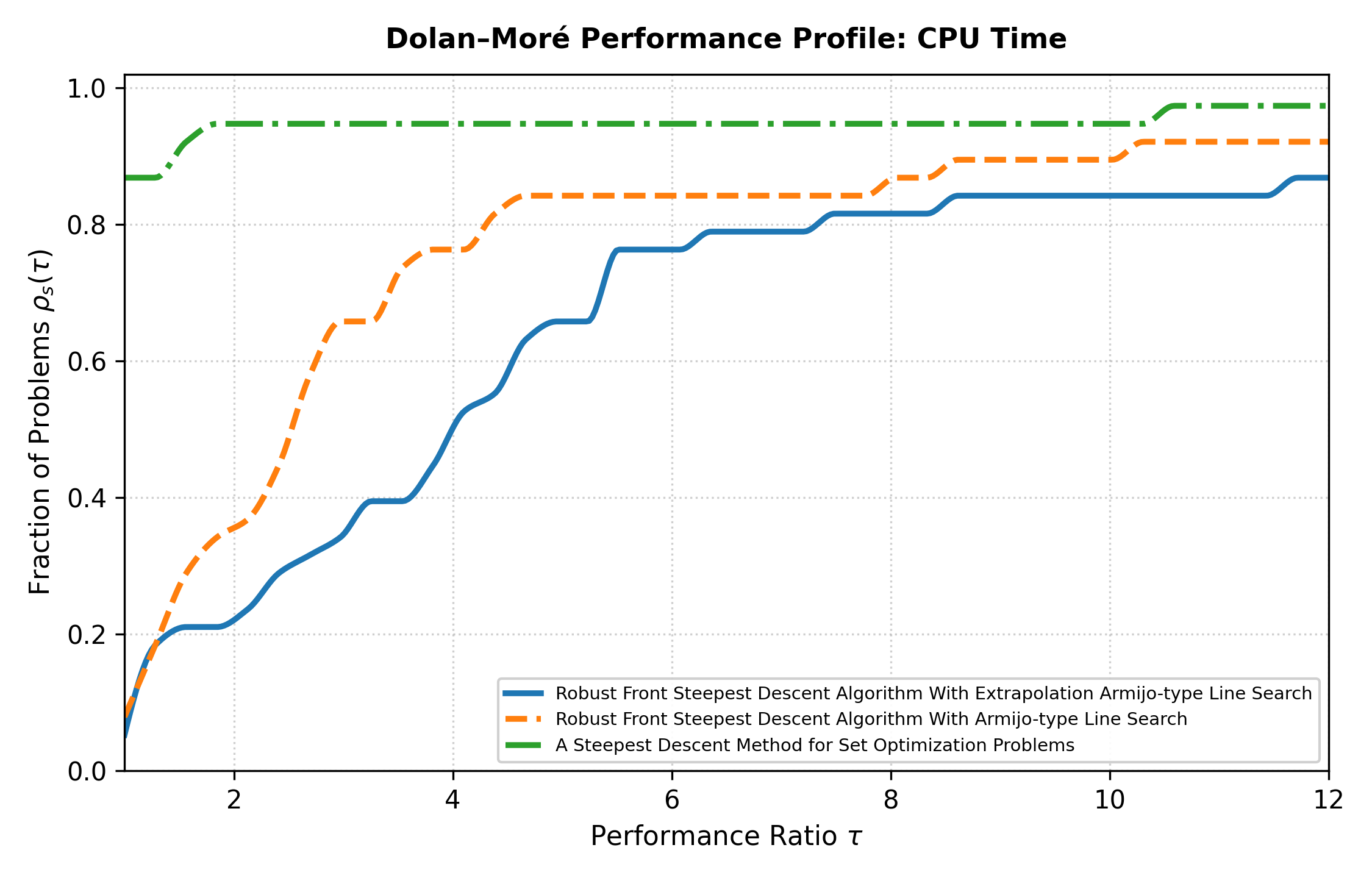}
		\caption{CPU Time (s)}
		\label{fig:profile_time}
	\end{subfigure}
	
	\caption{Continuous Dolan--Mor{\'e} performance profiles for the three solvers across the 38 benchmark problems.}
	\label{fig:all_profiles_grid}
\end{figure*}
\subsubsection{Convergence and Hypervolume Analysis (\texorpdfstring{$\mathrm{HV}$}{HV})}
The Hypervolume indicator evaluates both convergence toward the true Pareto front and the spread of solutions across the objective space.

\begin{itemize}[leftmargin=*, wide=0pt]
	\item \textbf{Empirical Breakdown and Success Rate:}
	The proposed methods (Algorithm~\ref{algextra:rfsd-main} and Algorithm~\ref{alg:rfsd-main}) achieved the highest or tied-highest Hypervolume values in \textbf{89.5\%} of the benchmark problems (34 of 38 cases). In particular, Algorithm~\ref{algextra:rfsd-main} alone attained the top score in \textbf{89.5\%} of problems (34/38). In contrast, SVSDM yielded the best value in only \textbf{18.4\%} of instances (7/38), primarily limited to simpler convex problems such as TP18a--TP20 and TP22 (Ex~5.2).
	
	\item \textbf{High-Performing Instances:}
	The advantage of the proposed methods is most noticeable on difficult, non-convex, or heavily constrained problems:
	\begin{itemize}[leftmargin=*, noitemsep]
		\item On \textbf{TP4}, the proposed solvers reached $\mathrm{HV} = 231388.543$, well above the $221913.484$ obtained by SVSDM.
		\item On \textbf{TP7}, Algorithm~\ref{algextra:rfsd-main} produced $\mathrm{HV} = 437815.363$, compared to $419914.206$ for SVSDM.
		\item On \textbf{TP28} (\textbf{Ex~5.8}), Algorithm~\ref{algextra:rfsd-main} recorded $\mathrm{HV} = 179.00$, versus $110.01$ for SVSDM.
		\item On \textbf{TP33} (\textbf{TI~5.3}), the proposed approach obtained $\mathrm{HV} = 919.366$ against $869.229$ from SVSDM.
	\end{itemize}
	
	\item \textbf{Analysis of Cases Where SVSDM Leads:}
	In the few instances where SVSDM recorded a slightly higher HV score (namely TP18a, TP18b, TP19, and TP20), the difference is minimal—typically less than $0.1\%$ (for example, $11.372$ versus $11.368$ on TP18a). This small gap occurs because SVSDM tends to push a few isolated boundary points slightly farther into open regions, though at the expense of front continuity and coverage.
\end{itemize}
\subsubsection{Distribution Extent and Spread Uniformity (\texorpdfstring{$\Delta$}{Delta})}
The spread metric $\Delta$ measures how evenly solutions are distributed along the Pareto front, where smaller values correspond to more uniform point spacing and better coverage of the boundary.

\begin{itemize}[leftmargin=*, wide=0pt]
	\item \textbf{Empirical Breakdown and Success Rate:}
	The proposed algorithms showed a clear advantage on this metric, achieving the best spread values in \textbf{94.7\%} of the test problems (36 out of 38 instances). Specifically, Algorithm~\ref{alg:rfsd-main} yielded the lowest $\Delta$ in \textbf{60.5\%} of cases (23/38), while Algorithm~\ref{algextra:rfsd-main} obtained the top score in \textbf{44.7\%} of cases (17/38). By comparison, SVSDM found the best spread in only \textbf{10.5\%} of problems (3/38: TP18a, TP24 (Ex~5.4), and TP31 (TI~5.1)).
	
	\item \textbf{Notable Problem Instances:}
	\begin{itemize}[leftmargin=*, noitemsep]
		\item On \textbf{TP2}, Algorithm~\ref{alg:rfsd-main} obtained a noticeably lower spread of $\Delta = 0.3132$, compared to $0.9755$ for SVSDM.
		\item On \textbf{TP25 (Ex~5.5)}, Algorithm~\ref{algextra:rfsd-main} reached $\Delta = 0.0139$, versus $0.5501$ for SVSDM.
		\item On \textbf{TP26 (Ex~5.6)}, Algorithm~\ref{alg:rfsd-main} produced $\Delta = 0.0741$, against $0.8259$ for SVSDM.
		\item On \textbf{TP27 (Ex~5.7)}, Algorithm~\ref{alg:rfsd-main} achieved $\Delta = 0.3787$, compared with $1.1179$ for SVSDM.
		\item Across \textbf{TP9, TP10, TP11, TP14, TP17, and TP34 (Ex~5.10)--TP34 (Ex~5.12)}, the proposed methods kept $\Delta$ consistently below $0.60$, while values for SVSDM frequently exceeded $0.80$--$1.25$.
	\end{itemize}

	\item \textbf{Algorithmic Rationale:}
	This improved uniformity comes from the step selection in Algorithm~\ref{alg:rfsd-main} combined with its pairwise spatial exclusion filter. By filtering out redundant nearby points, the method prevents clustering and maintains more evenly spaced solutions across the Pareto front.
\end{itemize}
\subsubsection{Point Spacing and Distribution (\texorpdfstring{$\Gamma$}{Gamma})}
The spacing metric $\Gamma$ measures the variation in distance between consecutive non-dominated solutions. Lower values correspond to a more regular distribution along the front, without dense clusters or wide gaps.

\begin{itemize}[leftmargin=*, wide=0pt]
	\item \textbf{Empirical Breakdown and Success Rate:}
	The proposed algorithms obtained the lowest spacing variance in \textbf{78.9\%} of instances (30 out of 38 problems). Specifically, Algorithm~\ref{algextra:rfsd-main} produced the lowest $\Gamma$ in \textbf{78.9\%} of cases (30/38), while Algorithm~\ref{alg:rfsd-main} achieved or tied for the best score in \textbf{34.2\%} (13/38). Although SVSDM also recorded the lowest $\Gamma$ in \textbf{34.2\%} of problems (13/38), these lower values largely stem from solutions clustering tightly across small portions of the front.
	
	\item \textbf{Notable Problem Instances:}
	\begin{itemize}[leftmargin=*, noitemsep]
		\item On \textbf{TP1}, both Algorithm~\ref{algextra:rfsd-main} and Algorithm~\ref{alg:rfsd-main} obtained $\Gamma = 1.3751$, whereas SVSDM reached $\Gamma = 6.1220$.
		\item On \textbf{TP2}, both proposed variants yielded $\Gamma = 0.1835$, compared to $3.1907$ for SVSDM.
		\item On \textbf{TP5}, SVSDM exhibited substantial variance ($\Gamma = 52.0747$), while the proposed methods kept $\Gamma$ at $8.0131$.
		\item On \textbf{TP12}, the proposed schemes produced $\Gamma = 2.1235$, against $6.6339$ for SVSDM.
		\item On \textbf{TP22 (Ex~5.2)}, Algorithm~\ref{algextra:rfsd-main} achieved a tight spacing of $\Gamma = 0.0010$ across $152$ points.
		\item On \textbf{TP33 (TI~5.3)}, the proposed methods reached $\Gamma = 12.4266$, compared with $23.3735$ from SVSDM.
	\end{itemize}
	\item \textbf{Geometric Behavior:}
	The higher spacing variance of SVSDM on cases such as TP1, TP2, TP5, and TP12 points to uneven coverage: its independent trajectories tend to cluster near easily reached boundaries while leaving intermediate segments empty. In contrast, the archive-steering mechanism in the proposed framework guides search directions more uniformly across the front.
\end{itemize}
\subsubsection{Solution Quality and Front Purity}
The Purity metric measures the proportion of solutions found by a solver that remain non-dominated when pooled with the results of all other methods. A low score indicates that a solver's outputs are largely dominated by solutions from competing approaches.
\begin{itemize}[leftmargin=*, wide=0pt]
	\item \textbf{Empirical Breakdown and Success Rate:}
	The proposed algorithms achieved the highest Purity values in \textbf{97.4\%} of the test cases (37 of 38 instances):
	\begin{itemize}[leftmargin=*, noitemsep]
		\item Algorithm~\ref{algextra:rfsd-main} obtained the highest purity in \textbf{89.5\%} of problems (34/38).
		\item Algorithm~\ref{alg:rfsd-main} tied or led in \textbf{44.7\%} of problems (17/38).
		\item Across \textbf{12 non-trivial problems} (TP2, TP3, TP22 (Ex~5.2), TP23 (Ex~5.3), TP24 (Ex~5.4), TP26 (Ex~5.6), TP27 (Ex~5.7), T29 (Ex~5.9), T31 (TI~5.1), TP32 (TI~5.2), TP36 (Ex~5.12), and TP37 (Ex~5.13)), the proposed methods attained $\mathrm{Purity} = \mathbf{1.0000}$, meaning none of their solutions were dominated.
		\item In contrast, \textbf{SVSDM} led in only \textbf{15.8\%} of cases (6/38), primarily on degenerate singletons (TP24 (Ex~5.4), T31 (TI~5.1)) or on problems where it returned only 1--2 solutions (e.g., TP22 (Ex~5.2)).
	\end{itemize}
	
	\item \textbf{Dominated Solutions in SVSDM:}
	A closer look at the results shows that SVSDM frequently stalled at dominated points:
	\begin{itemize}[leftmargin=*, noitemsep]
		\item On \textbf{TP4, TP23 (Ex~5.3), and TP33 (TI~5.3)}, SVSDM recorded a purity of $\mathbf{0.0000}$ (all returned points were dominated by Algorithm~\ref{algextra:rfsd-main} or Algorithm~\ref{alg:rfsd-main}).
		\item On \textbf{TP11}, its purity fell to $\mathbf{0.0060}$ (less than 1\% non-dominated solutions).
		\item On \textbf{TP5}, purity dropped to $\mathbf{0.0278}$.
		\item On \textbf{TP1}, purity was limited to $\mathbf{0.0545}$.
		\item On \textbf{TP32 (TI~5.2)}, purity reached only $\mathbf{0.0735}$.
	\end{itemize}
	These low values indicate that SVSDM often terminates at suboptimal stationary points rather than reaching the true robust trade-off boundary.
\end{itemize}

\subsubsection{Computational Cost and Efficiency (\texorpdfstring{$\mathrm{Evals}$}{Evals} and \texorpdfstring{$\mathrm{Time}$}{Time})}
At first glance, SVSDM appears faster, requiring fewer function evaluations ($\mathrm{Evals}$) in \textbf{94.7\%} of instances (36/38) and less CPU time ($\mathrm{Time}$) in \textbf{86.8\%} of cases (33/38). However, this difference is primarily driven by \emph{early termination} rather than true computational efficiency:

\begin{enumerate}[leftmargin=*, noitemsep]
	\item \textbf{Early Termination vs. Frontier Exploration:}
	SVSDM stops after relatively few iterations whenever its common descent direction condition is satisfied ($\|u_k^*\|_2 < 10^{-4}$). On problems such as TP4 ($\mathrm{Time} = 10.04$\,s), SVSDM finishes quickly simply because it stalls early, leaving a purity of $0.0000$. In contrast, Algorithm~\ref{algextra:rfsd-main} actively searches coordinate subspaces, spending evaluations to capture true non-dominated points.
	\item \textbf{Instances of High Runtimes in SVSDM:}
	When SVSDM does not exit early, its search steps can become computationally demanding. On \textbf{TP25 (Ex~5.5)}, SVSDM requires $\mathbf{1049.59}$\,s of CPU time to find $23$ solutions, whereas Algorithm~\ref{algextra:rfsd-main} obtains $103$ points in $28.19$\,s and Algorithm~\ref{alg:rfsd-main} captures $51$ points in $25.53$\,s. Similarly, on \textbf{TP33 (TI~5.3)}, SVSDM takes $39.84$\,s and $11672$ evaluations while yielding a purity of $0.0000$, whereas Algorithm~\ref{algextra:rfsd-main} and Algorithm~\ref{alg:rfsd-main} resolve the front in $3.86$\,s and $2028$ evaluations.
	
	\item \textbf{Effort per Non-Dominated Solution:}
	Measuring computational effort relative to the number of valid non-dominated solutions produced shows a clear advantage for the proposed methods. For example, on TP7, Algorithm~\ref{algextra:rfsd-main} uses roughly $1187$ evaluations per valid solution ($541$ points at $0.8632$ purity). By contrast, because SVSDM achieves zero purity on problems like TP4, TP23 (Ex~5.3), and TP33 (TI~5.3), its entire evaluation budget on those cases yields dominated solutions.
\end{enumerate}
In summary, the empirical findings highlight distinct advantages for both proposed variants. Algorithm~\ref{algextra:rfsd-main} proves most effective for thoroughly resolving complex Pareto geometries, securing both the highest point cardinality ($92.1\%$)? and the largest Hypervolume coverage ($89.5\%$). Meanwhile, Algorithm~\ref{alg:rfsd-main} consistently produces the most evenly spaced solutions ($\Delta$ lead in $60.5\%$) with lower computational overhead. Conversely, SVSDM exhibits notable limitations in robust multi-objective settings, frequently terminating at dominated points (purity $\le 0.05$ across several benchmarks) and experiencing severe delays under its restrictive descent criteria.
\section{Conclusion}
\label{sec:conclusions}
In this paper, we introduced a set-oriented descent framework, the \emph{Robust Front Steepest Descent} (RFSD) method, for solving uncertain multiobjective optimization problems under finite uncertainty sets. By formulating the objective-wise worst-case counterpart, the uncertain model was transformed into a deterministic, nonsmooth multiobjective problem. Unlike classical point-to-point descent methods that require repeated multi-start runs and often suffer from trajectory clustering, the RFSD framework updates an entire archive of non-dominated solutions simultaneously in a single execution. The core algorithm relies on a quadratic subproblem solved over non-empty subsets of objectives. By leveraging affine scenario gaps and worst-case subgradient information, this subproblem provides parameter-free descent directions and identifies robust Pareto-critical solutions without requiring prior knowledge of active worst-case scenarios. We developed two concrete realizations: \emph{RFSDEA}, which incorporates forward extrapolation Armijo line searches to densely capture continuous Pareto boundaries, and \emph{RFSDA}, a computationally disciplined single-step variant. Theoretically, we proved the global convergence of the generated set sequence to robust Pareto-critical solutions, ensured global weak robust efficiency under convexity, and established a worst-case iteration complexity bound of $\mathcal{O}(\epsilon^{-2})$ for general descent-related directions. Numerical evaluations across standard test instances confirmed that the proposed RFSD solvers yield consistently higher hypervolume, near-unity purity, and lower spread ($\Delta$ and $\Gamma$) than existing set-based steepest descent approaches.

Several directions remain open for future work. A natural next step is extending the framework to handle constrained robust multiobjective problems. Incorporating non-monotone line search strategies could also help speed up progress on difficult or oscillatory landscapes. Finally, exploring higher-order directions and adapting the approach to continuous uncertainty sets offer promising avenues for further research.
\section*{Declarations}
\subsection*{Acknowledgment:} The author gratefully acknowledges the Indian Institute of Technology Delhi (IIT Delhi), India, for providing the computational resources and academic infrastructure that supported this research.
\subsection*{Funding:} No external funding was received for conducting this study.
\subsection*{Conflict of Interest:} The author has no competing interests to declare that are relevant to the content of this article.
\subsection*{Data and Code Availability}
All benchmark instances, mathematical models, and relevant details supporting the findings are fully contained within the manuscript. No external datasets were generated during the study.
\subsection*{Ethics Approval and Consent:}
Not applicable. This study does not involve human participants or animal subjects.
\subsection*{Consent for Publication}
Not applicable.
\section*{Appendix A: Test Problems Formulation}\label{appendix}
\small
\setlength{\jot}{1.5pt}
\subsection*{Part 1: Test Problems from Kumar et al. \cite{KumarEtAlSteepest} (TP1--TP19)}

\begin{itemize}[leftmargin=*, itemsep=4pt, topsep=2pt]
	\item \textbf{TP1 (Convex):} $\xi^{1}=(1,3)^{\top}, \; \xi^{2}=(3,1)^{\top}$.
	\begin{align*}
		f_{1}(x,\xi^{1}) &= (x_{1}-1)^{2}+(x_{2}-3)^{2}, \quad & f_{1}(x,\xi^{2}) &= (x_{1}-3)^{2}+(x_{2}-1)^{2}, \\
		f_{2}(x,\xi^{1}) &= x_{1}^{2}+3x_{2}^{2}, \quad & f_{2}(x,\xi^{2}) &= 3x_{1}^{2}+x_{2}^{2}.
	\end{align*}
	
	\item \textbf{TP2 (Nonconvex):} $\xi^{1}=-1, \; \xi^{2}=3$. For $i=1,2$:
	\begin{align*}
		f_{1}(x,\xi^{i}) &= (x-\xi^{i})^{2}, \qquad f_{2}(x,\xi^{i}) = x^{2}+\xi^{i}x.
	\end{align*}
	
	\item \textbf{TP3 (Nonconvex):} $\xi^{1}=(1,1,1)^{\top}, \; \xi^{2}=(1,-1,1)^{\top}, \; \xi^{3}=(1,-2,2)^{\top}$. For $i=1,2,3$:
	\begin{align*}
		f_{1}(x,\xi^{i}) &= 1 - \exp\left(-\sum_{j=1}^{3}\xi_{j}^{i}\left(x_{j}-\tfrac{1}{\sqrt{3}}\right)^{2}\right), \\
		f_{2}(x,\xi^{i}) &= 1 - \exp\left(-\sum_{j=1}^{3}\xi_{j}^{i}\left(x_{j}+\tfrac{1}{\sqrt{3}}\right)^{2}\right).
	\end{align*}
	
	\item \textbf{TP4 (Nonconvex):} $\xi^i$ as in TP3. For $i=1,2,3$:
	\begin{align*}
		f_{1}(x,\xi^{i}) &= (1+\xi_{3}^{i}x_{3})\left(\xi_{1}^{i}\xi_{2}^{i}x_{1}^{3}x_{2}^{3}-10\xi_{1}^{i}x_{1}-4\xi_{2}^{i}x_{2}\right), \\
		f_{2}(x,\xi^{i}) &= (1+\xi_{3}^{i}x_{3})\left(\xi_{1}^{i}\xi_{2}^{i}x_{1}^{3}x_{2}^{3}-10\xi_{1}^{i}x_{1}+4\xi_{2}^{i}x_{2}\right), \\
		f_{3}(x,\xi^{i}) &= (1+\xi_{3}^{i}x_{3})\xi_{1}^{i}x_{1}^{2}.
	\end{align*}
	
	\item \textbf{TP5 (Convex):} $\xi^{1}=(2,2)^{\top}, \; \xi^{2}=(0,4)^{\top}$. For $i=1,2$:
	\begin{align*}
		f_{1}(x,\xi^{i}) &= (x_{1}-\xi_{1}^{i})^{2}+(x_{2}+\xi_{2}^{i})^{2}, \qquad f_{2}(x,\xi^{i}) = (\xi_{1}^{i}x_{1}+\xi_{2}^{i}x_{2})^{2}.
	\end{align*}
	
	\item \textbf{TP6 (Nonconvex):} $\xi^{1}=-2, \; \xi^{2}=5$. For $i=1,2$:
	\begin{align*}
		f_{1}(x,\xi^{i}) &= (x-\xi^{i})^{2}, \qquad f_{2}(x,\xi^{i}) = -x^{2}-\xi^{i}x.
	\end{align*}
	
	\item \textbf{TP7 (Nonconvex):} $\xi^{1}=(4,1)^{\top}, \; \xi^{2}=(0,2)^{\top}, \; \xi^{3}=(1,0)^{\top}$. For $i=1,2,3$:
	\begin{align*}
		f_{1}(x,\xi^{i}) &= x_{1}^{2}+(x_{2}-\xi_{1}^{i})^{2}-\xi_{2}^{i}x_{3}^{2}, \\
		f_{2}(x,\xi^{i}) &= \xi_{1}^{i}x_{1}+\xi_{2}^{i}x_{2}^{2}+x_{3}+4\xi_{1}^{i}\xi_{2}^{i}, \\
		f_{3}(x,\xi^{i}) &= \xi_{1}^{i}x_{1}^{2}+6x_{2}^{2}+25(x_{3}-\xi_{2}^{i}x_{1})^{2}.
	\end{align*}
	
	\item \textbf{TP8 (Nonconvex):} $\xi^{1}=(2,3)^{\top}, \; \xi^{2}=(4,5)^{\top}, \; \xi^{3}=(2,0)^{\top}$. For $i=1,2,3$:
	\begin{align*}
		f_{1}(x,\xi^{i}) &= x_{1}^{2}+\xi_{1}^{i}x_{2}^{4}+\xi_{1}^{i}\xi_{2}^{i}x_{1}x_{2}, \\
		f_{2}(x,\xi^{i}) &= 5x_{1}^{2}+\xi_{1}^{i}x_{2}^{2}+\xi_{2}^{i}x_{1}^{4}x_{2}, \\
		f_{3}(x,\xi^{i}) &= e^{-\xi_{1}^{i}x_{1}+\xi_{2}^{i}x_{2}}+x_{1}^{2}-\xi_{1}^{i}x_{2}^{2}.
	\end{align*}
	
	\item \textbf{TP9 (Nonconvex):} $\xi^{1}=(2,3)^{\top}, \; \xi^{2}=(1,2)^{\top}, \; \xi^{3}=(4,5)^{\top}$. For $i=1,2,3$:
	\begin{align*}
		f_{1}(x,\xi^{i}) &= 100\xi_{1}^{i}(x_{2}-x_{1}^{2})^{2}+\xi_{2}^{i}(1-x_{1})^{2}, \\
		f_{2}(x,\xi^{i}) &= (x_{2}-\xi_{1}^{i})^{2}+\xi_{2}^{i}x_{1}^{2}, \\
		f_{3}(x,\xi^{i}) &= \xi_{1}^{i}x_{1}^{2}+3\xi_{2}^{i}x_{2}^{2}.
	\end{align*}
	
	\item \textbf{TP10 (Convex):} $\xi^{1}=(1,2,2)^{\top}, \; \xi^{2}=(1,3,0)^{\top}$. For $i=1,2$:
	\begin{align*}
		f_{1}(x,\xi^{i}) &= \xi_{1}^{i}x_{1}^{2}+\xi_{2}^{i}x_{2}^{2}+\xi_{1}^{i}x_{1}+\xi_{1}^{i}\xi_{3}^{i}x_{2}, \\
		f_{2}(x,\xi^{i}) &= (\xi_{1}^{i}+\xi_{2}^{i}x_{2})^{2}+\xi_{1}^{i}x_{1}+x_{2}+10(x_{1}+\xi_{3}^{i}x_{2})+e^{(1+\xi_{1}^{i}x_{1}+\xi_{2}^{i}x_{2})^{2}}.
	\end{align*}
	
	\item \textbf{TP11 (Nonconvex):} $\xi^{1}=(1,2)^{\top}, \; \xi^{2}=(2,3)^{\top}$. For $i=1,2$:
	\begin{align*}
		f_{1}(x,\xi^{i}) &= (x_{1}-\xi_{1}^{i})^{2}+2(x_{2}-\xi_{2}^{i})^{2}, \\
		f_{2}(x,\xi^{i}) &= (\xi_{1}^{i}x_{2}-\xi_{2}^{i}x_{1}^{2})^{2}+(1-\xi_{1}^{i}x_{1})^{2}.
	\end{align*}
	
	\item \textbf{TP12 (Nonconvex):} $\xi^{1}=-3, \; \xi^{2}=8$. For $i=1,2$:
	\begin{align*}
		f_{1}(x,\xi^{i}) &= (x-\xi^{i})^{2}, \qquad f_{2}(x,\xi^{i}) = -x^{2}-\xi^{i}x.
	\end{align*}
	
	\item \textbf{TP13 (Convex):} $\xi^{1}=(1,1)^{\top}, \; \xi^{2}=(0,2)^{\top}$. For $i=1,2$:
	\begin{align*}
		f_{1}(x,\xi^{i}) &= (x_{1}-\xi_{1}^{i})^{2}+(x_{2}+\xi_{2}^{i})^{2}, \qquad f_{2}(x,\xi^{i}) = (\xi_{1}^{i}x_{1}+\xi_{2}^{i}x_{2})^{2}.
	\end{align*}
	
	\item \textbf{TP14 (Nonconvex):} $\xi^{1}=(4,1)^{\top}, \; \xi^{2}=(5,2)^{\top}, \; \xi^{3}=(6,4)^{\top}$. For $i=1,2,3$:
	\begin{align*}
		f_{1}(x,\xi^{i}) &= 100\xi_{1}^{i}(x_{2}-x_{1}^{2})^{2}+\xi_{2}^{i}(1-x_{1})^{2}, \\
		f_{2}(x,\xi^{i}) &= (x_{2}-\xi_{1}^{i})^{2}+\xi_{2}^{i}x_{1}^{2}, \\
		f_{3}(x,\xi^{i}) &= \xi_{1}^{i}x_{1}^{2}+3\xi_{2}^{i}x_{2}^{2}.
	\end{align*}
	
	\item \textbf{TP15 (Nonconvex):} $\xi^{1}=3e, \; \xi^{2}=6e, \; \xi^{3}=9e$, where $e=(1,\dots,1)^{\top} \in \mathbb{R}^n$. Let $I_{1} = \{k \in \{2,\dots,n\} \mid k \text{ is odd}\}$ and $I_{2} = \{k \in \{2,\dots,n\} \mid k \text{ is even}\}$. For $i=1,2,3$:
	\begin{align*}
		f_{1}(x,\xi^{i}) &= x_{1} + \frac{2}{|I_{1}|}\sum_{k\in I_{1}}\left(x_{k}-\sin\left(\xi_{k}^{i}\pi x_{1}+\frac{k\pi}{n}\right)\right)^{2}, \\
		f_{2}(x,\xi^{i}) &= 1-\sqrt{x_{1}} + \frac{2}{|I_{2}|}\sum_{k\in I_{2}}\left(x_{k}-\sin\left(\xi_{k}^{i}\pi x_{1}+\frac{k\pi}{n}\right)\right)^{2}.
	\end{align*}
	
	\item \textbf{TP16 (Convex):} $\xi^{1}=(5,4)^{\top}, \; \xi^{2}=(0,8)^{\top}, \; \xi^{3}=(4,0)^{\top}$. For $i=1,2,3$:
	\begin{align*}
		f_{1}(x,\xi^{i}) &= 3x_{1}^{2}+(x_{2}-\xi_{1}^{i})^{2}+\xi_{2}^{i}x_{3}^{2}, \\
		f_{2}(x,\xi^{i}) &= 2\xi_{1}^{i}x_{1}+\xi_{2}^{i}x_{2}^{2}+3x_{3}+4\xi_{1}^{i}\xi_{2}^{i}, \\
		f_{3}(x,\xi^{i}) &= \xi_{1}^{i}x_{1}^{2}+6x_{2}^{2}+20(x_{3}-\xi_{2}^{i}x_{1})^{2}.
	\end{align*}
	
	\item \textbf{TP17 (Nonconvex):} Minimax objectives defined directly as:
	\begin{align*}
		\Phi_{1}(x) &=\displaystyle \max\left\{1+x_{1}^{1/4},\; 1+x_{2}^{2}\right\}, \\
		\Phi_{2}(x) &=\displaystyle \max\left\{1-\left(\frac{x_{1}}{1+x_{1}^{1/4}}\right)^{2},\; 1-\left(\frac{x_{1}}{1+x_{2}}\right)^{2}\right\}.
	\end{align*}
	
	\item \textbf{TP18 (Nonconvex):} $\xi^{1}=0.25e, \; \xi^{2}=0.5e, \; \xi^{3}=0.75e$, and $K = n - m + 1$. For $i=1,2,3$:
	\begin{align*}
		g(x,\xi^{i}) &= 100\left(K+\sum_{k=m}^{n}\left((x_{k}-\xi_{k}^{i})^{2}-\cos(20\pi(x_{k}-\xi_{k}^{i}))\right)\right), \\
		f_{1}(x,\xi^{i}) &= 0.5\big(1+g(x,\xi^{i})\big)\prod_{k=1}^{m-1}x_{k}, \\
		f_{j}(x,\xi^{i}) &= 0.5\big(1+g(x,\xi^{i})\big)\left(\prod_{k=1}^{m-j}x_{k}\right)(1-x_{m-j+1}), \quad \text{for } j=2,\dots,m.
	\end{align*}
	\textit{(Tested instances: TP18a with $m=2, n=2$; TP18b with $m=3, n=10$)}.
	
	\item \textbf{TP19 (Nonconvex):} $\xi^{1}=0.4e, \; \xi^{2}=0.5e, \; \xi^{3}=0.6e$ ($n=10, m=3$). For $i=1,2,3$:
	\begin{align*}
		g(x,\xi^{i}) &= \sum_{k=3}^{10}(x_{k}-\xi_{k}^{i})^{2}, \\
		f_{1}(x,\xi^{i}) &= \big(1+g(x,\xi^{i})\big)\cos(0.5\pi x_{1})\cos(0.5\pi x_{2}), \\
		f_{2}(x,\xi^{i}) &= \big(1+g(x,\xi^{i})\big)\cos(0.5\pi x_{1})\sin(0.5\pi x_{2}), \\
		f_{3}(x,\xi^{i}) &= \big(1+g(x,\xi^{i})\big)\sin(0.5\pi x_{1}).
	\end{align*}
\item \textbf{TP20 (Convex Quadratic):} Let $n=3$, $m=3$, and the uncertainty set be discrete with $p=2$ scenarios: $\Xi = \{\xi^1, \xi^2\} = \{-1, 1\}$. The lower and upper bounds are defined as $\text{lb} = (-2, -2, -2)^\top$ and $\text{ub} = (2, 2, 2)^\top$. For each scenario $\xi^i \in \Xi$ and each objective $j \in \{1, 2, 3\}$:
\begin{align*}
	f_j(x, \xi^i) &= (x_j - \xi^i)^2 + \sum_{\substack{k=1 \\ k \neq j}}^{3} x_k^2, \quad j=1,2,3, \; i=1,2.
\end{align*}
The explicit component-wise objectives are:
\begin{align*}
	f_1(x, \xi^i) &= (x_1 - \xi^i)^2 + x_2^2 + x_3^2, \\
	f_2(x, \xi^i) &= x_1^2 + (x_2 - \xi^i)^2 + x_3^2, \\
	f_3(x, \xi^i) &= x_1^2 + x_2^2 + (x_3 - \xi^i)^2.
\end{align*}
The worst-case robust counterpart solves $\min_{x \in [\text{lb}, \text{ub}]} \big(\displaystyle \max_{\xi \in \Xi} f_1(x, \xi),\, \max_{\xi \in \Xi} f_2(x, \xi),\, \max_{\xi \in \Xi} f_3(x, \xi)\big)^\top$. The standard initial starting points $x_0$ are sampled uniformly from the box constraint domain:
\begin{align*}
	x_0 \in [-2.0, 2.0]^3 \quad \text{with canonical anchor } x_0 = (1.5, 1.5, 1.5)^\top.
\end{align*}
\end{itemize}
\subsection*{Part 2: Set-Valued Problems from Ghosh et al. \cite{GhoshKishorZhaor2025} and their Robust Counterparts (EX. 5.1--EX. 5.10)}

\noindent\textit{\textbf{Remark:} Examples 5.1 to 5.10 are set-valued optimization problems (SOP) with finite uncertainty sets $\mathfrak{S}$. Under the prescribed bounds, they satisfy local strong convexity. In this work, their objective-wise deterministic robust counterparts $\min_{x} (\mathfrak{Z}_1(x), \dots, \mathfrak{Z}_m(x))$ are solved.}

\begin{itemize}[leftmargin=*, itemsep=4pt, topsep=2pt]
	\item \textbf{TP21 (EX. 5.1):} $\mathfrak{S}=\{0.1, 0.2, \dots, 3.0\}$.
	\begin{align*}
		\mathfrak{Z}_1(x) &=\displaystyle \max_{\zeta\in\mathfrak{S}} \left\{ x_1^2+x_2^2+\tfrac12\sin\left(\tfrac{2\pi(10\zeta-1)}{60}\right) \right\}, \\
		\mathfrak{Z}_2(x) &=\displaystyle \max_{\zeta\in\mathfrak{S}} \left\{ \cos\left(\tfrac{2\pi(10\zeta-1)}{60}\right) +2e^{(x_1+x_2)^2}+2x_1^2+2x_2^2 \right\}.
	\end{align*}
	
	\item \textbf{TP22 (EX. 5.2):} $\mathfrak{S}=\{0.1, 0.2, \dots, 1.0\}$.
	\begin{align*}
		\mathfrak{Z}_1(x) &=\displaystyle \max_{\zeta\in\mathfrak{S}} \left\{ \sin\left(\tfrac{2\pi(10\zeta-1)}{30}\right) +e^{\frac{x_1^2(10\zeta-1)}{30}} \big((x_1-0.5)^3+(x_2-0.5)^2\big) \right\}, \\
		\mathfrak{Z}_2(x) &=\displaystyle \max_{\zeta\in\mathfrak{S}} \left\{ \cos\left(\tfrac{2\pi(10\zeta-1)}{30}\right) +e^{\frac{x_2^2(10\zeta-1)}{30}} \big((x_1-0.5)^2+(x_2-0.5)^3\big) \right\}.
	\end{align*}
	
	\item \textbf{TP23 (EX. 5.3):} $\mathfrak{S}=\{0.1, 0.2, \dots, 2.0\}$.
	\begin{align*}
		\mathfrak{Z}_1(x) &=\displaystyle \max_{\zeta\in\mathfrak{S}} \left\{ \cos\left(\tfrac{2\pi x_1(10\zeta-1)}{100}\right)(1+x_1^2) -\sin\left(\tfrac{4\pi x_2(10\zeta-1)}{100}\right) \right\}, \\
		\mathfrak{Z}_2(x) &=\displaystyle \max_{\zeta\in\mathfrak{S}} \left\{ \sin\left(\tfrac{2\pi x_2(10\zeta-1)}{100}\right)(1+x_2^2) -\cos\left(\tfrac{4\pi x_1(10\zeta-1)}{100}\right) \right\}.
	\end{align*}
	  
	\item \textbf{TP24 (EX. 5.4):} $\Omega=\{0.1, 0.2, \dots, 10.0\}$.
	\begin{align*}
		\mathfrak{Z}_1(x) &=\displaystyle \max_{\zeta\in\Omega} \left\{ x_1^2 + x_2^2 + \tfrac{1}{2}\sin\left(\tfrac{2\pi(30\zeta-1)}{100}\right) \right\}, \\
		\mathfrak{Z}_2(x) &=\displaystyle \max_{\zeta\in\Omega} \left\{ 2x_1^2 + 2x_2^2 + \tfrac{1}{2}\cos\left(\tfrac{2\pi(20\zeta-1)}{100}\right) \right\}.
	\end{align*}
	
	\item \textbf{TP25 (EX. 5.5):} $\mathfrak{S}=\{0.1, 0.2, \dots, 25.0\}$.
	\begin{align*}
		\mathfrak{Z}_1(x) &=\displaystyle \max_{\zeta\in\mathfrak{S}} \left\{ 0.35\sin\left(\tfrac{2\pi(20\zeta-1)}{250}\right) + x^2 \right\}, \\
		\mathfrak{Z}_2(x) &=\displaystyle \max_{\zeta\in\mathfrak{S}} \left\{ 0.35\cos\left(\tfrac{2\pi(30\zeta-1)}{250}\right) + \frac{1}{1+e^{2x}} + \cos(2x) \right\}.
	\end{align*}
	
	\item \textbf{TP26 (EX. 5.6):} $\Omega = \{0.1, 0.2, \dots, 1.4\}$.
	\begin{align*}
		\mathfrak{Z}_1(x) &=\displaystyle \max_{\zeta \in \Omega} \left\{ x_1^2 + x_2^2 + 0.25 \sin\left( \tfrac{2\pi(10\zeta-1)}{14} \right) \right\}, \\
		\mathfrak{Z}_2(x) &=\displaystyle \max_{\zeta \in \Omega} \left\{ 3x_1^2 + 3x_2^2 + 0.25 \cos\left( \tfrac{2\pi(10\zeta-1)}{14} \right) + 9.9\zeta \right\}.
	\end{align*}
	
	\item \textbf{TP27 (EX. 5.7):} $\mathfrak{S}=\{0.1, 0.2, \dots, 3.0\}$.
	\begin{align*}
		\mathfrak{Z}_1(x) &=\displaystyle \max_{\zeta\in\mathfrak{S}} \left\{ x^2 + \tfrac{10\zeta-1}{30}(x^2-4)\cos(x^2-4) \right\}, \qquad \mathfrak{Z}_2(x) =\displaystyle \max_{\zeta\in\mathfrak{S}} \left\{ \tfrac{10\zeta-1}{30}x^2 \right\}.
	\end{align*}
	
	\item \textbf{TP28 (EX. 5.8):} $\mathfrak{S}=\{-1, -1+\tfrac1s, \dots, 1\}$ with $s=4.5$. Anchor nodes: $l_1=(0,8)^{\top}, \; l_2=(0,0)^{\top}, \; l_3=(8,0)^{\top}$.
	\begin{align*}
		\mathfrak{Z}_j(x) &=\displaystyle \max_{\zeta\in\mathfrak{S}} \tfrac12\|x-l_j-\zeta\|^2, \qquad \text{for } j=1,2,3.
	\end{align*}
	
	\item \textbf{TP29 (EX. 5.9):} $\mathfrak{S}=\{0.1, 0.2, 0.3, 0.4\}$.
	\begin{align*}
		\mathfrak{Z}_1(x) &=\displaystyle \max_{\zeta\in\mathfrak{S}} \left\{ 2x^3 + \frac{(10\zeta-3)^2}{x^2} \right\}, \qquad \mathfrak{Z}_2(x) =\displaystyle \max_{\zeta\in\mathfrak{S}} \left\{ 4x(10\zeta-3)^2 \cos x - \cos^2 x \right\}.
	\end{align*}
	
	\item \textbf{TP30 (EX. 5.10):} $\mathfrak{S}=\{0.1, 0.2, \dots, 1.0\}$.
	\begin{align*}
		\mathfrak{Z}_1(x) &=\displaystyle \max_{\zeta\in\mathfrak{S}} \left\{ x_1^2+x_2^2+0.1e^{x_1x_2}+x_1^2\cos x_2 +0.7\cos^2\left(\tfrac{2\pi(10\zeta-1)}{200}\right) \right\}, \\
		\mathfrak{Z}_2(x) &=\displaystyle \max_{\zeta\in\mathfrak{S}} \left\{ x_1^2+x_2^2+5\log|x_1x_2|+x_2^2\cos x_1 +25\cos^2\left(\tfrac{2\pi(10\zeta-1)}{200}\right) \right\}.
	\end{align*}
\end{itemize}
\subsection*{Part 3: Set-Valued Problems from Bouza et al. \cite{BouzaQuintanaTammer2021} and their Robust Counterparts (TI 5.1--TI 5.3)}

\noindent\textit{\textbf{Remark:} Test Instances 5.1 to 5.3 consider set-valued maps under finite cardinality selections. Their objective-wise robust counterparts $\min_{x} (\max_i f_1^i(x), \dots,\displaystyle \max_i f_m^i(x))$ are solved.}

\begin{itemize}[leftmargin=*, itemsep=4pt, topsep=2pt]
	\item \textbf{TP31 (TI 5.1) (Nonconvex):} $F(x):=\{f^{1}(x),\dots,f^{5}(x)\}$, where for $i=1,\dots,5$:
	\begin{align*}
		f^{i}(x) := \begin{pmatrix} x \\ \frac{x}{2}\sin(x) \end{pmatrix} + \sin^{2}(x)\left[\frac{i-1}{4}\begin{pmatrix} 1 \\ -1 \end{pmatrix} + \left(1-\frac{i-1}{4}\right)\begin{pmatrix} -1 \\ 1 \end{pmatrix}\right].
	\end{align*}
	
	\item \textbf{TP32 (TI 5.2) (Convex Quadratic):} Reference nodes: $l_1 = (0, 8)^{\top}, \; l_2 = (8, 0)^{\top}, \; l_3 = (0, 0)^{\top}$, and uncertainty sets $u_i \in \mathcal{U} \subset [-1,1]^2$. For scenario index $i$:
	\begin{align*}
		f^{i}(x) := \frac{1}{2}\begin{pmatrix} \|x-l_1-u_i\|^2 \\ \|x-l_2-u_i\|^2 \\ \|x-l_3-u_i\|^2 \end{pmatrix}.
	\end{align*}
	
	\item \textbf{TP33 (TI 5.3) (Nonconvex):} $F(x):=\{f^{1}(x),\dots,f^{100}(x)\}$, where for $i=1,\dots,100$:
	\begin{align*}
		f^{i}(x) := \begin{pmatrix} 
			e^{\frac{x_1}{20}}\cos(x_2) + x_1\cos(x_2)\cos^3\left(\frac{2\pi(i-1)}{100}\right) - x_2\sin(x_2)\sin^3\left(\frac{2\pi(i-1)}{100}\right) \\[4pt]
			e^{\frac{x_1}{20}}\sin(x_1) + x_1\sin(x_2)\cos^3\left(\frac{2\pi(i-1)}{100}\right) + x_2\cos(x_2)\sin^3\left(\frac{2\pi(i-1)}{100}\right)
		\end{pmatrix}.
	\end{align*}
\end{itemize}
\subsection*{Part 4: Problems from Ehrgott et al. \cite{EhrgottIdeSchoebel2014} (Ex 5.10--EX 5.13)}

\begin{itemize}[leftmargin=*, itemsep=4pt, topsep=2pt]
	\item \textbf{Ex 5.10 (Affine in $x$, Quasiconvex in $\xi$):} $\mathcal{X} = \{0, 1\}, \; \mathcal{U} = \{0, 1\}$.
	\begin{align*}
		\min_{x \in \{0, 1\}} \begin{pmatrix} 
			\displaystyle \max_{\xi \in \mathcal{U}} \{-0.8\xi x + 0.5x + 0.5\} \\[3pt]
			\displaystyle \max_{\xi \in \mathcal{U}} \{0.8\xi x - 0.3x + 0.5\} 
		\end{pmatrix}.
	\end{align*}
	
	\item \textbf{Ex 5.11 (Affine in $x$, Quasiconvex in $\xi$):} $\mathcal{X} = \{0, 1\}, \; \mathcal{U} = \{0, 1\}$.
	\begin{align*}
		\min_{x \in \{0, 1\}} \begin{pmatrix} 
			\displaystyle \max_{\xi \in \mathcal{U}} \{1.8 + 0.2x - \xi\} \\[3pt]
		\displaystyle \max_{\xi \in \mathcal{U}} \{0.8 + 0.2x + \xi + x(\xi^{10} - \xi)\} 
		\end{pmatrix}.
	\end{align*}
	
	\item \textbf{Ex 5.12 (Affine in $x$, Non-quasiconvex in $\xi$):} $\mathcal{X} = \{0, 1\}, \; \mathcal{U} = \mathbb{R} \times \{-\sqrt{2}, \sqrt{2}\}$.
	\begin{align*}
		\min_{x \in \{0, 1\}} \begin{pmatrix} 
			\displaystyle \max_{\xi\in \mathcal{U}} \{2 + x\} \\[3pt]
			\displaystyle \max_{\xi\in \mathcal{U}} \{2 + x - (-1)^x(2 - \xi_2^2)\} 
		\end{pmatrix}.
	\end{align*}
	
	\item \textbf{Ex 5.13 (Affine in $x$, Non-quasiconvex in $\xi$):} $\mathcal{X} = \{0, 1\}, \; \mathcal{U} = \mathbb{R} \times \{-\sqrt{2}, \sqrt{2}\}$.
	\begin{align*}
		\min_{x \in \{0, 1\}} \begin{pmatrix} 
			\displaystyle \max_{\xi\in \mathcal{U}} \{2 + x\} \\[3pt]
			\displaystyle \max_{\xi\in \mathcal{U}} \{2 + x + (-1)^x(2 - \xi_2^2)\} 
		\end{pmatrix}.
	\end{align*}
\end{itemize}
\end{document}